\documentclass[12pt, reqno]{amsart}

\usepackage[margin=2cm]{geometry}
\usepackage{amsmath, amssymb, amsfonts, amstext, verbatim, amsthm, mathrsfs}
\usepackage{microtype}
\usepackage[all,arc,knot,poly,cmtip]{xy}
\usepackage{mathtools}
\usepackage[colorlinks=true,linkcolor=blue,citecolor=blue,urlcolor=blue,citebordercolor={0 0 1},urlbordercolor={0 0 1},linkbordercolor={0 0 1}]{hyperref} 
\usepackage{enumerate}
\usepackage{stmaryrd}
\usepackage{subcaption}
\usepackage{tikz}
\usepackage{setspace}
\usepackage{graphicx}
\usetikzlibrary{decorations.pathreplacing, decorations.markings}
\theoremstyle{plain}
\newtheorem{theorem}{Theorem}[section]
\newtheorem{proposition}[theorem]{Proposition}
\newtheorem{lemma}[theorem]{Lemma}
\newtheorem{corollary}[theorem]{Corollary}

\theoremstyle{definition}
\newtheorem{definition}[theorem]{Definition}

\newenvironment{case}[1][]{
\medskip
\emph{Case #1.}
}
{\medskip}

\DeclareMathOperator{\Hom}{\operatorname{Hom}}
\DeclareMathOperator{\Tr}{\operatorname{Tr}}
\DeclareMathOperator{\Sk}{\operatorname{Sk}}
\DeclareMathOperator{\sgn}{\operatorname{sgn}}
\DeclareMathOperator{\gr}{\operatorname{gr}}
\DeclareMathOperator{\tw}{\operatorname{tw}}
\DeclareMathOperator{\Gr}{\operatorname{Gr}}
\DeclareMathOperator{\supp}{\operatorname{supp}}
\DeclareMathOperator{\wt}{\operatorname{wt}}
\DeclareMathOperator{\diag}{\operatorname{diag}}

\begin{document}

\title{On Coulomb branches arising from surfaces of genus one}
\author{Dylan G.L. Allegretti, Hyun Kyu Kim, and Peng Shan}
\address{Yau Mathematical Sciences Center, Department of Mathematical Sciences, Tsinghua~University, Beijing 100084, China}
\email{dylanallegretti@tsinghua.edu.cn, pengshan@tsinghua.edu.cn}
\address{School of Mathematics, Korea Institute for Advanced Study, 85 Hoegi-ro, Dongdaemun-gu, Seoul 02455, Republic of Korea}
\email{hkim@kias.re.kr}

\date{}

\maketitle

\begin{abstract}
For any $n\geq1$, we describe a $\mathbb{Z}_2$-action on the Kauffman bracket skein algebra of a surface of genus one with $n$ boundary components, and we show that the corresponding $\mathbb{Z}_2$-invariant subalgebra is isomorphic to a quantized $K$-theoretic Coulomb branch in the sense of Braverman, Finkelberg, and Nakajima. This proves a conjecture formulated by the first and third named authors in previous work.
\end{abstract}

\setcounter{tocdepth}{1}
\tableofcontents

\section{Introduction}
\label{sec:Introduction}

This paper is part of a larger program initiated by the first and third named authors in~\cite{AS24a}. This~program seeks to relate skein algebras, which arise in the study of character varieties and quantum~topology, to Coulomb~branches, which are moduli spaces arising in the study of supersymmetric quantum field theories. The idea that these concepts should be related is implicit in the physical work of Gaiotto, Moore, and Neitzke~\cite{GMN13a,GMN13b} but has not been fully realized mathematically. The paper~\cite{AS24a} suggested that this relationship can be understood, at least in some cases, using methods introduced by Braverman, Finkelberg, and Nakajima in geometric representation theory~\cite{BFN18}.

In~\cite{AS24a} the first and third named authors considered a family of quantum field theories whose properties are encoded in the geometry of surfaces. In physical language, these are the four-dimensional $\mathcal{N}=2$ field theories of class~$\mathcal{S}[A_1]$. Such a theory can be described in terms of a compact oriented surface with boundary and a choice of pants decomposition of the surface~\cite{G12}. It was observed in~\cite{AS24a} that, when the genus of the surface is at most one, the work of Braverman, Finkelberg, and Nakajima~\cite{BFN18} provides a mathematical definition of the Coulomb branch of this theory. The main conjecture of~\cite{AS24a} describes a precise relationship between the quantized algebra of regular functions on the Coulomb branch and the Kauffman bracket skein algebra of the surface. In~\cite{AKS25} we showed that this relationship holds for all surfaces of genus zero. Our goal in the present paper is to show that it holds for surfaces of genus one, completing the proof of the conjecture from~\cite{AS24a}.

The relationship that we describe between skein algebras and quantized Coulomb branches has important mathematical consequences. As demonstrated in~\cite{AKS25} for surfaces of genus zero, it leads to a categorification of the skein algebra by an abelian monoidal category, partially answering a longstanding question of D.~Thurston from~\cite{T14}. The main result of the present paper implies that the skein algebra of a surface of genus one contains a $\mathbb{Z}_2$-invariant subalgebra that admits a similar monoidal categorification. We view this as a significant first step toward answering Thurston's question for surfaces of higher genus.

\subsection{Character varieties and skein algebras}
\label{sec:CharacterVarietiesAndSkeinAlgebras}

In the following discussion, we will write $S=S_{g,n}$ for the surface obtained from a closed oriented surface of genus~$g$ by removing $n$ open disks with pairwise disjoint closures. Such a surface determines a functor taking a commutative $\mathbb{C}$-algebra $R$ to the set $\Hom(\pi_1(S),\mathrm{SL}_2(R))$ of group homomorphisms from the fundamental group of~$S$ into~$\mathrm{SL}_2(R)$. There is an affine scheme $X(S,\mathrm{SL}_2)$ representing this functor, and the group scheme $\mathrm{SL}_2$ acts on $X(S,\mathrm{SL}_2)$ by conjugation. The $\mathrm{SL}_2$-character variety of $S$ is defined as the categorical quotient 
\[
\mathfrak{X}(S,\mathrm{SL}_2)=X(S,\mathrm{SL}_2)\sslash\mathrm{SL}_2.
\]
Its $R$-points parametrize representations $\pi_1(S)\rightarrow\mathrm{SL}_2(R)$ up to equivalence where two representations are considered to be equivalent if the closures of their conjugacy classes intersect.

Any loop~$\gamma\subset S$ defines a regular function~$\Tr_\gamma$ on the character variety $\mathfrak{X}(S,\mathrm{SL}_2)$ such that if $\rho\in\Hom(\pi_1(S),\mathrm{SL}_2(\mathbb{C}))$ represents a $\mathbb{C}$-point of the character variety then $\Tr_\gamma(\rho)=\Tr \rho(\gamma)$. If $S$ has $n>0$ boundary components, we let $\gamma_1,\dots,\gamma_n\subset S$ be loops freely homotopic to the boundary components and fix a vector $\boldsymbol{\lambda}=(\lambda_1,\dots,\lambda_n)\in(\mathbb{C}^*)^n$. Then the relative $\mathrm{SL}_2$-character variety of~$S$ is defined to be the closed subscheme 
\[
\mathfrak{X}_{\boldsymbol{\lambda}}(S,\mathrm{SL}_2)\subset\mathfrak{X}(S,\mathrm{SL}_2)
\]
cut out by the equations $\Tr_{\gamma_i}=\lambda_i+\lambda_i^{-1}$. This implies that $\rho:\pi_1(S)\rightarrow\mathrm{SL}_2(\mathbb{C})$ represents a $\mathbb{C}$-point of $\mathfrak{X}_{\boldsymbol{\lambda}}(S,\mathrm{SL}_2)$ if and only if, for each $i=1,\dots,n$, the matrix 
\[
\begin{pmatrix}\lambda_i & 0 \\ 0 & \lambda_i^{-1}\end{pmatrix}\in\mathrm{SL}_2(\mathbb{C})
\]
lies in the closure of the conjugacy class of $\rho(\gamma_i)$.

The Kauffman bracket skein algebra $\Sk_A(S)$ is a quantization of the algebra of regular functions on the $\mathrm{SL}_2$-character variety of~$S$. It is a noncommutative $\mathbb{C}[A^{\pm1}]$-algebra generated by framed links in $S\times[0,1]$, subject to the skein relations that define the Kauffman bracket~\cite{P91,T91}. The variable~$A$ plays the role of quantization parameter, and the skein algebra coincides with the commutative algebra of regular functions on the character variety $\mathfrak{X}(S,\mathrm{SL}_2)$ when we take $A=-1$. As in the previous works~\cite{AKS25,AS24a,AS24b}, we~consider a closely related algebra $\Sk_{A,\boldsymbol{\lambda}}(S)$ called relative skein algebra. It is a noncommutative $\mathbb{C}[A^{\pm1},\lambda_1^{\pm1},\dots,\lambda_n^{\pm1}]$-algebra where now $\boldsymbol{\lambda}=(\lambda_1,\dots,\lambda_n)$ is an $n$-tuple of formal variables. The relative skein algebra coincides with the algebra of regular functions on the relative character variety $\mathfrak{X}_{\boldsymbol{\lambda}}(S,\mathrm{SL}_2)$ when we take $A=-1$ and specialize the variables $\lambda_i$ to nonzero complex numbers.

\subsection{Coulomb branches and their quantizations}
\label{sec:CoulombBranchesAndTheirQuantizations}

Given a compact Lie group $G_{\mathrm{cpt}}$ and a quaternionic representation~$M$ of~$G_{\mathrm{cpt}}$, physicists consider a space called the Coulomb~branch of an associated $\mathcal{N}=2$ gauge theory on $\mathbb{R}^3\times S^1$. In their landmark paper~\cite{BFN18}, Braverman, Finkelberg, and Nakajima replaced the group $G_{\mathrm{cpt}}$ by its complexification~$G$ and gave a mathematical definition of this space as an affine scheme under the assumption that $M$ is of cotangent type, that is, $M\cong N\oplus N^*$ for some complex representation~$N$ of~$G$. Their approach involves a space $\mathcal{R}_{G,N}$ called the variety of triples associated to the group~$G$ and representation~$N$. There is an action of the group~$G_{\mathcal{O}}$ of $\mathcal{O}$-points of~$G$ on the variety of triples where $\mathcal{O}=\mathbb{C}\llbracket z\rrbracket$, and the $G_{\mathcal{O}}$-equivariant $K$-theory $K^{G_{\mathcal{O}}}(\mathcal{R}_{G,N})$ (defined over~$\mathbb{C}$) has a commutative convolution product making it into a $\mathbb{C}$-algebra. Braverman, Finkelberg, and Nakajima define the $K$-theoretic Coulomb branch to be the spectrum of this commutative algebra.

More generally, if $N$ has an action of a reductive group $\widetilde{G}$ that contains $G$ as a normal subgroup, one can consider the equivariant $K$-theory $K^{\widetilde{G}_{\mathcal{O}}}(\mathcal{R}_{G,N})$. The latter also has a commutative convolution product, making it into a commutative algebra over $K^F(\mathrm{pt})$ where $F=\widetilde{G}/G$. In~physical~language, the group $G$ is called the gauge group, and the quotient $F$ is called the flavor symmetry group. Finally, there is a natural $\mathbb{C}^*$-action on $\mathcal{R}_{G,N}$ by loop rotation, and one can consider the equivariant $K$-theory $K^{\widetilde{G}_{\mathcal{O}}\rtimes\mathbb{C}^*}(\mathcal{R}_{G,N})$, which is now a noncommutative algebra over $K^{F\times\mathbb{C}^*}(\mathrm{pt})$. This algebra is called a quantized $K$-theoretic Coulomb branch. If we write $q$ for the equivariant parameter associated with the $\mathbb{C}^*$-action, then we can interpret $q$ as a quantization parameter, and we recover the commutative algebra $K^{\widetilde{G}_{\mathcal{O}}}(\mathcal{R}_{G,N})$ by setting $q=1$. In the present paper, we need to have a square root $q^{\frac{1}{2}}$ of~$q$, and so we replace $\mathbb{C}^*$ by its double cover in this definition.

In the precursor~\cite{AS24a} to the present paper, the first and third named authors studied examples of this construction arising from surfaces. Following earlier ideas of Gaiotto~\cite{G12}, this paper~\cite{AS24a} described how to associate, to any pants decomposition of a surface $S=S_{g,n}$, corresponding gauge and flavor symmetry groups 
\[
G\cong\mathrm{SL}_2(\mathbb{C})^{3g-3+n}, \quad F\cong(\mathbb{C}^*)^n.
\]
The product $\widetilde{G}=G\times F$ is naturally represented on a vector space $M$ defined as a direct sum of subspaces $M_P\cong\mathbb{C}^8$ for each pair of pants~$P$ in the pants decomposition.

\begin{figure}[ht]
\begin{subfigure}{0.48\textwidth}
\begin{center}
\begin{tikzpicture}[scale=1.5]
\clip(-2.6,-1) rectangle (1.6,1);
\draw[black, thin] plot [smooth, tension=1] coordinates { (0.5,0.25) (0.7,0.3) (0.75,0.5)};
\draw[black, thin] plot [smooth, tension=1] coordinates { (1.5,0.25) (1.3,0.3) (1.25,0.5)};
\draw[black, thin] plot [smooth, tension=1] coordinates { (-0.5,0.25) (-0.7,0.3) (-0.75,0.5)};
\draw[black, thin] plot [smooth, tension=1] coordinates { (-1.5,0.25) (-1.3,0.3) (-1.25,0.5)};
\draw[black, thin] plot [smooth, tension=1] coordinates { (-1.5,0.25) (-1.7,0.3) (-1.75,0.5)};
\draw[black, thin] plot [smooth, tension=1] coordinates { (-2.5,0.25) (-2.3,0.3) (-2.25,0.5)};
\draw (-1.5,-0.25) -- (-2.5,-0.25);
\draw (-0.4,-0.25) -- (-1.5,-0.25);
\draw (0.4,-0.25) -- (1.5,-0.25);
\draw (-0.4,0.25) -- (-0.5,0.25);
\draw (0.4,0.25) -- (0.5,0.25);
\draw[black, thin] plot [smooth, tension=1] coordinates { (-1.75,0.5) (-1.875,0.45) (-2.125,0.45) (-2.25,0.5)};
\draw[black, thin] plot [smooth, tension=1] coordinates { (-1.75,0.5) (-1.875,0.55) (-2.125,0.55) (-2.25,0.5)};
\draw[black, thin] plot [smooth, tension=1] coordinates { (-0.75,0.5) (-0.875,0.45) (-1.125,0.45) (-1.25,0.5)};
\draw[black, thin] plot [smooth, tension=1] coordinates { (-0.75,0.5) (-0.875,0.55) (-1.125,0.55) (-1.25,0.5)};
\draw[black, thin] plot [smooth, tension=1] coordinates { (0.75,0.5) (0.875,0.45) (1.125,0.45) (1.25,0.5)};
\draw[black, thin] plot [smooth, tension=1] coordinates { (0.75,0.5) (0.875,0.55) (1.125,0.55) (1.25,0.5)};
\draw[black, thin] plot [smooth, tension=1] coordinates { (-2.5,-0.25) (-2.55,-0.125) (-2.55,0.125) (-2.5,0.25)};
\draw[black, thin] plot [smooth, tension=1] coordinates { (-2.5,-0.25) (-2.45,-0.125) (-2.45,0.125) (-2.5,0.25)};
\draw[black, thick, dotted] plot [smooth, tension=1] coordinates { (-1.5,-0.25) (-1.55,-0.125) (-1.55,0.125) (-1.5,0.25)};
\draw[black, thick] plot [smooth, tension=1] coordinates { (-1.5,-0.25) (-1.45,-0.125) (-1.45,0.125) (-1.5,0.25)};
\draw[black, thick, dotted] plot [smooth, tension=1] coordinates { (-0.5,-0.25) (-0.55,-0.125) (-0.55,0.125) (-0.5,0.25)};
\draw[black, thick] plot [smooth, tension=1] coordinates { (-0.5,-0.25) (-0.45,-0.125) (-0.45,0.125) (-0.5,0.25)};
\draw[black, thick, dotted] plot [smooth, tension=1] coordinates { (0.5,-0.25) (0.45,-0.125) (0.45,0.125) (0.5,0.25)};
\draw[black, thick] plot [smooth, tension=1] coordinates { (0.5,-0.25) (0.55,-0.125) (0.55,0.125) (0.5,0.25)};
\draw[black, thin, dotted] plot [smooth, tension=1] coordinates { (1.5,-0.25) (1.45,-0.125) (1.45,0.125) (1.5,0.25)};
\draw[black, thin] plot [smooth, tension=1] coordinates { (1.5,-0.25) (1.55,-0.125) (1.55,0.125) (1.5,0.25)};
\node at (0,0) {$\dots$};
\end{tikzpicture}
\end{center}
\caption{\label{subfig:genuszeropants}}
\end{subfigure}
\begin{subfigure}{0.24\textwidth}
\begin{center}
\begin{tikzpicture}[scale=1.5]
\clip(-1.125,-1.25) rectangle (1.125,1.25);
\begin{scope}
\clip[rotate=60](0.5,0) rectangle (1,0.07);
\draw[black, thick, dotted, rotate=60] (0.72,0) ellipse (0.22 and 0.05);
\end{scope}
\begin{scope}
\clip[rotate=60](0.5,-0.07) rectangle (1,0);
\draw[black, thick, rotate=60] (0.72,0) ellipse (0.22 and 0.05);
\end{scope}
\draw[black, thin, rotate=90] (1.125,0) ellipse (0.05 and 0.25);
\begin{scope}
\clip[rotate=120](0.5,0) rectangle (1,0.07);
\draw[black, thick, dotted, rotate=120] (0.72,0) ellipse (0.22 and 0.05);
\end{scope}
\begin{scope}
\clip[rotate=120](0.5,-0.07) rectangle (1,0);
\draw[black, thick, rotate=120] (0.72,0) ellipse (0.22 and 0.05);
\end{scope}
\draw[black, thin, rotate=150] (1.125,0) ellipse (0.05 and 0.25);
\begin{scope}
\clip[rotate=180](0.5,0) rectangle (1,0.07);
\draw[black, thick, rotate=180] (0.72,0) ellipse (0.22 and 0.05);
\end{scope}
\begin{scope}
\clip[rotate=180](0.5,-0.07) rectangle (1,0);
\draw[black, thick, dotted, rotate=180] (0.72,0) ellipse (0.22 and 0.05);
\end{scope}
\draw[black, thin, rotate=-150] (1.125,0) ellipse (0.05 and 0.25);
\begin{scope}
\clip[rotate=-120](0.5,0) rectangle (1,0.07);
\draw[black, thick, rotate=-120] (0.72,0) ellipse (0.22 and 0.05);
\end{scope}
\begin{scope}
\clip[rotate=-120](0.5,-0.07) rectangle (1,0);
\draw[black, thick, dotted, rotate=-120] (0.72,0) ellipse (0.22 and 0.05);
\end{scope}
\draw[black, thin, rotate=-90] (1.125,0) ellipse (0.05 and 0.25);
\begin{scope}
\clip[rotate=-60](0.5,0) rectangle (1,0.07);
\draw[black, thick, rotate=-60] (0.72,0) ellipse (0.22 and 0.05);
\end{scope}
\begin{scope}
\clip[rotate=-60](0.5,-0.07) rectangle (1,0);
\draw[black, thick, dotted, rotate=-60] (0.72,0) ellipse (0.22 and 0.05);
\end{scope}
\draw [thin,domain=30:330] plot ({0.5*cos(\x)}, {0.5*sin(\x)});
\draw[black, thin] plot [smooth, tension=1] coordinates { (-0.94,0) (-0.97,0.26) (-1.10,0.35)};
\draw[black, thin] plot [smooth, tension=1] coordinates { (-0.94,0) (-0.97,-0.26) (-1.10,-0.35)};
\draw[black, thin] plot [smooth, tension=1] coordinates { (-0.47,0.818) (-0.71,0.71) (-0.85,0.78)};
\draw[black, thin] plot [smooth, tension=1] coordinates { (-0.47,-0.818) (-0.71,-0.71) (-0.85,-0.78)};
\draw[black, thin] plot [smooth, tension=1] coordinates { (0.47,0.818) (0.71,0.71)};
\draw[black, thin] plot [smooth, tension=1] coordinates { (0.47,-0.818) (0.71,-0.71)};
\draw[black, thin] plot [smooth, tension=1] coordinates { (-0.47,0.818) (-0.26,0.97) (-0.25,1.125)};
\draw[black, thin] plot [smooth, tension=1] coordinates { (0.47,0.818) (0.26,0.97) (0.25,1.125)};
\draw[black, thin] plot [smooth, tension=1] coordinates { (-0.47,-0.818) (-0.26,-0.97) (-0.25,-1.125)};
\draw[black, thin] plot [smooth, tension=1] coordinates { (0.47,-0.818) (0.26,-0.97) (0.25,-1.125)};
\node at (0.75,0) {$\vdots$};
\end{tikzpicture}
\end{center}
\caption{\label{subfig:genusonepants}}
\end{subfigure}
\begin{subfigure}{0.24\textwidth}
\begin{center}
\begin{tikzpicture}[scale=1.5]
\clip(-1.05,-1.25) rectangle (1.05,1.25);
\begin{scope}
\clip (0.5,0) rectangle (1,0.07);
\draw[black, thick, dotted] (0.75,0) ellipse (0.25 and 0.05);
\end{scope}
\begin{scope}
\clip (0.5,0) rectangle (1,-0.07);
\draw[black, thick] (0.75,0) ellipse (0.25 and 0.05);
\end{scope}
\begin{scope}
\clip (0.25,0) rectangle (-0.25,-0.07);
\draw[black, thick] (0,0) ellipse (0.25 and 0.05);
\end{scope}
\begin{scope}
\clip (0.25,0.07) rectangle (-0.25,0);
\draw[black, thick, dotted] (0,0) ellipse (0.25 and 0.05);
\end{scope}
\begin{scope}
\clip (-0.5,0) rectangle (-1,-0.07);
\draw[black, thick] (-0.75,0) ellipse (0.25 and 0.05);
\end{scope}
\begin{scope}
\clip (-0.5,0.07) rectangle (-1,0);
\draw[black, thick, dotted] (-0.75,0) ellipse (0.25 and 0.05);
\end{scope}
\draw[black, thin] (-0.375,0) ellipse (0.125 and 0.25);
\draw[black, thin] (0.375,0) ellipse (0.125 and 0.25);
\draw[black, thin] plot [smooth, tension=1] coordinates { (-1,0) (-0.6,0.75) (0.6,0.75) (1,0)};
\draw[black, thin] plot [smooth, tension=1] coordinates { (-1,0) (-0.6,-0.75) (0.6,-0.75) (1,0)};
\end{tikzpicture}
\end{center}
\caption{\label{subfig:genustwopants}}
\end{subfigure}
\caption{Pants decompositions defining theories of cotangent type.\label{fig:pantsdecompositions}}
\end{figure}
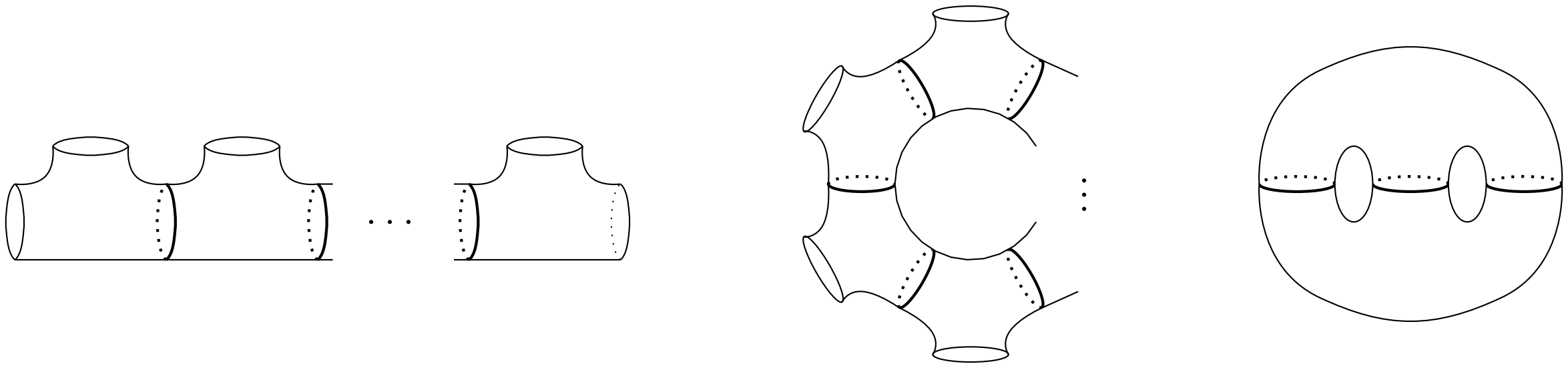

In general, this representation~$M$ is not of cotangent type, but it was observed in~\cite{AS24a} that if~$g\leq1$, then $S$ admits a pants decomposition of the type illustrated in Figure~\ref{subfig:genuszeropants} or~\ref{subfig:genusonepants}, and in this case one has $M\cong N\oplus N^*$ for an explicit representation~$N$ of~$\widetilde{G}$. In subsequent work~\cite{AKS25}, the authors showed that for $g=0$ the quantized Coulomb branch $K^{\widetilde{G}_{\mathcal{O}}\rtimes\mathbb{C}}(\mathcal{R}_{G,N})$ is isomorphic to the relative skein algebra $\Sk_{A,\boldsymbol{\lambda}}(S)$, proving a conjecture from~\cite{AS24a}. In his forthcoming Ph.D. thesis~\cite{Z}, Zhanwei~Zhang observes that the pants decomposition of~$S_{2,0}$ illustrated in Figure~\ref{subfig:genustwopants} also leads to a representation of cotangent type and that the pants decompositions in Figure~\ref{fig:pantsdecompositions} are the only ones that give rise to cotangent type representations. Zhang also describes the relationship between the quantized Coulomb~branch and skein algebra in the $S=S_{2,0}$ case. Our goal in the present paper is to complete this picture by establishing a relationship between the quantized $K$-theoretic Coulomb~branch and relative skein algebra in the remaining cases, when $S$ has genus~one.

\subsection{The genus one case}
\label{sec:TheGenusOneCase}

It is expected that the Coulomb branch associated to a general surface $S=S_{g,n}$ is a quotient of the relative character variety by an action of $\mathbb{Z}_2^g$; see~\cite{GMN13b} and~Section~4.1 of~\cite{GKNPS23}. Passing to quantized algebras of functions, we expect that the quantized Coulomb branch is isomorphic to a $\mathbb{Z}_2^g$-invariant subalgebra of the relative skein algebra. In~Section~\ref{sec:GenusOneSkeinAlgebras}, we define the relevant $\mathbb{Z}_2$-action on the relative skein algebra $\Sk_{A,\boldsymbol{\lambda}}(S)$ of a genus one surface $S=S_{1,n}$ equipped with a pants decomposition of the type illustrated in Figure~\ref{subfig:genusonepants}. In Section~\ref{sec:GaugeAndFlavorSymmetryGroups}, we define the group $\widetilde{G}=G\times F$ and representation~$N$ associated to such a pants decomposition. The latter determine the quantized Coulomb branch $K^{\widetilde{G}_{\mathcal{O}}\rtimes\mathbb{C}^*}(\mathcal{R}_{G,N})$, which is an algebra over $K^{F\times\mathbb{C}^*}(\mathrm{pt})\cong\mathbb{C}[q^{\pm\frac{1}{2}},t_1^{\pm1},\dots,t_n^{\pm1}]$.

\begin{theorem}
\label{thm:intromain}
Let $\widetilde{G}=G\times F$ and~$N$ be the group and representation associated to the pants decomposition of $S=S_{1,n}$, and identify $R\coloneqq\mathbb{C}[A^{\pm1},\lambda_1^{\pm1},\dots,\lambda_n^{\pm1}]\cong\mathbb{C}[q^{\pm\frac{1}{2}},t_1^{\pm1},\dots,t_n^{\pm1}]$ by mapping $A\mapsto q^{-\frac{1}{2}}$ and $\lambda_i\mapsto t_i$ for $i=1,\dots,n$. Then there is an $R$-algebra isomorphism 
\[
\Sk_{A,\boldsymbol{\lambda}}(S)^{\mathbb{Z}_2}\cong K^{\widetilde{G}_{\mathcal{O}}\rtimes\mathbb{C}^*}(\mathcal{R}_{G,N}).
\]
\end{theorem}

Theorem~\ref{thm:intromain} was conjectured by the first and third named authors in~\cite{AS24a}. When $n=1$, the relative skein algebra of $S_{1,n}$ is closely related to the spherical double affine Hecke algebra (DAHA) of type~$A_1$. This can be seen by comparing explicit presentations of these algebras. The $n=1$ case of Theorem~\ref{thm:intromain} was proved in~\cite{AS24a} by exploiting this relationship and comparing the polynomial representation of the DAHA to an analogous representation of the quantized Coulomb branch.

We are not aware of a relationship between $\Sk_{A,\boldsymbol{\lambda}}(S_{1,n})$ and DAHA except when $n=1,2$~\cite{H19,H25}, and so our proof of Theorem~\ref{thm:intromain} for general~$n$ is more involved. Our overall strategy is similar to the one used in~\cite{AKS25} in the genus zero case but requires significant new technical ingredients. A key result, proved in Section~\ref{sec:GenusOneSkeinAlgebras}, gives special generators for the algebra $\mathscr{S}_{A,\boldsymbol{\lambda}}(S_{1,n})^{\mathbb{Z}_2}$ where $\mathscr{S}_{A,\boldsymbol{\lambda}}(S_{1,n})$ is obtained from~$\Sk_{A,\boldsymbol{\lambda}}(S_{1,n})$ by extending scalars to $\mathbb{C}(A,\lambda_1,\dots,\lambda_n)$. In Section~\ref{sec:GenusOneCoulombBranches}, we describe analogous generators for the algebra $\mathscr{A}(G,F,N)$ obtained from $K^{\widetilde{G}_{\mathcal{O}}\rtimes\mathbb{C}^*}(\mathcal{R}_{G,N})$ by extending scalars to $\mathbb{C}(q^{\frac{1}{2}},t_1,\dots,t_n)$. Each of the algebras $\mathscr{S}_{A,\boldsymbol{\lambda}}(S_1,n)^{\mathbb{Z}_2}$ and $\mathscr{A}(G,F,N)$ has a faithful representation in an algebra of difference operators, and we prove $\mathscr{S}_{A,\boldsymbol{\lambda}}(S_1,n)^{\mathbb{Z}_2}\cong\mathscr{A}(G,F,N)$ by comparing these representations. We then use methods developed in~\cite{AKS25} to show that this isomorphism restricts to an isomorphism of the integral forms of the algebras.

It is natural to wonder if there exists a $K$-theoretic realization of the full skein algebra of~$S_{1,n}$ and not just its $\mathbb{Z}_2$-invariant subalgebra. Such a result would imply that the full skein algebra has a categorification given by the derived category of equivariant coherent sheaves on the variety of triples, extending the main result of~\cite{AKS25}. In the remark following Proposition~5.5 in~\cite{AS24b}, the first and third named authors observed that the skein algebra of~$S_{1,1}$ is identified with $K^{(\mathrm{SL}_2(\mathcal{O})\times\mathbb{C}^*)\rtimes\mathbb{C}^*}(\mathcal{R}_{\mathrm{PGL}_2,N})$ for a certain $\mathrm{PGL_2}$-representation~$N$. We leave the case of general~$n$ as an interesting problem for future work.

\subsection*{Acknowledgements.}
DA and PS were supported by the National Key R\&D Program of China Grant 2025YFA1017400. HK was supported by KIAS Individual Grant MG047204 and MG047205 at the Korea Institute for Advanced Study. PS received additional support from National Science Foundation of China Grant 12225108 and by the New Cornerstone Science Foundation through the Xplorer~Prize. Some of this work was carried out while DA was in residence at the Simons~Laufer Mathematical Sciences Institute in Berkeley, California, during the Fall~2026 semester, supported by National Science Foundation Grant DMS-2424139. No artificial intelligence tools were used in researching or writing this paper.

\section{Genus one skein algebras}
\label{sec:GenusOneSkeinAlgebras}

In this section, we briefly recall the definition of the Kauffman bracket skein algebra of a surface. We define a $\mathbb{Z}_2$-action on the skein algebra of a genus one surface and describe a useful generating set for the corresponding $\mathbb{Z}_2$-invariant subalgebra.

\subsection{The Kauffman bracket skein algebra}
\label{sec:TheKauffmanBracketSkeinAlgebra}

We begin by recalling the definitions of the Kauffman bracket skein algebra and its relative version. These definitions appeared in our previous paper~\cite{AKS25}, and we refer there for further details. In the following discussion, we will write $S=S_{g,n}$ for the surface obtained from a closed oriented smooth surface of genus~$g$ by removing $n$ open disks with pairwise disjoint closures.

Given such a surface~$S$, we write $\mathcal{L}_A(S)$ for the free $\mathbb{C}[A^{\pm1}]$-module generated by isotopy classes of unoriented framed links in the three-manifold $S\times[0,1]$. In the following, we say that a link~$L\subset S\times[0,1]$ has the blackboard framing if, at each point of~$L$, the framing vector is parallel to the $[0,1]$~factor and points toward~1. To describe the isotopy class of a framed link $L\subset S\times[0,1]$, we typically choose a representative link $L'\simeq L$ equipped with the blackboard framing. We then specify the projection of~$L'$ to~$S$, and if two points of~$L'$ project to the same point of~$S$, we specify the order of their $[0,1]$-coordinates.

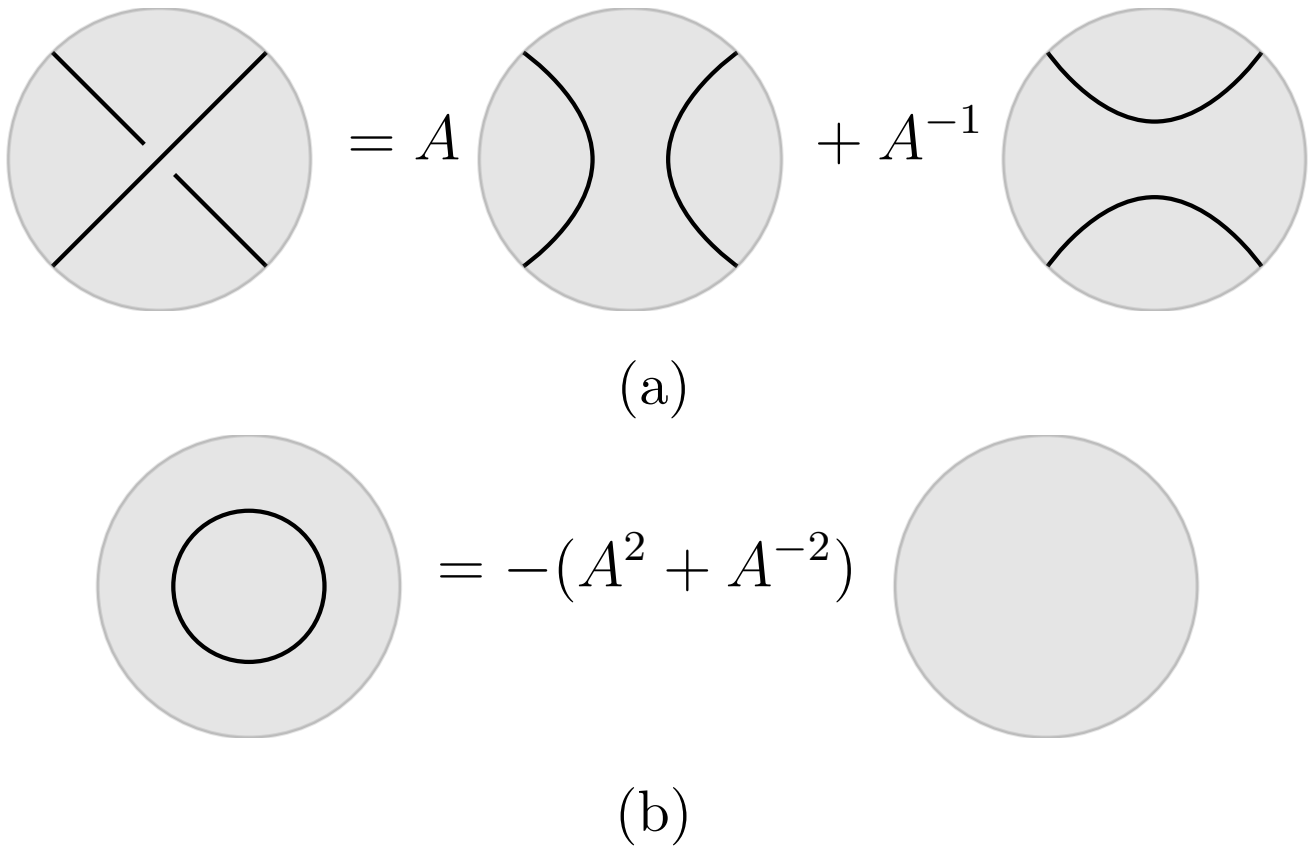
\begin{figure}[ht]
\begin{subfigure}{\textwidth}
\[
\begin{tikzpicture}[baseline=(current bounding box.center)]
\clip(-1.125,-1) rectangle (1.125,1);
\draw[fill=gray,opacity=0.2] (0,0) circle (1);
\draw[black, thick] (-0.707,-0.707) -- (0.707,0.707);
\draw[black, thick] (-0.707,0.707) -- (-0.1,0.1);
\draw[black, thick] (0.1,-0.1) -- (0.707,-0.707);
\draw[gray, opacity=0.2, thick] (0,0) circle (1);
\end{tikzpicture}
= A
\begin{tikzpicture}[baseline=(current bounding box.center)]
\clip(-1.125,-1) rectangle (1.125,1);
\draw[fill=gray,opacity=0.2] (0,0) circle (1);
\draw[black, thick] plot [smooth, tension=1] coordinates { (0.707,0.707) (0.25,0) (0.707,-0.707)};
\draw[black, thick] plot [smooth, tension=1] coordinates { (-0.707,0.707) (-0.25,0) (-0.707,-0.707)};
\draw[gray, opacity=0.2, thick] (0,0) circle (1);
\end{tikzpicture}
+ A^{-1}
\begin{tikzpicture}[baseline=(current bounding box.center)]
\clip(-1.125,-1) rectangle (1.125,1);
\draw[fill=gray,opacity=0.2] (0,0) circle (1);
\draw[black, thick] plot [smooth, tension=1] coordinates { (-0.707,0.707) (0,0.25) (0.707,0.707)};
\draw[black, thick] plot [smooth, tension=1] coordinates { (-0.707,-0.707) (0,-0.25) (0.707,-0.707)};
\draw[gray, opacity=0.2, thick] (0,0) circle (1);
\end{tikzpicture}
\]
\caption{\label{subfig:resolution}}
\end{subfigure}
\begin{subfigure}{\textwidth}
\[
\begin{tikzpicture}[baseline=(current bounding box.center)]
\clip(-1.125,-1) rectangle (1.125,1);
\draw[fill=gray,opacity=0.2] (0,0) circle (1);
\draw[black, thick] (0,0) circle (0.5);
\draw[gray, opacity=0.2, thick] (0,0) circle (1);
\end{tikzpicture}
= -(A^2+A^{-2})
\begin{tikzpicture}[baseline=(current bounding box.center)]
\clip(-1.25,-1) rectangle (1.25,1);
\draw[fill=gray,opacity=0.2] (0,0) circle (1);
\draw[gray, opacity=0.2, thick] (0,0) circle (1);
\end{tikzpicture}
\]
\caption{\label{subfig:unknot}}
\end{subfigure}
\caption{The Kauffman bracket skein relations.\label{fig:skeinrelations}}
\end{figure}

If $L_1$,~$L_2\subset S\times[0,1]$ are framed links, then we can choose isotopic framed links $L_1'\simeq L_1$ and $L_2'\simeq L_2$ such that $L_1'\subset S\times[0,\frac{1}{2})$ and $L_2'\subset S\times(\frac{1}{2},1]$. We then obtain a well defined $\mathbb{C}[A^{\pm1}]$-algebra structure on~$\mathcal{L}_A(S)$ by setting $[L_2]\cdot [L_1]\coloneqq[L_2'\cup L_1']$ and extending $\mathbb{C}[A^{\pm1}]$-bilinearly. We define the \emph{Kauffman bracket skein algebra} $\Sk_A(S)$ to be the quotient of this algebra $\mathcal{L}_A(S)$ by the relations depicted in Figure~\ref{fig:skeinrelations}. The pictures in these relations represent links in~$S\times[0,1]$ with the blackboard framing. In each relation, we show only the portion of the link that projects to an open subset of~$S$, shaded in gray, and the links in a given relation are assumed to be identical outside of this region.

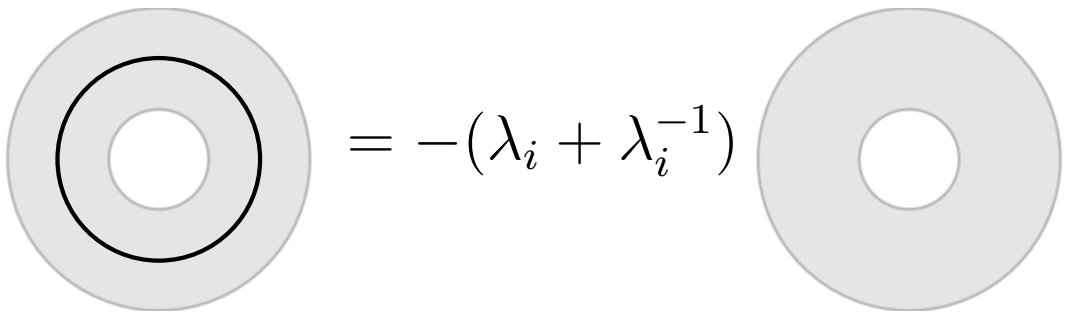
\begin{figure}[ht]
\[
\begin{tikzpicture}[baseline=(current bounding box.center)]
\clip(-1.125,-1) rectangle (1.125,1);
\draw[fill=gray,opacity=0.2,even odd rule] (0,0) circle (1) (0,0) circle (0.33);
\draw[black, thick] (0,0) circle (0.67);
\draw[gray, opacity=0.2, thick] (0,0) circle (1);
\draw[gray, opacity=0.2, thick] (0,0) circle (0.33);
\end{tikzpicture}
= -(\lambda_i+\lambda_i^{-1})
\begin{tikzpicture}[baseline=(current bounding box.center)]
\clip(-1.125,-1) rectangle (1.125,1);
\draw[fill=gray,opacity=0.2,even odd rule] (0,0) circle (1) (0,0) circle (0.33);
\draw[gray, opacity=0.2, thick] (0,0) circle (1);
\draw[gray, opacity=0.2, thick] (0,0) circle (0.33);
\end{tikzpicture}
\]
\caption{Additional relation associated to a boundary component.\label{fig:boundaryrelation}}
\end{figure}

Below we will consider a variant of this algebra. Namely, we write $\boldsymbol{\lambda}=(\lambda_1,\dots,\lambda_n)$ for an $n$-tuple of formal variables, and we define the \emph{relative skein algebra} $\Sk_{A,\boldsymbol{\lambda}}(S)$ to be the quotient of $\Sk_A(S)\otimes_{\mathbb{C}[A^{\pm1}]}\mathbb{C}[A^{\pm1},\lambda_1^{\pm1},\dots,\lambda_n^{\pm1}]$ by all relations of the type depicted in Figure~\ref{fig:boundaryrelation}. The pictures on either side of the relation in this figure represent links in~$S\times[0,1]$ with the blackboard framing, and we show only the portion of the link that projects to a neighborhood of the $i$th boundary component, shaded in gray.

In the proof of our main result, we also consider the algebras obtained from these skein algebras by inverting nonzero scalars. More precisely, we will write $\mathscr{S}_A(S)$ for the algebra obtained from the skein algebra $\Sk_A(S)$ by extending scalars from $\mathbb{C}[A^{\pm1}]$ to~$\mathbb{C}(A)$ and write $\mathscr{S}_{A,\boldsymbol{\lambda}}(S)$ for the algebra obtained from the relative skein algebra $\Sk_{A,\boldsymbol{\lambda}}(S)$ by extending scalars from $\mathbb{C}[A^{\pm1},\lambda_1^{\pm1},\dots,\lambda_n^{\pm1}]$ to $\mathbb{C}(A,\lambda_1,\dots,\lambda_n)$. Abusing terminology slightly, we call the resulting algebras the \emph{skein algebra} and \emph{relative skein algebra}, respectively, of~$S$.

\subsection{A $\mathbb{Z}_2$-action on the skein algebra}
\label{sec:AZ2ActionOnTheSkeinAlgebra}

Suppose $S=S_{g,n}$ is an oriented surface of genus~$g$ with $n>0$ boundary components. Such a surface deformation retracts to a union of simple closed curves $\alpha_1,\dots,\alpha_{2g+n-1}\subset S$ which all intersect at a single point and have no other points of intersection. There is an isomorphism 
\[
H_1(S,\mathbb{Z}_2)\cong\mathbb{Z}_2[\alpha_1]\oplus\dots\oplus\mathbb{Z}_2[\alpha_{2g+n-1}]
\]
where $[\alpha]$ denotes the class in $H_1(S,\mathbb{Z}_2)$ of a closed curve $\alpha\subset S$. In particular, if $\alpha\subset S$ is any simple closed curve on~$S$, then we can write 
\[
[\alpha]=k_1[\alpha_1]+\dots+k_{n+1}[\alpha_{2g+n-1}]\in H_1(S,\mathbb{Z}_2)
\]
for unique $k_1,\dots,k_{2g+n-1}\in\mathbb{Z}_2=\{0,1\}$. We define the \emph{sign} of~$\alpha$ to be $\sgn(\alpha)\coloneqq(-1)^{k_1}$. This depends on the choice of curves $\alpha_i$ and their indexing, which we fix once and for all.

\begin{lemma}
\label{lem:algaut}
There is a unique action of $\mathbb{Z}_2$ on $\Sk_A(S)$ by $\mathbb{C}[A^{\pm1}]$-algebra automorphisms where the nontrivial element $\epsilon\in\mathbb{Z}_2$ acts on a simple closed curve $\alpha\subset S$ by 
\[
\epsilon\cdot\alpha=\sgn(\alpha)\alpha.
\]
\end{lemma}

\begin{proof}
If we let $\epsilon$ act on simple closed curves by the above rule, then this uniquely determines its action on any element of $\Sk_A(S)$ by $\mathbb{C}[A^{\pm1}]$-linearity. We claim that $\epsilon$ is an algebra automorphism. Indeed, suppose $\eta_1$,~$\eta_2\subset S$ are simple closed curves. Then their product in~$\Sk_A(S_{1,n})$ can be expanded as 
\[
\eta_1\eta_2=\sum_ic_i\zeta_i
\]
where $\zeta_i$ is a simple closed curve and $c_i\in\mathbb{C}[A^{\pm1}]$ for every~$i$. The curve $\zeta_i$ is obtained by resolving the crossings of $\eta_1$ and $\eta_2$ using the skein relation in Figure~\ref{subfig:resolution}. Each of the pictures on the right hand side of this relation is homologous to the one on the left, so we have 
\[
[\zeta_i]=[\eta_1]+[\eta_2]\in H_1(S,\mathbb{Z}_2)
\]
and consequently $\sgn(\zeta_i)=\sgn(\eta_1)\sgn(\eta_2)$ for all~$i$. Therefore 
\begin{align*}
\epsilon\cdot(\eta_1\eta_2) &= \sum_ic_i(\epsilon\cdot\zeta_i) \\
&= \sgn(\eta_1)\sgn(\eta_2)\sum_ic_i\zeta_i \\
&= \sgn(\eta_1)\sgn(\eta_2)\eta_1\eta_2 \\
&= (\epsilon\cdot\eta_1)(\epsilon\cdot\eta_2),
\end{align*}
proving the claim.
\end{proof}

We will later choose the $\alpha_i$ so that $\sgn(\delta)=1$ whenever $\delta$ surrounds a boundary component as in Figure~\ref{fig:boundaryrelation}. In this case, the action defined in Lemma~\ref{lem:algaut} induces a corresponding action of~$\mathbb{Z}_2$ on the relative skein algebra~$\Sk_{A,\boldsymbol{\lambda}}(S)$ by $\mathbb{C}[A^{\pm1},\lambda_1^{\pm1},\dots,\lambda_n^{\pm1}]$-algebra automorphisms. There is also an induced action on $\mathscr{S}_A(S)$ by $\mathbb{C}(A)$-algebra automorphisms, and for our choice of the curves~$\alpha_i$, an action on $\mathscr{S}_{A,\boldsymbol{\lambda}}(S)$ by $\mathbb{C}(A,\lambda_1,\dots,\lambda_n)$-algebra automorphisms.

\subsection{Generators for genus one skein algebras}
\label{sec:GeneratorsForGenusOneSkeinAlgebras}

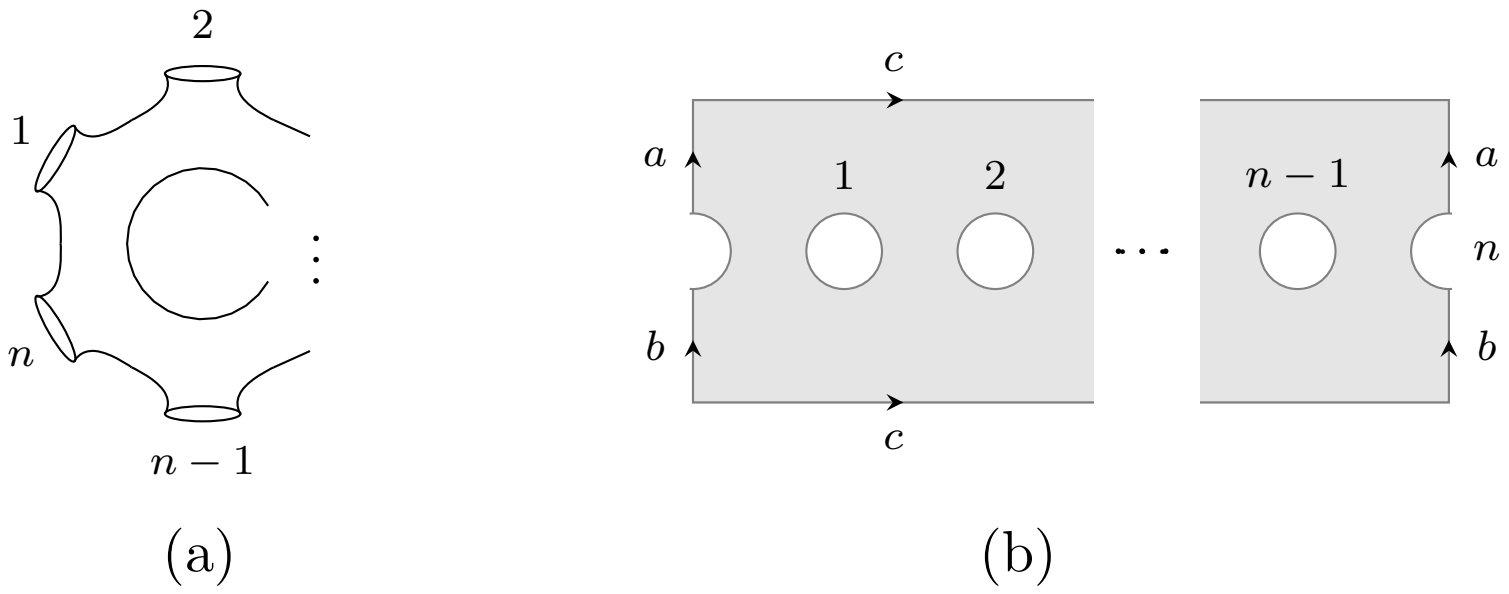
\begin{figure}[ht]
\begin{subfigure}{0.3\textwidth}
\begin{center}
\begin{tikzpicture}
\clip(-1.55,-1.55) rectangle (1.55,1.55);
\draw[black, thin, rotate=90] (1.125,0) ellipse (0.05 and 0.25);
\draw[black, thin, rotate=150] (1.125,0) ellipse (0.05 and 0.25);
\draw[black, thin, rotate=-150] (1.125,0) ellipse (0.05 and 0.25);
\draw[black, thin, rotate=-90] (1.125,0) ellipse (0.05 and 0.25);
\draw [thin,domain=30:330] plot ({0.5*cos(\x)}, {0.5*sin(\x)});
\draw[black, thin] plot [smooth, tension=1] coordinates { (-0.94,0) (-0.97,0.26) (-1.10,0.35)};
\draw[black, thin] plot [smooth, tension=1] coordinates { (-0.94,0) (-0.97,-0.26) (-1.10,-0.35)};
\draw[black, thin] plot [smooth, tension=1] coordinates { (-0.47,0.818) (-0.71,0.71) (-0.85,0.78)};
\draw[black, thin] plot [smooth, tension=1] coordinates { (-0.47,-0.818) (-0.71,-0.71) (-0.85,-0.78)};
\draw[black, thin] plot [smooth, tension=1] coordinates { (0.47,0.818) (0.71,0.71)};
\draw[black, thin] plot [smooth, tension=1] coordinates { (0.47,-0.818) (0.71,-0.71)};
\draw[black, thin] plot [smooth, tension=1] coordinates { (-0.47,0.818) (-0.26,0.97) (-0.25,1.125)};
\draw[black, thin] plot [smooth, tension=1] coordinates { (0.47,0.818) (0.26,0.97) (0.25,1.125)};
\draw[black, thin] plot [smooth, tension=1] coordinates { (-0.47,-0.818) (-0.26,-0.97) (-0.25,-1.125)};
\draw[black, thin] plot [smooth, tension=1] coordinates { (0.47,-0.818) (0.26,-0.97) (0.25,-1.125)};
\node at (0.75,0) {\footnotesize $\vdots$};
\node at (-1.2,0.75) {\tiny $1$};
\node at (0,1.45) {\tiny $2$};
\node at (0,-1.45) {\tiny $n-1$};
\node at (-1.2,-0.75) {\tiny $n$};
\end{tikzpicture}
\end{center}
\caption{\label{subfig:puncturedtorus}}
\end{subfigure}
\begin{subfigure}{0.3\textwidth}
\begin{center}
\begin{tikzpicture}
\begin{scope}
\clip (-3.02,-1.5) rectangle (2.02,1.5);
\draw[fill=gray,opacity=0.2] (-3,1) rectangle (2,-1);
\draw[gray] (-3,1) rectangle (2,-1);
\draw[gray,fill=white] (-3,0) circle (0.25);
\draw[gray,fill=white] (-2,0) circle (0.25);
\draw[gray,fill=white] (-1,0) circle (0.25);
\draw[gray,fill=white] (1,0) circle (0.25);
\draw[gray,fill=white] (2,0) circle (0.25);
\end{scope}
\draw[gray,decorate,decoration={markings,mark=at position 0.525 with {\arrow{stealth}}}] (-3,1) -- (-0.35,1);
\draw[gray,decorate,decoration={markings,mark=at position 0.525 with {\arrow{stealth}}}] (-3,-1) -- (-0.35,-1);
\draw[gray,decorate,decoration={markings,mark=at position 0.55 with {\arrow{stealth}}}] (-3,0.25) -- (-3,1);
\draw[gray,decorate,decoration={markings,mark=at position 0.55 with {\arrow{stealth}}}] (-3,-1) -- (-3,-0.25);
\draw[gray,decorate,decoration={markings,mark=at position 0.55 with {\arrow{stealth}}}] (2,0.25) -- (2,1);
\draw[gray,decorate,decoration={markings,mark=at position 0.55 with {\arrow{stealth}}}] (2,-1) -- (2,-0.25);
\fill[white] (-0.35,-1.05) rectangle (0.35,1.1);
\node at (0,0) {\footnotesize $\dots$};
\node at (-2,0.5) {\tiny $1$};
\node at (-1,0.5) {\tiny $2$};
\node at (1,0.5) {\tiny $n-1$};
\node at (2.25,0) {\tiny $n$};
\draw[white, ultra thick] (-3.05,0.26) -- (-3.05,-0.26);
\draw[white, ultra thick] (2.05,0.26) -- (2.05,-0.26);
\node at (0,0) {\tiny $\dots$};
\node at (-1.675,1.25) {\tiny $c$};
\node at (-1.675,-1.25) {\tiny $c$};
\node at (-3.25,0.625) {\tiny $a$};
\node at (2.25,0.625) {\tiny $a$};
\node at (-3.25,-0.625) {\tiny $b$};
\node at (2.25,-0.625) {\tiny $b$};
\end{tikzpicture}
\end{center}
\caption{\label{subfig:planarview}}
\end{subfigure}
\caption{A surface of genus one.\label{fig:puncturedtorus}}
\end{figure}

Let us write $S=S_{1,n}$ for an oriented surface of genus one with $n>1$ boundary components and let us number the boundary components by the integers $1,\dots,n$ as illustrated in Figure~\ref{subfig:puncturedtorus}. When doing calculations in the skein algebra of~$S$, it is useful to think of~$S$ as the surface obtained by identifying opposite sides of a rectangle and removing $n$ open disks with pairwise disjoint closures in the resulting surface. This is illustrated in Figure~\ref{subfig:planarview}. Here the orientation of the surface is induced by the standard orientation of the plane in which it is drawn and we identify the segments on the top and bottom and the segments on the left and right of the gray shaded region in the manner indicated in the figure.

\begin{figure}[ht]
\begin{subfigure}{0.2\textwidth}
\begin{center}
\begin{tikzpicture}[baseline=(current bounding box.center),scale=0.8]
\draw[gray] (-1.75,0.75) -- (-1.75,0.25);
\draw[gray] (1.75,0.25) -- (1.75,0.75);
\fill [gray, opacity=0.2] (1.75,0.75) -- plot[domain=0:104.478] ({0.35+1.4*cos(\x)}, {0.75+1.4*sin(\x)}) -- plot[domain=104.478:146.797] ({-0.35-1.4*cos(\x)}, {0.75+1.4*sin(\x)}) -- plot[domain=0:61.87293] ({0.35+0.9*cos(61.87293-\x)}, {0.75+0.9*sin(61.87293-\x)}) -- (1.25,0.75) -- (1.05,0.75) -- plot[domain=0:180] ({-0.35+1.4*cos(\x)}, {0.75+1.4*sin(\x)}) -- (-1.75,0.75) -- (-1.75,0.25) -- (1.75,0.25) -- (1.75,0.75) -- cycle;
\draw[gray, domain=0:104.478, variable=\x] plot ({0.35+1.4*cos(\x)}, {0.75+1.4*sin(\x)});
\draw[gray, domain=0:61.87293, variable=\x] plot ({0.35+0.9*cos(61.87293-\x)}, {0.75+0.9*sin(61.87293-\x)});
\draw[gray] (1.25,0.75) -- (1.05,0.75);
\fill [white] (-1.25,0.75) -- plot[domain=0:61.87293] ({-0.35+0.9*cos(180-\x)}, {0.75+0.9*sin(180-\x)}) -- plot[domain=146.797:180] ({0.35+1.4*cos(\x)}, {0.75+1.4*sin(\x)}) -- (-1.05,0.75) -- cycle;
\fill [white] (-0.55,0.75) -- plot[domain=0:61.87293] ({-0.35+0.9*cos(\x)}, {0.75+0.9*sin(\x)}) -- plot[domain=112.885:180] ({0.35+0.9*cos(\x)}, {0.75+0.9*sin(\x)}) -- cycle;
\draw[gray, domain=0:180, variable=\x] plot ({-0.35+1.4*cos(\x)}, {0.75+1.4*sin(\x)});
\draw[gray, domain=0:180, variable=\x] plot ({-0.35+0.9*cos(\x)}, {0.75+0.9*sin(\x)});
\draw[gray, domain=112.885:180, variable=\x] plot ({0.35+0.9*cos(\x)}, {0.75+0.9*sin(\x)});
\draw[gray, domain=146.797:180, variable=\x] plot ({0.35+1.4*cos(\x)}, {0.75+1.4*sin(\x)});
\draw[gray] (-0.55,0.75) -- (0.55,0.75);
\draw[gray] (-1.25,0.75) -- (-1.05,0.75);
\draw[black, thick] (-1.525,0.25) -- (-1.525,0.75) plot[domain=0:180] ({-0.375+1.15*cos(\x)}, {0.75+1.15*sin(\x)}) {[rounded corners=5pt] (0.775,0.75) -- (0.775,0.5) -- (-0.8,0.5) -- (-0.8,0.75)} plot[domain=128.50:180] ({0.35+1.15*cos(\x)}, {0.75+1.15*sin(\x)});
\draw[black, thick] plot[domain=0:87.114] ({0.375+1.15*cos(\x)}, {0.75+1.15*sin(\x)}) (1.525,0.75) -- (1.525,0.25);
\node at (0,0) {\tiny $\vdots$};
\end{tikzpicture}
\end{center}
\caption{\label{subfig:intersectboth}}
\end{subfigure}
\begin{subfigure}{0.2\textwidth}
\begin{center}
\begin{tikzpicture}[baseline=(current bounding box.center),scale=0.8]
\draw[gray] (-1.75,0.75) -- (-1.75,0.25);
\draw[gray] (1.75,0.25) -- (1.75,0.75);
\fill [gray, opacity=0.2] (1.75,0.75) -- plot[domain=0:104.478] ({0.35+1.4*cos(\x)}, {0.75+1.4*sin(\x)}) -- plot[domain=104.478:146.797] ({-0.35-1.4*cos(\x)}, {0.75+1.4*sin(\x)}) -- plot[domain=0:61.87293] ({0.35+0.9*cos(61.87293-\x)}, {0.75+0.9*sin(61.87293-\x)}) -- (1.25,0.75) -- (1.05,0.75) -- plot[domain=0:180] ({-0.35+1.4*cos(\x)}, {0.75+1.4*sin(\x)}) -- (-1.75,0.75) -- (-1.75,0.25) -- (1.75,0.25) -- (1.75,0.75) -- cycle;
\draw[gray, domain=0:104.478, variable=\x] plot ({0.35+1.4*cos(\x)}, {0.75+1.4*sin(\x)});
\draw[gray, domain=0:61.87293, variable=\x] plot ({0.35+0.9*cos(61.87293-\x)}, {0.75+0.9*sin(61.87293-\x)});
\draw[gray] (1.25,0.75) -- (1.05,0.75);
\fill [white] (-1.25,0.75) -- plot[domain=0:61.87293] ({-0.35+0.9*cos(180-\x)}, {0.75+0.9*sin(180-\x)}) -- plot[domain=146.797:180] ({0.35+1.4*cos(\x)}, {0.75+1.4*sin(\x)}) -- (-1.05,0.75) -- cycle;
\fill [white] (-0.55,0.75) -- plot[domain=0:61.87293] ({-0.35+0.9*cos(\x)}, {0.75+0.9*sin(\x)}) -- plot[domain=112.885:180] ({0.35+0.9*cos(\x)}, {0.75+0.9*sin(\x)}) -- cycle;
\draw[gray, domain=0:180, variable=\x] plot ({-0.35+1.4*cos(\x)}, {0.75+1.4*sin(\x)});
\draw[gray, domain=0:180, variable=\x] plot ({-0.35+0.9*cos(\x)}, {0.75+0.9*sin(\x)});
\draw[gray, domain=112.885:180, variable=\x] plot ({0.35+0.9*cos(\x)}, {0.75+0.9*sin(\x)});
\draw[gray, domain=146.797:180, variable=\x] plot ({0.35+1.4*cos(\x)}, {0.75+1.4*sin(\x)});
\draw[gray] (-0.55,0.75) -- (0.55,0.75);
\draw[gray] (-1.25,0.75) -- (-1.05,0.75);
\draw[black, thick] (-1.525,0.25) -- (-1.525,0.75) plot[domain=0:180] ({-0.375+1.15*cos(\x)}, {0.75+1.15*sin(\x)}) (0.775,0.75) -- (0.775,0.25);
\node at (0,0) {\tiny $\vdots$};
\end{tikzpicture}
\end{center}
\caption{\label{subfig:intersectleft}}
\end{subfigure}
\begin{subfigure}{0.4\textwidth}
\begin{center}
\begin{tikzpicture}[baseline=(current bounding box.center),scale=0.8]
\draw[gray] (-1.75,0.75) -- (-1.75,0.25);
\draw[gray] (1.75,0.25) -- (1.75,0.75);
\fill [gray, opacity=0.2] (1.75,0.75) -- plot[domain=0:104.478] ({0.35+1.4*cos(\x)}, {0.75+1.4*sin(\x)}) -- plot[domain=104.478:146.797] ({-0.35-1.4*cos(\x)}, {0.75+1.4*sin(\x)}) -- plot[domain=0:61.87293] ({0.35+0.9*cos(61.87293-\x)}, {0.75+0.9*sin(61.87293-\x)}) -- (1.25,0.75) -- (1.05,0.75) -- plot[domain=0:180] ({-0.35+1.4*cos(\x)}, {0.75+1.4*sin(\x)}) -- (-1.75,0.75) -- (-1.75,0.25) -- (1.75,0.25) -- (1.75,0.75) -- cycle;
\draw[gray, domain=0:104.478, variable=\x] plot ({0.35+1.4*cos(\x)}, {0.75+1.4*sin(\x)});
\draw[gray, domain=0:61.87293, variable=\x] plot ({0.35+0.9*cos(61.87293-\x)}, {0.75+0.9*sin(61.87293-\x)});
\draw[gray] (1.25,0.75) -- (1.05,0.75);
\fill [white] (-1.25,0.75) -- plot[domain=0:61.87293] ({-0.35+0.9*cos(180-\x)}, {0.75+0.9*sin(180-\x)}) -- plot[domain=146.797:180] ({0.35+1.4*cos(\x)}, {0.75+1.4*sin(\x)}) -- (-1.05,0.75) -- cycle;
\fill [white] (-0.55,0.75) -- plot[domain=0:61.87293] ({-0.35+0.9*cos(\x)}, {0.75+0.9*sin(\x)}) -- plot[domain=112.885:180] ({0.35+0.9*cos(\x)}, {0.75+0.9*sin(\x)}) -- cycle;
\draw[gray, domain=0:180, variable=\x] plot ({-0.35+1.4*cos(\x)}, {0.75+1.4*sin(\x)});
\draw[gray, domain=0:180, variable=\x] plot ({-0.35+0.9*cos(\x)}, {0.75+0.9*sin(\x)});
\draw[gray, domain=112.885:180, variable=\x] plot ({0.35+0.9*cos(\x)}, {0.75+0.9*sin(\x)});
\draw[gray, domain=146.797:180, variable=\x] plot ({0.35+1.4*cos(\x)}, {0.75+1.4*sin(\x)});
\draw[gray] (-0.55,0.75) -- (0.55,0.75);
\draw[gray] (-1.25,0.75) -- (-1.05,0.75);
\draw[black, thick] (-0.8,0.25) -- (-0.8,0.75) plot[domain=128.50:180] ({0.35+1.15*cos(\x)}, {0.75+1.15*sin(\x)});
\draw[black, thick] plot[domain=0:87.114] ({0.375+1.15*cos(\x)}, {0.75+1.15*sin(\x)}) (1.525,0.75) -- (1.525,0.25);
\node at (0,0) {\tiny $\vdots$};
\end{tikzpicture}
\quad
\begin{tikzpicture}[baseline=(current bounding box.center),scale=0.8]
\draw[gray] (-1.75,0.75) -- (-1.75,0.25);
\draw[gray] (1.75,0.25) -- (1.75,0.75);
\fill [gray, opacity=0.2] (1.75,0.75) -- plot[domain=0:104.478] ({0.35+1.4*cos(\x)}, {0.75+1.4*sin(\x)}) -- plot[domain=104.478:146.797] ({-0.35-1.4*cos(\x)}, {0.75+1.4*sin(\x)}) -- plot[domain=0:61.87293] ({0.35+0.9*cos(61.87293-\x)}, {0.75+0.9*sin(61.87293-\x)}) -- (1.25,0.75) -- (1.05,0.75) -- plot[domain=0:180] ({-0.35+1.4*cos(\x)}, {0.75+1.4*sin(\x)}) -- (-1.75,0.75) -- (-1.75,0.25) -- (1.75,0.25) -- (1.75,0.75) -- cycle;
\draw[gray, domain=0:104.478, variable=\x] plot ({0.35+1.4*cos(\x)}, {0.75+1.4*sin(\x)});
\draw[gray, domain=0:61.87293, variable=\x] plot ({0.35+0.9*cos(61.87293-\x)}, {0.75+0.9*sin(61.87293-\x)});
\draw[gray] (1.25,0.75) -- (1.05,0.75);
\fill [white] (-1.25,0.75) -- plot[domain=0:61.87293] ({-0.35+0.9*cos(180-\x)}, {0.75+0.9*sin(180-\x)}) -- plot[domain=146.797:180] ({0.35+1.4*cos(\x)}, {0.75+1.4*sin(\x)}) -- (-1.05,0.75) -- cycle;
\fill [white] (-0.55,0.75) -- plot[domain=0:61.87293] ({-0.35+0.9*cos(\x)}, {0.75+0.9*sin(\x)}) -- plot[domain=112.885:180] ({0.35+0.9*cos(\x)}, {0.75+0.9*sin(\x)}) -- cycle;
\draw[gray, domain=0:180, variable=\x] plot ({-0.35+1.4*cos(\x)}, {0.75+1.4*sin(\x)});
\draw[gray, domain=0:180, variable=\x] plot ({-0.35+0.9*cos(\x)}, {0.75+0.9*sin(\x)});
\draw[gray, domain=112.885:180, variable=\x] plot ({0.35+0.9*cos(\x)}, {0.75+0.9*sin(\x)});
\draw[gray, domain=146.797:180, variable=\x] plot ({0.35+1.4*cos(\x)}, {0.75+1.4*sin(\x)});
\draw[gray] (-0.55,0.75) -- (0.55,0.75);
\draw[gray] (-1.25,0.75) -- (-1.05,0.75);
\node at (0,0) {\tiny $\vdots$};
\end{tikzpicture}
\end{center}
\caption{\label{subfig:intersectrightnone}}
\end{subfigure}
\caption{Good curves on a surface of genus one.\label{fig:goodcurve}}
\end{figure}
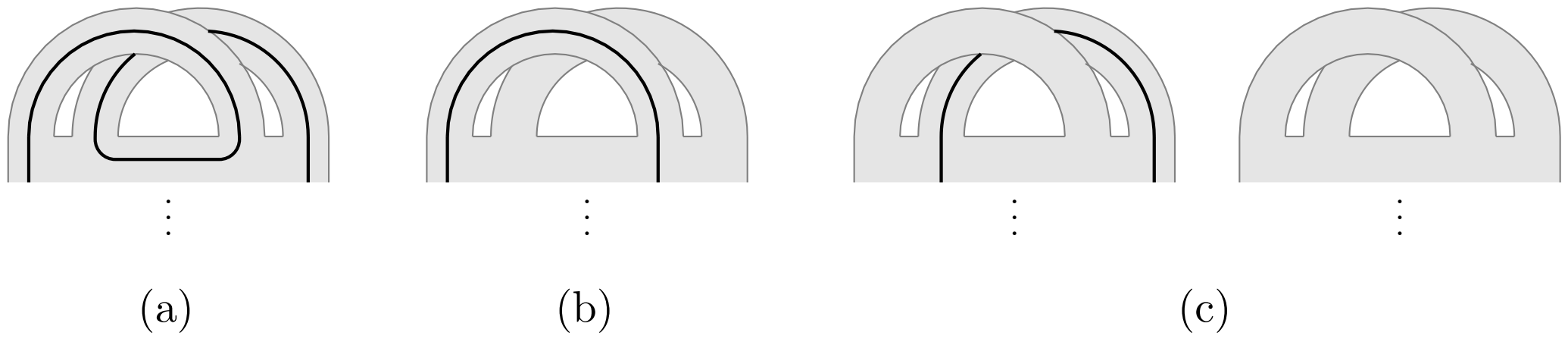

Bullock~\cite{B99} considered another realization of this surface, illustrated on the right hand side of Figure~\ref{fig:altpuncturedtorus}. This figure also depicts an orientation-preserving homeomorphism identifying this surface with the one in Figure~\ref{subfig:planarview}. Following~\cite{B99}, we say that a simple closed curve $\gamma\subset S$ on this surface is ``good'' if the intersection of~$\gamma$ with the top part of the surface looks like one of the pictures in Figure~\ref{fig:goodcurve}.

\begin{figure}[ht]
\[
\begin{tikzpicture}[baseline=(current bounding box.center),scale=0.8]
\begin{scope}
\clip (-2.02,-1.45) rectangle (2.02,1.45);
\draw[fill=gray,opacity=0.2] (-2,1) rectangle (2,-1);
\draw[gray] plot [smooth, tension=0.5] coordinates { (-2,0) (-1.25,0.5) (1.25,0.5) (2,0) }; 
\draw[gray] (-2,1) rectangle (2,-1);
\draw[gray,fill=white] (-2,0) circle (0.25);
\draw[gray,fill=white] (-1,0) circle (0.25);
\draw[gray,fill=white] (1,0) circle (0.25);
\draw[gray,fill=white] (2,0) circle (0.25);
\end{scope}
\draw[gray,decorate,decoration={markings,mark=at position 0.55 with {\arrow{stealth}}}] (-2,1) -- (-0.35,1);
\draw[gray,decorate,decoration={markings,mark=at position 0.55 with {\arrow{stealth}}}] (-2,-1) -- (-0.35,-1);
\draw[gray,decorate,decoration={markings,mark=at position 0.55 with {\arrow{stealth}}}] (-2,0.25) -- (-2,1);
\draw[gray,decorate,decoration={markings,mark=at position 0.55 with {\arrow{stealth}}}] (-2,-1) -- (-2,-0.25);
\draw[gray,decorate,decoration={markings,mark=at position 0.55 with {\arrow{stealth}}}] (2,0.25) -- (2,1);
\draw[gray,decorate,decoration={markings,mark=at position 0.55 with {\arrow{stealth}}}] (2,-1) -- (2,-0.25);
\fill[white] (-0.35,-1.45) rectangle (0.35,1.45);
\draw[white, ultra thick] (-2.05,0.26) -- (-2.05,-0.26);
\draw[white, ultra thick] (2.05,0.26) -- (2.05,-0.26);
\node at (0,0) {\tiny $\dots$};
\node at (-1.175,1.25) {\tiny $c$};
\node at (-1.175,-1.25) {\tiny $c$};
\node at (-2.25,0.625) {\tiny $a$};
\node at (2.25,0.625) {\tiny $a$};
\node at (-2.25,-0.625) {\tiny $b$};
\node at (2.25,-0.625) {\tiny $b$};
\node at (-1.5,0.65) {\tiny $d$};
\end{tikzpicture}
\;\;
\cong
\;\;
\begin{tikzpicture}[baseline=(current bounding box.center),scale=0.8]
\begin{scope}
\clip (-2.02,-1.02) rectangle (2.02,1.02);
\draw[fill=gray,opacity=0.2] (-2,1) rectangle (2,-1);
\draw[gray] plot [smooth, tension=0.5] coordinates { (-2,0) (-1.25,-0.5) (1.25,-0.5) (2,0) }; 
\draw[gray] (-2,1) rectangle (2,-1);
\draw[gray,fill=white] (-2,1) circle (0.25);
\draw[gray,fill=white] (-2,-1) circle (0.25);
\draw[gray,fill=white] (-1,0) circle (0.25);
\draw[gray,fill=white] (1,0) circle (0.25);
\draw[gray,fill=white] (2,1) circle (0.25);
\draw[gray,fill=white] (2,-1) circle (0.25);
\end{scope}
\draw[gray,decorate,decoration={markings,mark=at position 0.55 with {\arrow{stealth}}}] (-2,1) -- (-0.35,1);
\draw[gray,decorate,decoration={markings,mark=at position 0.55 with {\arrow{stealth}}}] (-2,-1) -- (-0.35,-1);
\draw[gray,decorate,decoration={markings,mark=at position 0.55 with {\arrow{stealth}}}] (-2,0) -- (-2,0.75);
\draw[gray,decorate,decoration={markings,mark=at position 0.55 with {\arrow{stealth}}}] (-2,-0.75) -- (-2,0);
\draw[gray,decorate,decoration={markings,mark=at position 0.55 with {\arrow{stealth}}}] (2,0) -- (2,0.75);
\draw[gray,decorate,decoration={markings,mark=at position 0.55 with {\arrow{stealth}}}] (2,-0.75) -- (2,0);
\fill[white] (-0.35,-1.45) rectangle (0.35,1.45);
\draw[white, ultra thick] (-2.05,0.26) -- (-2.05,-0.26);
\draw[white, ultra thick] (2.05,0.26) -- (2.05,-0.26);
\node at (0,0) {\tiny $\dots$};
\node at (-1.175,1.25) {\tiny $d$};
\node at (-1.175,-1.25) {\tiny $d$};
\node at (-2.25,0.375) {\tiny $b$};
\node at (2.25,0.375) {\tiny $b$};
\node at (-2.25,-0.375) {\tiny $a$};
\node at (2.25,-0.375) {\tiny $a$};
\node at (-1.5,-0.65) {\tiny $c$};
\end{tikzpicture}
\;\;
\cong
\;\;
\begin{tikzpicture}[baseline=(current bounding box.center),scale=0.8]
\draw[gray] (-1.75,1) {[rounded corners=15pt] -- (-1.75,-0.75) -- (1.75,-0.75)} -- (1.75,1) -- (1.25,1) -- (1.25,0.75) -- (1.05,0.75) -- (1.05,1) -- (0.55,1) -- (0.55,0.75) -- (-0.55,0.75) -- (-0.55,1) -- (-1.05,1) -- (-1.05,0.75) -- (-1.25,0.75) -- (-1.25,1) -- cycle;
\fill[gray, opacity=0.2] (-1.75,1) {[rounded corners=15pt] -- (-1.75,-0.75) -- (1.75,-0.75)} -- (1.75,1) -- (1.25,1) -- (1.25,0.75) -- (1.05,0.75) -- (1.05,1) -- (0.55,1) -- (0.55,0.75) -- (-0.55,0.75) -- (-0.55,1) -- (-1.05,1) -- (-1.05,0.75) -- (-1.25,0.75) -- (-1.25,1) -- cycle;
\draw[gray] plot [smooth, tension=0.5] coordinates { (-1.5,1) (-1.25,0.5) (0.55,0.5) (0.8,1) }; 
\draw[gray,decorate,decoration={markings,mark=at position 0.7 with {\arrow{stealth}}}] (-1.25,1) -- (-1.5,1);
\draw[gray,decorate,decoration={markings,mark=at position 0.7 with {\arrow{stealth}}}] (-1.5,1) -- (-1.75,1);
\draw[gray,decorate,decoration={markings,mark=at position 0.6 with {\arrow{stealth}}}] (-0.55,1) -- (-1.05,1);
\draw[gray,decorate,decoration={markings,mark=at position 0.7 with {\arrow{stealth}}}] (0.55,1) -- (0.8,1);
\draw[gray,decorate,decoration={markings,mark=at position 0.7 with {\arrow{stealth}}}] (0.8,1) -- (1.05,1);
\draw[gray,decorate,decoration={markings,mark=at position 0.6 with {\arrow{stealth}}}] (1.25,1) -- (1.75,1);
\draw[gray,fill=white] (-1,0) circle (0.25);
\draw[gray,fill=white] (1,0) circle (0.25);
\fill[white] (-0.35,-1.45) rectangle (0.35,1.45);
\node at (0,0) {\tiny $\dots$};
\node at (-1.667,1.25) {\tiny $b$};
\node at (-1.416,1.215) {\tiny $a$};
\node at (1.5,1.25) {\tiny $d$};
\node at (0.717,1.215) {\tiny $a$};
\node at (0.883,1.25) {\tiny $b$};
\node at (-0.8,1.25) {\tiny $d$};
\node at (-1.5,0.45) {\tiny $c$};
\end{tikzpicture}
\;\;
\cong
\;\;
\begin{tikzpicture}[baseline=(current bounding box.center),scale=0.8]
\draw[gray] (-1.75,0.75) {[rounded corners=15pt] -- (-1.75,-0.75) -- (1.75,-0.75)} -- (1.75,0.75);
\fill [gray, opacity=0.2] (1.75,0.75) -- plot[domain=0:104.478] ({0.35+1.4*cos(\x)}, {0.75+1.4*sin(\x)}) -- plot[domain=104.478:146.797] ({-0.35-1.4*cos(\x)}, {0.75+1.4*sin(\x)}) -- plot[domain=0:61.87293] ({0.35+0.9*cos(61.87293-\x)}, {0.75+0.9*sin(61.87293-\x)}) -- (1.25,0.75) -- (1.05,0.75) -- plot[domain=0:180] ({-0.35+1.4*cos(\x)}, {0.75+1.4*sin(\x)}) -- (-1.75,0.75) {[rounded corners=15pt] -- (-1.75,-0.75) -- (1.75,-0.75)} -- (1.75,0.75) -- cycle;
\draw[gray, domain=0:104.478, variable=\x] plot ({0.35+1.4*cos(\x)}, {0.75+1.4*sin(\x)});
\draw[gray, domain=0:61.87293, variable=\x] plot ({0.35+0.9*cos(61.87293-\x)}, {0.75+0.9*sin(61.87293-\x)});
\draw[gray] (1.25,0.75) -- (1.05,0.75);
\fill [white] (-1.25,0.75) -- plot[domain=0:61.87293] ({-0.35+0.9*cos(180-\x)}, {0.75+0.9*sin(180-\x)}) -- plot[domain=146.797:180] ({0.35+1.4*cos(\x)}, {0.75+1.4*sin(\x)}) -- (-1.05,0.75) -- cycle;
\fill [white] (-0.55,0.75) -- plot[domain=0:61.87293] ({-0.35+0.9*cos(\x)}, {0.75+0.9*sin(\x)}) -- plot[domain=112.885:180] ({0.35+0.9*cos(\x)}, {0.75+0.9*sin(\x)}) -- cycle;
\draw[gray, domain=0:180, variable=\x] plot ({-0.35+1.4*cos(\x)}, {0.75+1.4*sin(\x)});
\draw[gray, domain=0:180, variable=\x] plot ({-0.35+0.9*cos(\x)}, {0.75+0.9*sin(\x)});
\draw[gray, domain=112.885:180, variable=\x] plot ({0.35+0.9*cos(\x)}, {0.75+0.9*sin(\x)});
\draw[gray, domain=146.797:180, variable=\x] plot ({0.35+1.4*cos(\x)}, {0.75+1.4*sin(\x)});
\draw[gray] (0.35,0.75) -- (0.55,0.75);
\draw[gray] (-0.35,0.75) -- (-0.55,0.75);
\draw[gray] (-1.25,0.75) -- (-1.05,0.75);
\draw[gray,fill=white] (-1,0) circle (0.25);
\draw[gray,fill=white] (1,0) circle (0.25);
\fill[white] (-0.35,-1.05) rectangle (0.35,0.76);
\node at (0,0) {\tiny $\dots$};
\end{tikzpicture}
\]
\caption{Alternative realization of a surface of genus one.\label{fig:altpuncturedtorus}}
\end{figure}
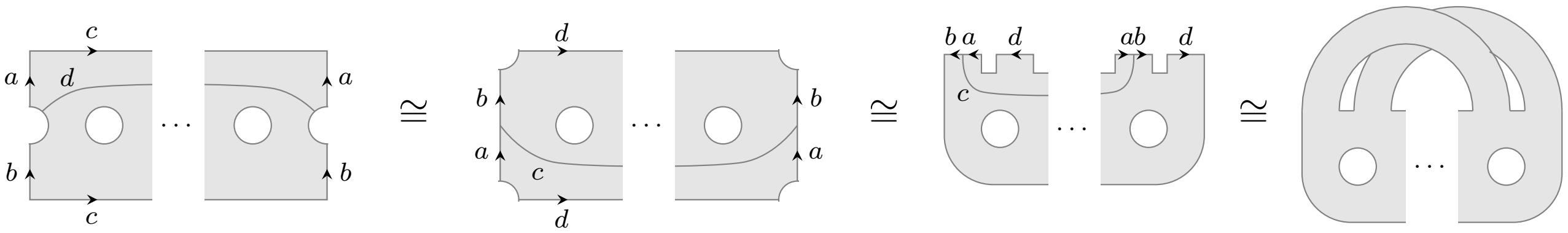

\begin{theorem}[\cite{B99}]
\label{thm:Bullock}
$\Sk_A(S)$ is generated as a $\mathbb{C}[A^{\pm1}]$-algebra by good curves.
\end{theorem}

Theorem~\ref{thm:Bullock} implies in particular that the relative skein algebra $\mathscr{S}_{A,\boldsymbol{\lambda}}(S)$ is generated as a $\mathbb{C}(A,\lambda_1,\dots,\lambda_n)$-algebra by good curves.

\begin{figure}[ht]
\begin{subfigure}{0.25\textwidth}
\begin{center}
\begin{tikzpicture}[baseline=(current bounding box.center)]
\begin{scope}
\clip (-1.52,-1.45) rectangle (1.52,1.45);
\draw[fill=gray,opacity=0.2] (-1.5,1) rectangle (1.5,-1);
\draw[gray] (-1.5,1) rectangle (1.5,-1);
\draw[gray,fill=white] (-1.5,0) circle (0.25);
\draw[gray,fill=white] (1.5,0) circle (0.25);
\end{scope}
\draw[gray,decorate,decoration={markings,mark=at position 0.55 with {\arrow{stealth}}}] (-1.5,1) -- (-0.35,1);
\draw[gray,decorate,decoration={markings,mark=at position 0.55 with {\arrow{stealth}}}] (-1.5,-1) -- (-0.35,-1);
\draw[gray,decorate,decoration={markings,mark=at position 0.55 with {\arrow{stealth}}}] (-1.5,0.25) -- (-1.5,1);
\draw[gray,decorate,decoration={markings,mark=at position 0.55 with {\arrow{stealth}}}] (-1.5,-1) -- (-1.5,-0.25);
\draw[gray,decorate,decoration={markings,mark=at position 0.55 with {\arrow{stealth}}}] (1.5,0.25) -- (1.5,1);
\draw[gray,decorate,decoration={markings,mark=at position 0.55 with {\arrow{stealth}}}] (1.5,-1) -- (1.5,-0.25);
\draw[black, thick] plot [smooth, tension=0.5] coordinates { (-1,1) (-0.9,0.7) (-0.7,0.55) (-0.35,0.5) (0,0.5) (1,0.5) (1.5,0.5) }; 
\fill[white] (-0.35,-1.45) rectangle (0.35,1.45);
\draw[black, thick] plot [smooth, tension=0.5] coordinates { (-1.5,0.5) (-1.25,0.4) (-1.05,0.1) (-1,-0.5) (-1,-1) }; 
\fill[white] (-0.35,-1.45) rectangle (0.35,1.45);
\draw[white, ultra thick] (-1.55,0.26) -- (-1.55,-0.26);
\draw[white, ultra thick] (1.55,0.26) -- (1.55,-0.26);
\node at (0,0) {\tiny $\dots$};
\node at (-0.925,1.25) {\tiny $c$};
\node at (-0.925,-1.25) {\tiny $c$};
\node at (-1.75,0.625) {\tiny $a$};
\node at (1.75,0.625) {\tiny $a$};
\node at (-1.75,-0.625) {\tiny $b$};
\node at (1.75,-0.625) {\tiny $b$};
\end{tikzpicture}
\end{center}
\caption{\label{subfig:odda}}
\end{subfigure}
\begin{subfigure}{0.25\textwidth}
\begin{center}
\begin{tikzpicture}[baseline=(current bounding box.center)]
\begin{scope}
\clip (-1.52,-1.45) rectangle (1.52,1.45);
\draw[fill=gray,opacity=0.2] (-1.5,1) rectangle (1.5,-1);
\draw[gray] (-1.5,1) rectangle (1.5,-1);
\draw[gray,fill=white] (-1.5,0) circle (0.25);
\draw[gray,fill=white] (1.5,0) circle (0.25);
\end{scope}
\draw[black, thick] (-1.5,0.5) -- (1.5,0.5);
\draw[gray,decorate,decoration={markings,mark=at position 0.55 with {\arrow{stealth}}}] (-1.5,1) -- (-0.35,1);
\draw[gray,decorate,decoration={markings,mark=at position 0.55 with {\arrow{stealth}}}] (-1.5,-1) -- (-0.35,-1);
\draw[gray,decorate,decoration={markings,mark=at position 0.55 with {\arrow{stealth}}}] (-1.5,0.25) -- (-1.5,1);
\draw[gray,decorate,decoration={markings,mark=at position 0.55 with {\arrow{stealth}}}] (-1.5,-1) -- (-1.5,-0.25);
\draw[gray,decorate,decoration={markings,mark=at position 0.55 with {\arrow{stealth}}}] (1.5,0.25) -- (1.5,1);
\draw[gray,decorate,decoration={markings,mark=at position 0.55 with {\arrow{stealth}}}] (1.5,-1) -- (1.5,-0.25);
\fill[white] (-0.35,-1.45) rectangle (0.35,1.45);
\draw[white, ultra thick] (-1.55,0.26) -- (-1.55,-0.26);
\draw[white, ultra thick] (1.55,0.26) -- (1.55,-0.26);
\node at (0,0) {\tiny $\dots$};
\node at (-0.925,1.25) {\tiny $c$};
\node at (-0.925,-1.25) {\tiny $c$};
\node at (-1.75,0.625) {\tiny $a$};
\node at (1.75,0.625) {\tiny $a$};
\node at (-1.75,-0.625) {\tiny $b$};
\node at (1.75,-0.625) {\tiny $b$};
\end{tikzpicture}
\end{center}
\caption{\label{subfig:oddb}}
\end{subfigure}
\begin{subfigure}{0.25\textwidth}
\begin{center}
\begin{tikzpicture}[baseline=(current bounding box.center)]
\begin{scope}
\clip (-1.52,-1.45) rectangle (1.52,1.45);
\draw[fill=gray,opacity=0.2] (-1.5,1) rectangle (1.5,-1);
\draw[gray] (-1.5,1) rectangle (1.5,-1);
\draw[gray,fill=white] (-1.5,0) circle (0.25);
\draw[gray,fill=white] (1.5,0) circle (0.25);
\end{scope}
\draw[gray,decorate,decoration={markings,mark=at position 0.55 with {\arrow{stealth}}}] (-1.5,1) -- (-0.35,1);
\draw[gray,decorate,decoration={markings,mark=at position 0.55 with {\arrow{stealth}}}] (-1.5,-1) -- (-0.35,-1);
\draw[gray,decorate,decoration={markings,mark=at position 0.55 with {\arrow{stealth}}}] (-1.5,0.25) -- (-1.5,1);
\draw[gray,decorate,decoration={markings,mark=at position 0.55 with {\arrow{stealth}}}] (-1.5,-1) -- (-1.5,-0.25);
\draw[gray,decorate,decoration={markings,mark=at position 0.55 with {\arrow{stealth}}}] (1.5,0.25) -- (1.5,1);
\draw[gray,decorate,decoration={markings,mark=at position 0.55 with {\arrow{stealth}}}] (1.5,-1) -- (1.5,-0.25);
\fill[white] (-0.35,-1.45) rectangle (0.35,1.45);
\draw[white, ultra thick] (-1.55,0.26) -- (-1.55,-0.26);
\draw[white, ultra thick] (1.55,0.26) -- (1.55,-0.26);
\node at (0,0) {\tiny $\dots$};
\node at (-0.925,1.25) {\tiny $c$};
\node at (-0.925,-1.25) {\tiny $c$};
\node at (-1.75,0.625) {\tiny $a$};
\node at (1.75,0.625) {\tiny $a$};
\node at (-1.75,-0.625) {\tiny $b$};
\node at (1.75,-0.625) {\tiny $b$};
\end{tikzpicture}
\end{center}
\caption{\label{subfig:even}}
\end{subfigure}
\caption{Skein algebra generators.\label{fig:skeingenerators}}
\end{figure}
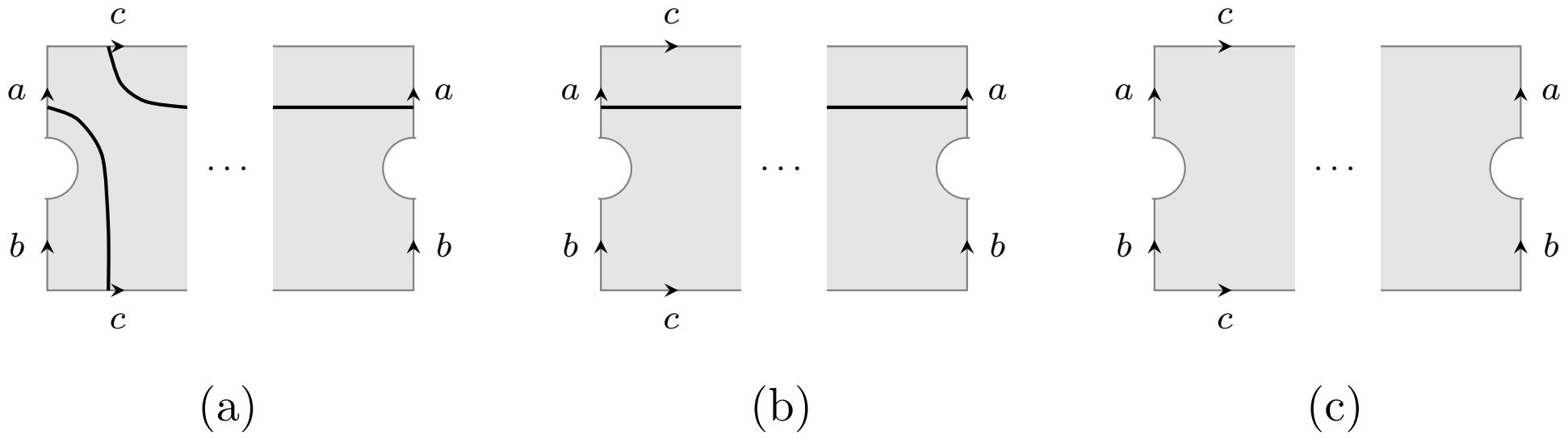

\begin{lemma}
\label{lem:generateskein}
$\mathscr{S}_{A,\boldsymbol{\lambda}}(S)$ is generated as a $\mathbb{C}(A,\lambda_1,\dots,\lambda_n)$-algebra by curves $\gamma\subset S$ such that the intersection of~$\gamma$ with a small neighborhood of the union of the $n$th boundary component and the segments labeled $a$ and~$b$ in Figure~\ref{subfig:planarview} looks like one of the pictures in Figure~\ref{fig:skeingenerators}.
\end{lemma}

\begin{proof}
One can check that a curve of the type illustrated in Figures~\ref{subfig:intersectboth},~\ref{subfig:intersectleft}, or~\ref{subfig:intersectrightnone} corresponds, under the homeomorphism indicated in Figure~\ref{fig:altpuncturedtorus}, to a curve of the type illustrated in Figures~\ref{subfig:odda},~\ref{subfig:oddb}, or~\ref{subfig:even}, respectively. Hence the lemma follows from Theorem~\ref{thm:Bullock}.
\end{proof}

\subsection{A subalgebra of the genus one skein algebra}
\label{sec:ASubalgebraOfTheGenusOneSkeinAlgebra}

\begin{figure}[ht]
\begin{subfigure}{\textwidth}
\begin{center}
\begin{tikzpicture}
\begin{scope}
\clip (-3.02,-1) rectangle (2.02,1.5);
\draw[fill=gray,opacity=0.2] (-3,1) rectangle (2,-1);
\draw[gray] (-3,1) rectangle (2,-1);
\draw[gray,fill=white] (-3,0) circle (0.25);
\draw[gray,fill=white] (-2,0) circle (0.25);
\draw[gray,fill=white] (-1,0) circle (0.25);
\draw[gray,fill=white] (1,0) circle (0.25);
\draw[gray,fill=white] (2,0) circle (0.25);
\draw[black, thick] (-3.5,0) ellipse (0.9 and 0.5); 
\draw[black, thick] (-2.5,0) ellipse (0.9 and 0.5); 
\draw[black, thick] (-1.5,0) ellipse (0.9 and 0.5); 
\begin{scope}
\clip (-1.5,-0.55) rectangle (0,0.55);
\draw[black, thick] (-0.5,0) ellipse (0.9 and 0.5); 
\end{scope}
\begin{scope}
\clip (0,-0.55) rectangle (1.5,0.55);
\draw[black, thick] (0.5,0) ellipse (0.9 and 0.5); 
\end{scope}
\draw[black, thick] (1.5,0) ellipse (0.9 and 0.5); 
\draw[black, thick] (2.5,0) ellipse (0.9 and 0.5); 
\end{scope}
\draw[gray,decorate,decoration={markings,mark=at position 0.525 with {\arrow{stealth}}}] (-3,1) -- (-0.35,1);
\draw[gray,decorate,decoration={markings,mark=at position 0.525 with {\arrow{stealth}}}] (-3,-1) -- (-0.35,-1);
\draw[gray,decorate,decoration={markings,mark=at position 0.55 with {\arrow{stealth}}}] (-3,0.25) -- (-3,1);
\draw[gray,decorate,decoration={markings,mark=at position 0.55 with {\arrow{stealth}}}] (-3,-1) -- (-3,-0.25);
\draw[gray,decorate,decoration={markings,mark=at position 0.55 with {\arrow{stealth}}}] (2,0.25) -- (2,1);
\draw[gray,decorate,decoration={markings,mark=at position 0.55 with {\arrow{stealth}}}] (2,-1) -- (2,-0.25);
\fill[white] (-0.35,-1.05) rectangle (0.35,1.1);
\node at (0,0) {\tiny $\dots$};
\node at (-1.675,1.25) {\tiny $c$};
\node at (-1.675,-1.25) {\tiny $c$};
\node at (-3.25,0.625) {\tiny $a$};
\node at (2.25,0.625) {\tiny $a$};
\node at (-3.25,-0.625) {\tiny $b$};
\node at (2.25,-0.625) {\tiny $b$};
\node at (-2.5,0.7) {\tiny $\sigma_n$};
\node at (-1.5,0.7) {\tiny $\sigma_1$};
\node at (-0.5,0.7) {\tiny $\sigma_2$};
\node at (1.5,0.7) {\tiny $\sigma_{n-1}$};
\draw[white, ultra thick] (-3.05,0.26) -- (-3.05,-0.26);
\draw[white, ultra thick] (2.05,0.26) -- (2.05,-0.26);
\end{tikzpicture}
\end{center}
\caption{\label{subfig:sigma}}
\end{subfigure}
\begin{subfigure}{\textwidth}
\begin{center}
\begin{tikzpicture}
\begin{scope}
\clip (-3.02,-1) rectangle (2.02,1.5);
\draw[fill=gray,opacity=0.2] (-3,1) rectangle (2,-1);
\draw[gray] (-3,1) rectangle (2,-1);
\draw[gray,fill=white] (-3,0) circle (0.25);
\draw[gray,fill=white] (-2,0) circle (0.25);
\draw[gray,fill=white] (-1,0) circle (0.25);
\draw[gray,fill=white] (1,0) circle (0.25);
\draw[gray,fill=white] (2,0) circle (0.25);
\draw[black, thick] (-2.5,-1) -- (-2.5,1); 
\draw[black, thick] (-1.5,-1) -- (-1.5,1); 
\draw[black, thick] (-0.5,-1) -- (-0.5,1); 
\draw[black, thick] (0.5,-1) -- (0.5,1); 
\draw[black, thick] (1.5,-1) -- (1.5,1); 
\end{scope}
\draw[gray,decorate,decoration={markings,mark=at position 0.525 with {\arrow{stealth}}}] (-3,1) -- (-0.35,1);
\draw[gray,decorate,decoration={markings,mark=at position 0.525 with {\arrow{stealth}}}] (-3,-1) -- (-0.35,-1);
\draw[gray,decorate,decoration={markings,mark=at position 0.55 with {\arrow{stealth}}}] (-3,0.25) -- (-3,1);
\draw[gray,decorate,decoration={markings,mark=at position 0.55 with {\arrow{stealth}}}] (-3,-1) -- (-3,-0.25);
\draw[gray,decorate,decoration={markings,mark=at position 0.55 with {\arrow{stealth}}}] (2,0.25) -- (2,1);
\draw[gray,decorate,decoration={markings,mark=at position 0.55 with {\arrow{stealth}}}] (2,-1) -- (2,-0.25);
\fill[white] (-0.35,-1.05) rectangle (0.35,1.1);
\node at (0,0) {\tiny $\dots$};
\node at (-1.675,1.25) {\tiny $c$};
\node at (-1.675,-1.25) {\tiny $c$};
\node at (-3.25,0.625) {\tiny $a$};
\node at (2.25,0.625) {\tiny $a$};
\node at (-3.25,-0.625) {\tiny $b$};
\node at (2.25,-0.625) {\tiny $b$};
\node at (-2.75,0.7) {\tiny $\gamma_n$};
\node at (-1.75,0.7) {\tiny $\gamma_1$};
\node at (-0.75,0.7) {\tiny $\gamma_2$};
\node at (1.125,0.7) {\tiny $\gamma_{n-1}$};
\draw[white, ultra thick] (-3.05,0.26) -- (-3.05,-0.26);
\draw[white, ultra thick] (2.05,0.26) -- (2.05,-0.26);
\end{tikzpicture}
\end{center}
\caption{\label{subfig:gamma}}
\end{subfigure}
\caption{Generators for a subalgebra of~$\mathscr{S}_{A,\boldsymbol{\lambda}}(S)$.\label{fig:generators}}
\end{figure}
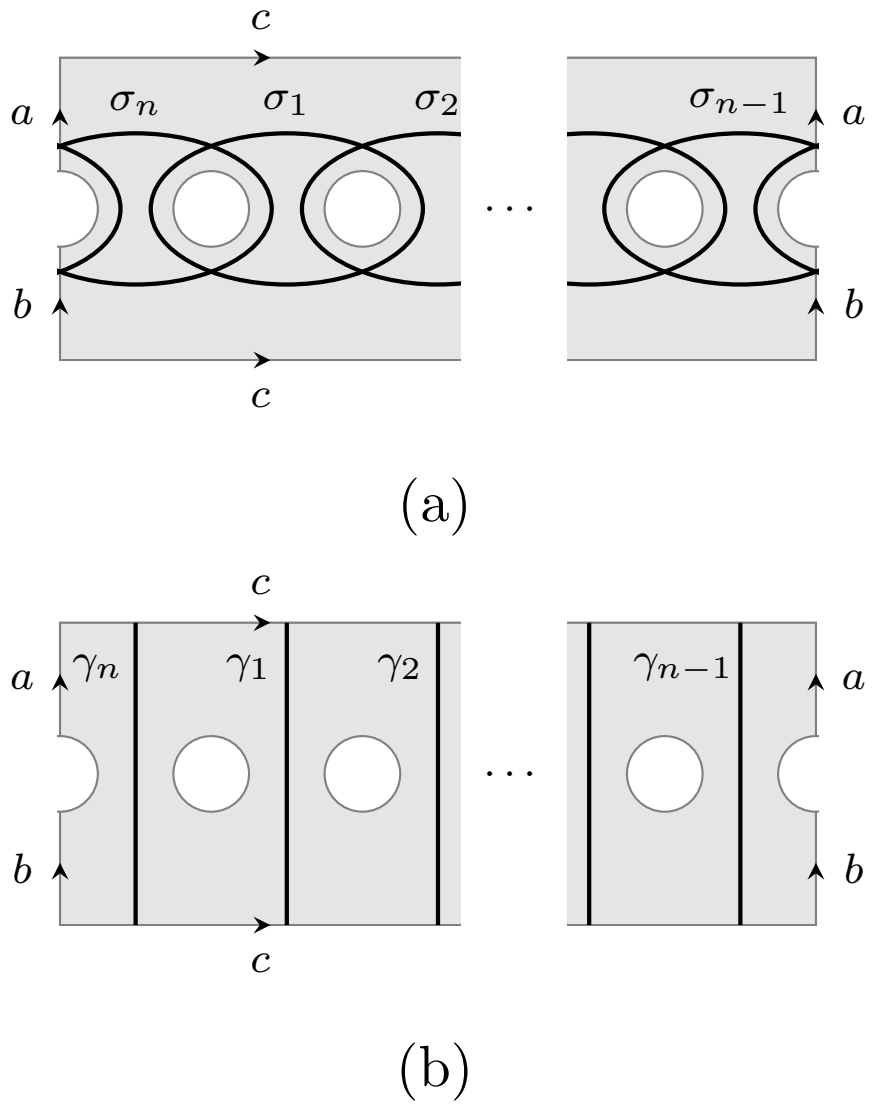

In the following, we let $S=S_{1,n}$ for $n>1$ and consider the curves~$\sigma_i$ and~$\gamma_i$ depicted in Figure~\ref{fig:generators} for $i=1,\dots,n$. We will be interested in the subalgebra of $\mathscr{S}_{A,\boldsymbol{\lambda}}(S)$ generated by these curves, which will turn out to be related to the $\mathbb{Z}_2$-invariant subalgebra in Theorem~\ref{thm:intromain}.

\subsubsection{}

To study this subalgebra, we will consider a filtration of $\Sk_{A,\boldsymbol{\lambda}}(S)$ defined as follows. Suppose that $[L]$ is the isotopy class of a framed link $L\subset S\times[0,1]$, and define $d_i=\min_{L'\in[L]}|L'\cap(\gamma_i\times[0,1])|$ where $\gamma_i$ is the curve illustrated in Figure~\ref{subfig:gamma} for $i=1,\dots,n$. Then we define the \emph{degree} of $[L]$ to be the vector $\deg([L])=(d_i)_{i=1}^n\in\mathbb{Z}_{\geq0}^n$. Given any vectors $\mathbf{d}=(d_i)$ and $\mathbf{e}=(e_i)$ of~$\mathbb{Z}_{\geq0}^n$, we~write $\mathbf{d}\leq\mathbf{e}$ if $d_i\leq e_i$ for all~$i$ and write $\mathbf{d}<\mathbf{e}$ if $\mathbf{d}\leq\mathbf{e}$ and $\mathbf{d}\neq\mathbf{e}$. For each vector $\mathbf{d}\in\mathbb{Z}_{\geq0}^n$, we~write $\Sk_{A,\boldsymbol{\lambda}}(S)_{\leq\mathbf{d}}\subset\Sk_{A,\boldsymbol{\lambda}}(S)$ for the $\mathbb{C}[A^{\pm1},\lambda_1^{\pm1},\dots,\lambda_n^{\pm1}]$-subalgebra spanned by isotopy classes of framed links of degree~$\leq\mathbf{d}$, and we write $\Sk_{A,\boldsymbol{\lambda}}(S)_{<\mathbf{d}}\subset\Sk_{A,\boldsymbol{\lambda}}(S)$ for the $\mathbb{C}[A^{\pm1},\lambda_1^{\pm1},\dots,\lambda_n^{\pm1}]$-subalgebra spanned by isotopy classes of framed links of degree~$<\mathbf{d}$. One easily checks that the skein algebra multiplication maps 
\[
\Sk_{A,\boldsymbol{\lambda}}(S)_{\leq\mathbf{d}}\times\Sk_{A,\boldsymbol{\lambda}}(S)_{\leq\mathbf{e}}\rightarrow\Sk_{A,\boldsymbol{\lambda}}(S)_{\leq\mathbf{d}+\mathbf{e}}
\]
for all $\mathbf{d}$,~$\mathbf{e}\in\mathbb{Z}_{\geq0}^n$, and therefore the submodules $\Sk_{A,\boldsymbol{\lambda}}(S)_{\leq\mathbf{d}}$ give $\Sk_{A,\boldsymbol{\lambda}}(S)$ the structure of a filtered algebra. We write 
\[
\gr^\bullet\Sk_{A,\boldsymbol{\lambda}}(S)\coloneqq\bigoplus_{\mathbf{d}\in\mathbb{Z}_{\geq0}^n}\Sk_{A,\boldsymbol{\lambda}}(S)_{\leq\mathbf{d}}/\Sk_{A,\boldsymbol{\lambda}}(S)_{<\mathbf{d}}
\]
for the associated graded algebra.

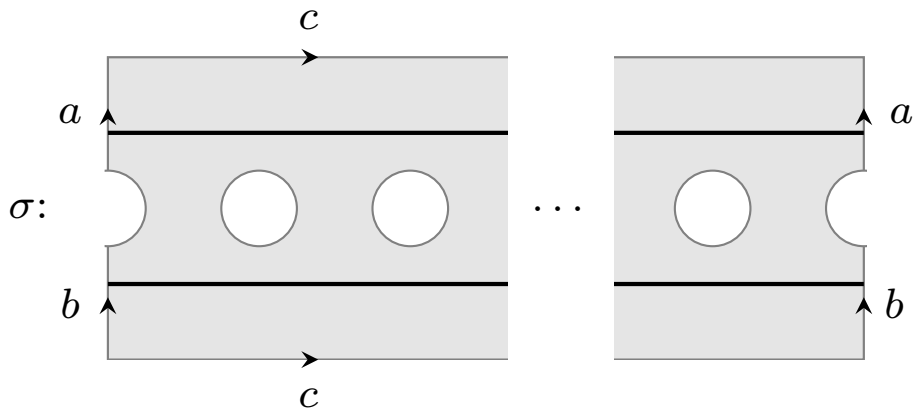
\begin{figure}[ht]
\begin{center}
\begin{tikzpicture}
\begin{scope}
\clip (-3.02,-1) rectangle (2.02,1.5);
\draw[fill=gray,opacity=0.2] (-3,1) rectangle (2,-1);
\draw[gray] (-3,1) rectangle (2,-1);
\draw[gray,fill=white] (-3,0) circle (0.25);
\draw[gray,fill=white] (-2,0) circle (0.25);
\draw[gray,fill=white] (-1,0) circle (0.25);
\draw[gray,fill=white] (1,0) circle (0.25);
\draw[gray,fill=white] (2,0) circle (0.25);
\draw[black, thick] (-3,0.5) -- (2,0.5); 
\draw[black, thick] (-3,-0.5) -- (2,-0.5); 
\end{scope}
\draw[gray,decorate,decoration={markings,mark=at position 0.525 with {\arrow{stealth}}}] (-3,1) -- (-0.35,1);
\draw[gray,decorate,decoration={markings,mark=at position 0.525 with {\arrow{stealth}}}] (-3,-1) -- (-0.35,-1);
\draw[gray,decorate,decoration={markings,mark=at position 0.55 with {\arrow{stealth}}}] (-3,0.25) -- (-3,1);
\draw[gray,decorate,decoration={markings,mark=at position 0.55 with {\arrow{stealth}}}] (-3,-1) -- (-3,-0.25);
\draw[gray,decorate,decoration={markings,mark=at position 0.55 with {\arrow{stealth}}}] (2,0.25) -- (2,1);
\draw[gray,decorate,decoration={markings,mark=at position 0.55 with {\arrow{stealth}}}] (2,-1) -- (2,-0.25);
\fill[white] (-0.35,-1.05) rectangle (0.35,1.1);
\node at (-1.675,1.25) {\tiny $c$};
\node at (-1.675,-1.25) {\tiny $c$};
\node at (-3.25,0.625) {\tiny $a$};
\node at (2.25,0.625) {\tiny $a$};
\node at (-3.25,-0.625) {\tiny $b$};
\node at (2.2,-0.625) {\tiny $b$};
\node at (0,0) {\tiny $\dots$};
\draw[white, ultra thick] (-3.05,0.26) -- (-3.05,-0.26);
\draw[white, ultra thick] (2.05,0.26) -- (2.05,-0.26);
\node[left] at (-3.25,0) {\tiny $\sigma$:};
\end{tikzpicture}
\end{center}
\caption{Two parallel loops.\label{fig:doubleloop}}
\end{figure}

Let us write $\mathscr{G}$ for the algebra obtained from $\gr^\bullet\Sk_{A,\boldsymbol{\lambda}}(S)$ by extending scalars to the field $K\coloneqq\mathbb{C}(A,\lambda_1,\dots,\lambda_n)$ and write $\mathscr{B}\subset\mathscr{G}$ for the $K$-subalgebra generated by the elements~$\sigma_i$ and~$\gamma_i$ defined in Figure~\ref{fig:generators} for $i=1,\dots,n$. Let $\sigma$ be the element of $\mathscr{G}$ defined by the curves in Figure~\ref{fig:doubleloop}. The following is a crucial lemma that we need to go beyond the results of~\cite{AKS25}.

\begin{lemma}
\label{lem:doubleloop}
We have $\sigma\in\mathscr{B}$.
\end{lemma}

\begin{proof}
Note that if $\eta$ is any simple multicurve on~$S$ of degree $\mathbf{d}=(d_i)\in\mathbb{Z}_{\geq0}^n$ and $d_j\neq0$ for some~$j$, then the skein relation implies identities 
\begin{equation}
\label{eqn:twistmaps}
\gamma_j\eta=A^{d_j}\eta_++A^{-d_j}\eta_-+\dots, \qquad \eta\gamma_j=A^{-d_j}\eta_++A^{d_j}\eta_-+\dots
\end{equation}
where $\eta_\pm$ are multicurves of degree~$\mathbf{d}$ obtained by a fractional Dehn twist around~$\gamma_j$ and in each equation ``$\dots$'' denotes a linear combination of terms whose degrees are strictly less than~$\mathbf{d}$. Let~us~take $d_i=2$ for all~$i$, and define a $K$-linear endomorphism $\tau_j^{\pm1}$ of the degree-$\mathbf{d}$ part of~$\mathscr{G}$ by $\tau_j^{\pm1}(\eta)=A^{\pm2}\eta_{\pm}$. By construction, the maps $\tau_j$ commute pairwise, so this defines a representation of the algebra $K[X_1^{\pm1},\dots,X_n^{\pm1}]$ where $X_j$ is represented by~$\tau_j$ for every~$j$. Consider the set 
\[
\mathfrak{I}=\left\{a\in K[X_1^{\pm1},\dots,X_n^{\pm1}]:a\sigma\in\mathscr{B}\right\}.
\]
We claim that this set $\mathfrak{I}$ is an ideal in $K[X_1^{\pm1},\dots,X_n^{\pm1}]$. Clearly, $\mathfrak{I}$ is closed under addition. Using the definitions of~$X_j^{\pm1}$ and the skein relation, we see that $(A^{-4}X_j+A^4X_j^{-1})\sigma=A^{-2}\sigma_++A^2\sigma_-=\sigma\gamma_j$ in the associated graded. So if $a\in\mathfrak{I}$ then 
\[
(A^{-4}X_j+A^4X_j^{-1})a\sigma=a(A^{-4}X_j+A^4X_j^{-1})\sigma=(a\sigma)\gamma_j\in\mathscr{B},
\]
and hence $(A^{-4}X_j+A^4X_j^{-1})a\in\mathfrak{I}$. We also have $(X_j+X_j^{-1})\sigma=(A^2\sigma_++A^{-2}\sigma_-)=\gamma_j\sigma$ in the associated graded. Since $\tau_i$ is a scalar multiple of a fractional Dehn twist around~$\gamma_i$, this map commutes with multiplication by~$\gamma_j$. Therefore 
\[
(X_j+X_j^{-1})a\sigma=a(X_j+X_j^{-1})\sigma=a\gamma_j\sigma=\gamma_j(a\sigma)\in\mathscr{B},
\]
and hence $(X_j+X_j^{-1})a\in\mathfrak{I}$. It follows that we have 
\[
X_ja=\frac{(A^{-4}X_j+A^4X_j^{-1})a-A^4(X_j+X_j^{-1})a}{A^{-4}-A^4}\in\mathfrak{I}
\]
for all values of the index $j=1,\dots,n$. Similarly, $X_j^{-1}a\in\mathfrak{I}$ for all values of~$j$. It follows that we have $fa\in\mathfrak{I}$ for any $f\in K[X_1^{\pm1},\dots,X_n^{\pm1}]$, which proves the claim.

Next, we consider the loop $\rho_i$ on~$S$ that goes around the $i$th and $(i+1)$st boundary components in the manner illustrated in Figure~\ref{fig:complementaryloop}. We can expand the product $\sigma_i\rho_i$ using the skein relations, keeping only terms of degree $\mathbf{d}\coloneqq(2,\dots,2)\in\mathbb{Z}_{\geq0}^n$, and after some straightforward algebra, we see that 
\begin{equation}
\label{eqn:productcalculationskein}
\begin{split}
\sigma_i\rho_i = \lambda_i\lambda_{i+1}&\left(1-A^2\lambda_{i+1}^{-1}z_i^{-1}\right)\left(1-A^{-2}\lambda_{i+1}^{-1}z_i\right) \\
&\qquad \left(1-A^{-2}\lambda_i^{-1}z_{i-1}^{-1}\right)\left(1-A^2\lambda_i^{-1}z_{i-1}\right)\sigma
\end{split}
\end{equation}
in $\gr^{\mathbf{d}}\Sk_{A,\boldsymbol{\lambda}}(S)$ where we have defined $z_i\coloneqq X_iX_{i+1}^{-1}$. The proof of Proposition~2.7 in~\cite{AKS25} shows that $\rho_i\in\mathscr{B}$ and therefore 
\[
P_i\coloneqq\left(1-A^2\lambda_{i+1}^{-1}z_i^{-1}\right)\left(1-A^{-2}\lambda_{i+1}^{-1}z_i\right)\left(1-A^{-2}\lambda_i^{-1}z_{i-1}^{-1}\right)\left(1-A^2\lambda_i^{-1}z_{i-1}\right)\in\mathfrak{I}.
\]
Similarly, we have 
\[
Q_i\coloneqq\left(1-A^{-2}\lambda_{i+1}^{-1}z_i^{-1}\right)\left(1-A^2\lambda_{i+1}^{-1}z_i\right)\left(1-A^2\lambda_i^{-1}z_{i-1}^{-1}\right)\left(1-A^{-2}\lambda_i^{-1}z_{i-1}\right)\in\mathfrak{I}
\]
since $\rho_i\sigma_i=\lambda_i\lambda_{i+1}Q_i\sigma$.

\begin{figure}[ht]
\begin{center}
\begin{tikzpicture}
\begin{scope}
\clip (-3.02,-1) rectangle (2.02,1.5);
\draw[fill=gray,opacity=0.2] (-3,1) rectangle (2,-1);
\draw[gray] (-3,1) rectangle (2,-1);
\draw[gray,fill=white] (-3,0) circle (0.25);
\draw[gray,fill=white] (-1,0) circle (0.25);
\draw[gray,fill=white] (0,0) circle (0.25);
\draw[gray,fill=white] (2,0) circle (0.25);
\draw[black, thick] (2,0.5) -- (0.125,0.5) plot[domain=90:270] ({0.125+0.5*cos(\x)}, {0.5*sin(\x)}) (0.125,-0.5) -- (2,-0.5); 
\draw[black, thick] (-3,-0.5) -- (-1.125,-0.5) plot[domain=-90:90] ({-1.125+0.5*cos(\x)}, {0.5*sin(\x)}) (-3,0.5) -- (-1.125,0.5); 
\end{scope}
\draw[gray,decorate,decoration={markings,mark=at position 0.525 with {\arrow{stealth}}}] (-1.65,1) -- (0.65,1);
\draw[gray,decorate,decoration={markings,mark=at position 0.525 with {\arrow{stealth}}}] (-1.65,-1) -- (0.65,-1);
\draw[gray,decorate,decoration={markings,mark=at position 0.55 with {\arrow{stealth}}}] (-3,0.25) -- (-3,1);
\draw[gray,decorate,decoration={markings,mark=at position 0.55 with {\arrow{stealth}}}] (-3,-1) -- (-3,-0.25);
\draw[gray,decorate,decoration={markings,mark=at position 0.55 with {\arrow{stealth}}}] (2,0.25) -- (2,1);
\draw[gray,decorate,decoration={markings,mark=at position 0.55 with {\arrow{stealth}}}] (2,-1) -- (2,-0.25);
\fill[white] (-2.35,-1.05) rectangle (-1.65,1.1);
\fill[white] (0.65,-1.05) rectangle (1.35,1.1);
\node at (-0.5,1.25) {\tiny $c$};
\node at (-0.5,-1.25) {\tiny $c$};
\node at (-3.25,0.625) {\tiny $a$};
\node at (2.25,0.625) {\tiny $a$};
\node at (-3.25,-0.625) {\tiny $b$};
\node at (2.2,-0.625) {\tiny $b$};
\node at (-2,0) {\tiny $\dots$};
\node at (1,0) {\tiny $\dots$};
\draw[white, ultra thick] (-3.05,0.26) -- (-3.05,-0.26);
\draw[white, ultra thick] (2.05,0.26) -- (2.05,-0.26);
\node[left] at (-3.25,0) {\tiny $\rho_i$:};
\node at (-1,0.75) {\tiny $i$};
\node at (0,0.75) {\tiny $i+1$};
\end{tikzpicture}
\end{center}
\caption{Curve in the proof of Lemma~\ref{lem:doubleloop}.\label{fig:complementaryloop}}
\end{figure}
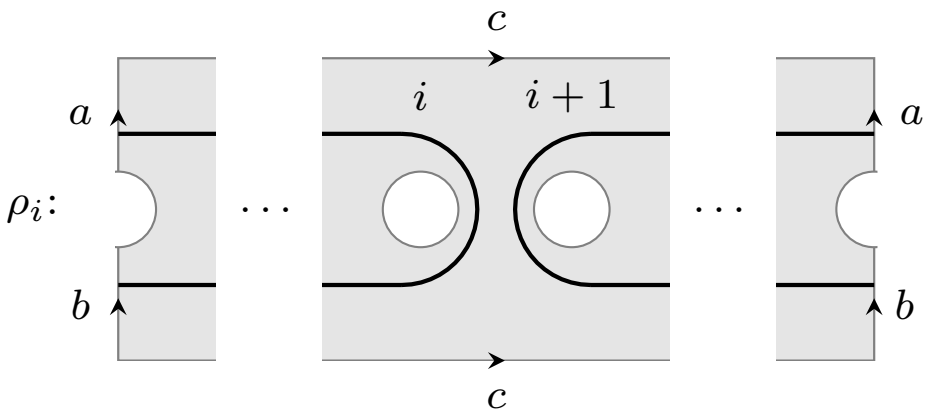

To prove the statement in the lemma, we must show that $1\in\mathfrak{I}$. Assume on the contrary that $1\not\in\mathfrak{I}$. Then there exists a maximal ideal $\mathfrak{m}\subset K[X_1^{\pm1},\dots,X_n^{\pm1}]$ such that $\mathfrak{I}\subset\mathfrak{m}$. In~particular, this means that $P_i=Q_i=0$ in the field $\Bbbk\coloneqq K[X_1^{\pm1},\dots,X_n^{\pm1}]/\mathfrak{m}$. Solving the equation $P_i=0$ leads to $z_i=\lambda_{i+1}^{\pm1}A^2$ or $z_{i-1}=\lambda_i^{\pm1}A^{-2}$ in~$\Bbbk$. Likewise, solving the equation $Q_i=0$ leads to $z_i=\lambda_{i+1}^{\pm1}A^{-2}$ or $z_{i-1}=\lambda_i^{\pm1}A^2$ in~$\Bbbk$. So in order to have $P_i=Q_i=0$ we must have either $z_i=\lambda_{i+1}^{\pm1}A^2$ and $z_{i-1}=\lambda_i^{\pm1}A^2$ or else $z_i=\lambda_{i+1}^{\pm1}A^{-2}$ and $z_{i-1}=\lambda_i^{\pm1}A^{-2}$ in~$\Bbbk$. This means we can find signs $\varepsilon_i,\varepsilon\in\{\pm1\}$ such that 
\[
\prod_{i\in\mathbb{Z}_n}\lambda_i^{\varepsilon_i}\cdot A^{2\varepsilon n}=\prod_iz_i=\prod_iX_iX_{i+1}^{-1}=1 \quad\text{in $\Bbbk$}.
\]
This implies $\prod_{i\in\mathbb{Z}_n}\lambda_i^{\varepsilon_i}\cdot A^{2\varepsilon n}-1\in\mathfrak{m}$. If this element is nonzero, then it is a unit in $K[X_1^{\pm1},\dots,X_n^{\pm1}]$ because $K$ is a field. Since $\mathfrak{m}$ is a maximal ideal, we must have $\prod_{i\in\mathbb{Z}_n}\lambda_i^{\varepsilon_i}\cdot A^{2\varepsilon n}=1$ in~$K$. This contradicts the fact that the~$\lambda_i$ and~$A$ are algebraically independent.
\end{proof}

\subsubsection{}

We will now study the $K$-subalgebra of $\mathscr{S}_{A,\boldsymbol{\lambda}}(S)$ generated by the curves $\gamma_i$ and~$\sigma_i$ illustrated in Figure~\ref{fig:generators}.

\begin{lemma}
\label{lem:avoidgamma}
Suppose $\gamma\subset S$ is a closed curve that does not intersect~$\gamma_k$ for some $k$. Then $\gamma$ is contained in the $K$-subalgebra of~$\mathscr{S}_{A,\boldsymbol{\lambda}}(S)$ generated by the curves $\gamma_i$ and $\sigma_i$ in Figure~\ref{fig:generators}.
\end{lemma}

\begin{proof}
By cutting~$S$ along~$\gamma_k$ we obtain a new surface~$S'$ homeomorphic to~$S_{0,n+2}$. Let us number the boundary components of~$S'$ by the integers $0,\dots,n+1$ so that for $i=1,\dots,n$ the $i$th boundary component of~$S'$ maps homeomorphically to the $i$th boundary component of~$S$ under the natural map $S'\rightarrow S$. Let $\boldsymbol{\lambda}'=(\lambda_0',\dots,\lambda_{n+1}')$ be a tuple of formal variables, and write $\gamma'$ for the curve on~$S'$ corresponding to a simple closed curve $\gamma\subset S$ that does not meet~$\gamma_k$. Then the proof of Proposition~2.7 in~\cite{AKS25} shows that $\gamma'$ is contained in the $\mathbb{C}(A,\lambda_1',\dots,\lambda_n')$-subalgebra of $\mathscr{S}_{A,\boldsymbol{\lambda}'}(S')$ generated by the curves $\sigma_i'$ and~$\gamma_i'$. The map $S'\rightarrow S$ induces a $\mathbb{C}(A)$-algebra homomorphism $\mathscr{S}_{A,\boldsymbol{\lambda}'}(S')\rightarrow\mathscr{S}_{A,\boldsymbol{\lambda}}(S)$ that maps $\gamma'\mapsto\gamma$ and maps $\gamma_i'\mapsto\gamma_i$, $\sigma_i'\mapsto\sigma_i$, and $\lambda_i'\mapsto\lambda_i$ for $i=1,\dots,n$. By applying this homomorphism, we see that $\gamma$ is contained in the $K$-subalgebra of~$\mathscr{S}_{A,\boldsymbol{\lambda}}(S)$ generated by~$\gamma_i$ and~$\sigma_i$.
\end{proof}

In the following, for $i=1,\dots,n$, we will write $T_i:S\rightarrow S$ for a Dehn~twist around the curve~$\gamma_i\subset S$ and write $H_i:S\rightarrow S$ for a half-Dehn twist supported on the three-holed sphere cut out by the curve~$\sigma_i\subset S$ in Figure~\ref{fig:generators}, which interchanges the boundary components labeled~$i$ and~$i+1$.

\begin{lemma}
\label{lem:Dehntwist}
Suppose $\gamma\subset S$ is a simple multicurve that lies in the $K$-subalgebra of~$\mathscr{S}_{A,\boldsymbol{\lambda}}(S)$ generated by the curves~$\sigma_j$ and~$\gamma_j$ in Figure~\ref{fig:generators}. Then $T_i^{\pm1}\gamma$ is contained in this subalgebra for $i=1,\dots,n$. If $n>2$ then $H_i^{\pm1}\gamma$ is contained in this subalgebra for $i=1,\dots,n$.
\end{lemma}

\begin{proof}
If $\gamma\subset S$ lies in the $K$-subalgebra generated by~$\sigma_j$ and~$\gamma_j$, then $T_i^{\pm1}\gamma$ lies in the $K$-subalgebra generated by~$T_i^{\pm1}\sigma_j$ and~$T_i^{\pm1}\gamma_j$. Since we assume $n>1$, we can find, for each index $j$, an index~$k$ such that $\gamma_k\cap T_i^{\pm1}\sigma_j=\gamma_k\cap T_i^{\pm1}\gamma_j=\emptyset$. By Lemma~\ref{lem:avoidgamma}, we see that $T_i^{\pm1}\sigma_j$ and~$T_i^{\pm1}\gamma_j$, and hence also~$T_i^{\pm1}\gamma$, lie in the $K$-subalgebra generated by the curves~$\sigma_l$ and~$\gamma_l$. The statement about $H_i^{\pm1}\gamma$ is proved similarly.
\end{proof}

Note that if $\widetilde{S}$ is the surface obtained by cutting~$S$ along the curves $a$,~$b$ and~$c$ in Figure~\ref{subfig:planarview}, then $\widetilde{S}\cong S_{0,n-1}$. The subgroup of the mapping class group of~$\widetilde{S}$ that fixes $\partial\widetilde{S}$ pointwise is generated by the half-Dehn twists that we get by restricting the~$H_i$ to~$\widetilde{S}$. We will use this fact repeatedly in the arguments below.

\begin{lemma}
\label{lem:dontintersectc}
Let $\gamma\subset S$ be a simple multicurve. Suppose that $\gamma\cap c$ is empty and $\gamma\cap(a\cup b)$ consists of exactly two points where $a$, $b$, and~$c$ are the segments illustrated in Figure~\ref{subfig:planarview}. Then $\gamma$ is contained in the $K$-subalgebra of $\mathscr{S}_{A,\boldsymbol{\lambda}}(S)$ generated by the curves $\gamma_i$ and~$\sigma_i$ in Figure~\ref{fig:generators}.
\end{lemma}

\begin{proof}
By Lemma~\ref{lem:doubleloop}, we can find a polynomial $\Pi$ in the elements~$\gamma_i$ and~$\sigma_i$ with coefficients in~$K$ such that $\sigma=\Pi$ in $\mathscr{G}$. This means that $\Pi-\sigma$ is a linear combination of simple multicurves~$\eta_i$ with $\deg(\eta_i)<\deg(\sigma)=(2,\dots,2)\in\mathbb{Z}_{\geq0}^n$. If we write $\deg(\eta_i)=(d_{i,j})_{j=1}^n$, then each $d_{i,j}$ must be even, so we have $d_{i,k}=0$ for some~$k$. By Lemma~\ref{lem:avoidgamma}, $\sigma-\Pi$ lies in the $K$-subalgebra of $\mathscr{S}_{A,\boldsymbol{\lambda}}(S)$ generated by the curves $\gamma_i$ and~$\sigma_i$, and therefore so does~$\sigma$.

Now suppose $\gamma$ is a simple multicurve as in the statement of the lemma. If $n=2$ then one sees by inspection that $\gamma$ can be written as a union of peripheral loops, the curves $\sigma_i$, and multicurves obtained from $\sigma$ by applying some power of $T_1T_2^{-1}$. The latter map has the effect of moving a curve from one side of a hole to the other while keeping the geometric intersection number with~$c$ fixed. It follows that the lemma is true for~$n=2$. If $n>2$ we consider the subsurface $\widetilde{S}$ obtained from~$S$ by cutting along~$a$,~$b$, and~$c$. Suppose we can find an index $k\in\{1,\dots,n\}$ and a diffeomorphism $\phi:S\rightarrow S$ fixing~$a\cup b\cup c$ such that $\phi(\gamma_k)\cap\gamma=\emptyset$. Then by Lemma~\ref{lem:Dehntwist} and the observation above we see that $\gamma$ is contained in the $K$-subalgebra of $\mathscr{S}_{A,\boldsymbol{\lambda}}(S)$ generated by the curves $\gamma_i$ and~$\sigma_i$. If such $k$ and $\phi$ do not exist, then $\gamma$ contains a curve $\sigma'$ which is obtained from $\sigma$ by applying a composition of the transformations $T_i^{\pm1} T_j^{\mp1}$ and a diffeomorphism of~$S$ fixing~$a\cup b\cup c$. By Lemma~\ref{lem:Dehntwist} and our observation above, this $\sigma'$ lies in the $K$-subalgebra of~$\mathscr{S}_{A,\boldsymbol{\lambda}}(S)$ generated by the curves $\gamma_i$ and~$\sigma_i$. The difference $\gamma\setminus\sigma'$ is also in this subalgebra by Lemma~\ref{lem:avoidgamma} since it does not intersect $a\cup b$. Hence $\gamma$ lies in this subalgebra.
\end{proof}

\begin{lemma}
\label{lem:basecase}
Let $\gamma\subset S$ be a simple multicurve. Suppose that $\gamma\cap c$ consists of exactly one point and $\gamma\cap(a\cup b)$ consists of exactly two points where $a$, $b$, and~$c$ are the segments illustrated in Figure~\ref{subfig:planarview}. Then $\gamma$ is contained in the $K$-subalgebra of $\mathscr{S}_{A,\boldsymbol{\lambda}}(S)$ generated by the curves $\gamma_i$ and~$\sigma_i$ in Figure~\ref{fig:generators}.
\end{lemma}

\begin{proof}
Consider the surface $\widetilde{S}$ illustrated in Figure~\ref{fig:basecase}. It is obtained from~$S$ by cutting along~$a$,~$b$, and~$c$, and we recover the surface~$S$ by identifying opposite sides as in Figure~\ref{subfig:planarview}. Let us write $\pi:\widetilde{S}\rightarrow S$ for the quotient map. Then there are points $x$,~$x'\in\partial\widetilde{S}$ such that $\pi(x)=\pi(x')$ is the unique point of~$\gamma\cap c$, and there are points $y_1$,~$y_1'\in\partial\widetilde{S}$ and $y_2$,~$y_2'\in\partial\widetilde{S}$ such that $\pi(y_1)=\pi(y_1')$ and $\pi(y_2)=\pi(y_2')$ are the two points of~$\gamma\cap(a\cup b)$. We can assume without loss of generality that the positions of these points are as in Figure~\ref{fig:basecase}.

\begin{figure}[ht]
\begin{tikzpicture}
\begin{scope}
\clip (-3.02,-1) rectangle (2.02,1.5);
\draw[fill=gray,opacity=0.2] (-3,1) rectangle (2,-1);
\draw[gray] (-3,1) rectangle (2,-1);
\draw[gray,fill=white] (-3,0) circle (0.25);
\draw[gray,fill=white] (-2,0) circle (0.25);
\draw[gray,fill=white] (-1,0) circle (0.25);
\draw[gray,fill=white] (1,0) circle (0.25);
\draw[gray,fill=white] (2,0) circle (0.25);
\end{scope}
\fill[white] (-0.35,-1.05) rectangle (0.35,1.1);
\node at (0,0) {\tiny $\dots$};
\node at (-1.5,-1) {\tiny $\bullet$};
\node at (-1.5,1) {\tiny $\bullet$};
\node at (-1.5,1.3) {\tiny $x$};
\node at (-1.5,-1.3) {\tiny $x'$};
\node at (-3.35,0.5) {\tiny $y_1$};
\node at (-3.35,-0.5) {\tiny $y_2$};
\node at (2.35,0.5) {\tiny $y_1'$};
\node at (2.35,-0.5) {\tiny $y_2'$};
\node at (-3,0.5) {\tiny $\bullet$};
\node at (-3,-0.5) {\tiny $\bullet$};
\node at (2,0.5) {\tiny $\bullet$};
\node at (2,-0.5) {\tiny $\bullet$};
\draw[white, ultra thick] (-3.05,0.26) -- (-3.05,-0.26);
\draw[white, ultra thick] (2.05,0.26) -- (2.05,-0.26);
\end{tikzpicture}
\caption{Surface in the proof of Lemma~\ref{lem:basecase}.\label{fig:basecase}}
\end{figure}
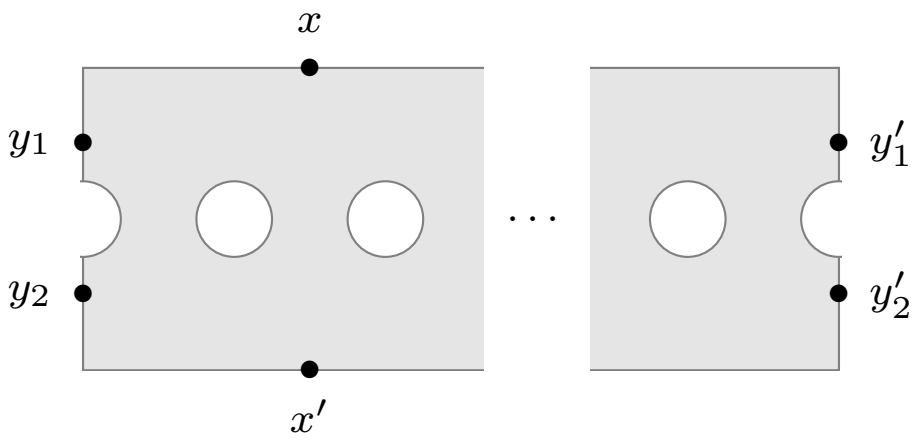

Now the preimage $\widetilde{\gamma}$ of $\gamma$ under the quotient map $\pi:\widetilde{S}\rightarrow S$ is a union of paths connecting the points $x$, $x'$, $y_1$, $y_1'$, $y_2$, and~$y_2'$. Note that there can be no path in~$\widetilde{\gamma}$ connecting~$y_1$ to~$y_1'$ as this would contradict the simplicity of~$\gamma$. Similarly, there can be no path connecting~$y_1$ to~$x'$.

\begin{case}[1]
$\widetilde{\gamma}$ contains a path connecting~$y_1$ to~$x$.
\end{case}

Suppose $\widetilde{\gamma}$ contains a path connecting~$y_2$ to~$x'$. In this case, it must contain a path connecting~$y_1'$ to~$y_2'$. If $n=2$ then $\gamma$ must be disjoint from $\gamma_k$ for some~$k$, and hence the conclusion follows from Lemma~\ref{lem:avoidgamma}. If $n>2$ then we can find an index $k\in\{1,\dots,n\}$ and a diffeomorphism $\phi:\widetilde{S}\rightarrow\widetilde{S}$ fixing~$\partial\widetilde{S}$ such that $\phi(\widetilde{\gamma}_k)\cap\widetilde{\gamma}=\emptyset$ where $\widetilde{\gamma}_k=\pi^{-1}(\gamma_k)$. Then the conclusion follows from Lemma~\ref{lem:Dehntwist} and the observation immediately following it.

On the other hand, suppose $\widetilde{\gamma}$ does not contain a curve connecting~$y_2$ and~$x'$. Since $\gamma$ is simple, there can be no path connecting~$y_2$ to~$y_2'$, so there must be a path connecting~$y_2$ to~$y_1'$. Then $\widetilde{\gamma}$ also contains a path connecting~$x'$ to~$y_2'$. We consider the skein algebra identity shown in Figure~\ref{fig:skeinidentity} where the first diagram on the right hand side of the equation represents the curve~$\gamma$. From Lemma~\ref{lem:dontintersectc}, we see that the left hand side of this equation lies in the $K$-subalgebra of $\mathscr{S}_{A,\boldsymbol{\lambda}}(S)$ generated by the~$\gamma_i$ and~$\sigma_i$. Lemma~\ref{lem:avoidgamma} implies that the two diagrams in parentheses on the right hand side are also contained in this subalgebra. Hence $\gamma$ is contained in this subalgebra.

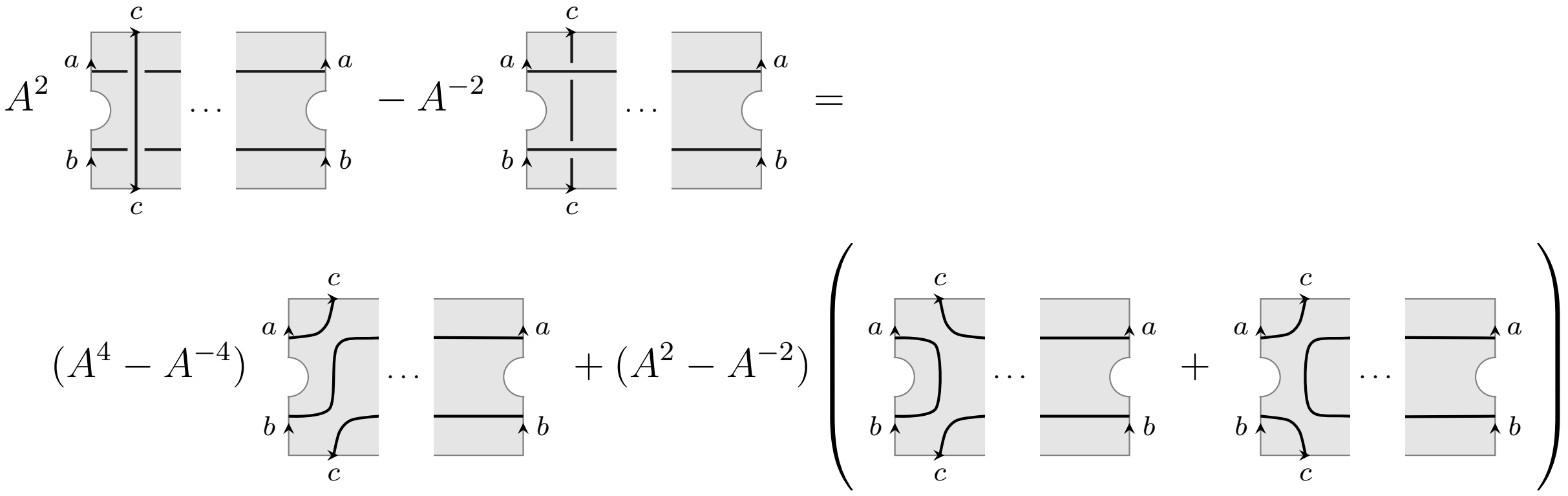
\begin{figure}[ht]
\begin{align*}
A^2&
\begin{tikzpicture}[baseline=(current bounding box.center),scale=0.8]
\draw[black, thick] (-1.5,0.5) -- (1.5,0.5);
\draw[black, thick] (-1.5,-0.5) -- (1.5,-0.5);
\draw[white,fill=white] (-0.925,0.5) circle (0.1);
\draw[white,fill=white] (-0.925,-0.5) circle (0.1);
\draw[black, thick] (-0.925,-1) -- (-0.925,1);
\begin{scope}
\clip (-1.52,-1.45) rectangle (1.52,1.45);
\draw[fill=gray,opacity=0.2] (-1.5,1) rectangle (1.5,-1);
\draw[gray] (-1.5,1) rectangle (1.5,-1);
\draw[gray,fill=white] (-1.5,0) circle (0.25);
\draw[gray,fill=white] (1.5,0) circle (0.25);
\end{scope}
\draw[gray,decorate,decoration={markings,mark=at position 0.55 with {\arrow{stealth}}}] (-1.5,1) -- (-0.35,1);
\draw[gray,decorate,decoration={markings,mark=at position 0.55 with {\arrow{stealth}}}] (-1.5,-1) -- (-0.35,-1);
\draw[gray,decorate,decoration={markings,mark=at position 0.55 with {\arrow{stealth}}}] (-1.5,0.25) -- (-1.5,1);
\draw[gray,decorate,decoration={markings,mark=at position 0.55 with {\arrow{stealth}}}] (-1.5,-1) -- (-1.5,-0.25);
\draw[gray,decorate,decoration={markings,mark=at position 0.55 with {\arrow{stealth}}}] (1.5,0.25) -- (1.5,1);
\draw[gray,decorate,decoration={markings,mark=at position 0.55 with {\arrow{stealth}}}] (1.5,-1) -- (1.5,-0.25);
\fill[white] (-0.35,-1.45) rectangle (0.35,1.45);
\node at (-0.925,1.25) {\tiny $c$};
\node at (-0.925,-1.25) {\tiny $c$};
\node at (-1.75,0.625) {\tiny $a$};
\node at (1.75,0.625) {\tiny $a$};
\node at (-1.75,-0.625) {\tiny $b$};
\node at (1.75,-0.625) {\tiny $b$};
\draw[white, ultra thick] (-1.55,0.26) -- (-1.55,-0.26);
\draw[white, ultra thick] (1.55,0.26) -- (1.55,-0.26);
\node at (0,0) {\tiny $\dots$};
\end{tikzpicture}
-A^{-2}
\begin{tikzpicture}[baseline=(current bounding box.center),scale=0.8]
\draw[black, thick] (-0.925,-1) -- (-0.925,1);
\draw[white,fill=white] (-0.925,0.5) circle (0.1);
\draw[white,fill=white] (-0.925,-0.5) circle (0.1);
\draw[black, thick] (-1.5,0.5) -- (1.5,0.5);
\draw[black, thick] (-1.5,-0.5) -- (1.5,-0.5);
\begin{scope}
\clip (-1.52,-1.45) rectangle (1.52,1.45);
\draw[fill=gray,opacity=0.2] (-1.5,1) rectangle (1.5,-1);
\draw[gray] (-1.5,1) rectangle (1.5,-1);
\draw[gray,fill=white] (-1.5,0) circle (0.25);
\draw[gray,fill=white] (1.5,0) circle (0.25);
\end{scope}
\draw[gray,decorate,decoration={markings,mark=at position 0.55 with {\arrow{stealth}}}] (-1.5,1) -- (-0.35,1);
\draw[gray,decorate,decoration={markings,mark=at position 0.55 with {\arrow{stealth}}}] (-1.5,-1) -- (-0.35,-1);
\draw[gray,decorate,decoration={markings,mark=at position 0.55 with {\arrow{stealth}}}] (-1.5,0.25) -- (-1.5,1);
\draw[gray,decorate,decoration={markings,mark=at position 0.55 with {\arrow{stealth}}}] (-1.5,-1) -- (-1.5,-0.25);
\draw[gray,decorate,decoration={markings,mark=at position 0.55 with {\arrow{stealth}}}] (1.5,0.25) -- (1.5,1);
\draw[gray,decorate,decoration={markings,mark=at position 0.55 with {\arrow{stealth}}}] (1.5,-1) -- (1.5,-0.25);
\fill[white] (-0.35,-1.45) rectangle (0.35,1.45);
\node at (-0.925,1.25) {\tiny $c$};
\node at (-0.925,-1.25) {\tiny $c$};
\node at (-1.75,0.625) {\tiny $a$};
\node at (1.75,0.625) {\tiny $a$};
\node at (-1.75,-0.625) {\tiny $b$};
\node at (1.75,-0.625) {\tiny $b$};
\draw[white, ultra thick] (-1.55,0.26) -- (-1.55,-0.26);
\draw[white, ultra thick] (1.55,0.26) -- (1.55,-0.26);
\node at (0,0) {\tiny $\dots$};
\end{tikzpicture}
= \\
& (A^4-A^{-4})
\begin{tikzpicture}[baseline=(current bounding box.center),scale=0.8]
\begin{scope}
\clip (-1.52,-1.45) rectangle (1.52,1.45);
\draw[fill=gray,opacity=0.2] (-1.5,1) rectangle (1.5,-1);
\draw[gray] (-1.5,1) rectangle (1.5,-1);
\draw[gray,fill=white] (-1.5,0) circle (0.25);
\draw[gray,fill=white] (1.5,0) circle (0.25);
\end{scope}
\draw[black, thick] plot [smooth, tension=0.5] coordinates { (-0.925,-1) (-0.85,-0.7) (-0.7,-0.55) (-0.35,-0.5) (0,-0.5) (1,-0.5) (1.5,-0.5) }; 
\draw[black, thick] plot [smooth, tension=0.5] coordinates { (-1.5,0.5) (-1.15,0.55) (-1,0.7) (-0.925,1) }; 
\draw[black, thick] plot [smooth, tension=0.5] coordinates { (-1.5,-0.5) (-0.975,-0.4) (-0.875,0.4) (-0.35,0.5) (1.5,0.5) }; 
\draw[gray,decorate,decoration={markings,mark=at position 0.55 with {\arrow{stealth}}}] (-1.5,1) -- (-0.35,1);
\draw[gray,decorate,decoration={markings,mark=at position 0.55 with {\arrow{stealth}}}] (-1.5,-1) -- (-0.35,-1);
\draw[gray,decorate,decoration={markings,mark=at position 0.55 with {\arrow{stealth}}}] (-1.5,0.25) -- (-1.5,1);
\draw[gray,decorate,decoration={markings,mark=at position 0.55 with {\arrow{stealth}}}] (-1.5,-1) -- (-1.5,-0.25);
\draw[gray,decorate,decoration={markings,mark=at position 0.55 with {\arrow{stealth}}}] (1.5,0.25) -- (1.5,1);
\draw[gray,decorate,decoration={markings,mark=at position 0.55 with {\arrow{stealth}}}] (1.5,-1) -- (1.5,-0.25);
\fill[white] (-0.35,-1.45) rectangle (0.35,1.45);
\node at (-0.925,1.25) {\tiny $c$};
\node at (-0.925,-1.25) {\tiny $c$};
\node at (-1.75,0.625) {\tiny $a$};
\node at (1.75,0.625) {\tiny $a$};
\node at (-1.75,-0.625) {\tiny $b$};
\node at (1.75,-0.625) {\tiny $b$};
\draw[white, ultra thick] (-1.55,0.26) -- (-1.55,-0.26);
\draw[white, ultra thick] (1.55,0.26) -- (1.55,-0.26);
\node at (0,0) {\tiny $\dots$};
\end{tikzpicture}
+(A^2-A^{-2})
\left(
\begin{tikzpicture}[baseline=(current bounding box.center),scale=0.8]
\begin{scope}
\clip (-1.52,-1.45) rectangle (1.52,1.45);
\draw[fill=gray,opacity=0.2] (-1.5,1) rectangle (1.5,-1);
\draw[gray] (-1.5,1) rectangle (1.5,-1);
\draw[gray,fill=white] (-1.5,0) circle (0.25);
\draw[gray,fill=white] (1.5,0) circle (0.25);
\end{scope}
\draw[black, thick] plot [smooth, tension=0.5] coordinates { (-0.925,-1) (-0.85,-0.7) (-0.7,-0.55) (-0.35,-0.5) (0,-0.5) (1,-0.5) (1.5,-0.5) }; 
\draw[black, thick] plot [smooth, tension=0.5] coordinates { (-0.925,1) (-0.85,0.7) (-0.7,0.55) (-0.35,0.5) (0,0.5) (1,0.5) (1.5,0.5) }; 
\draw[black, thick] plot [smooth, tension=0.5] coordinates { (-1.5,-0.5) (-0.975,-0.4) (-0.975,0.4) (-1.5,0.5) }; 
\draw[gray,decorate,decoration={markings,mark=at position 0.55 with {\arrow{stealth}}}] (-1.5,1) -- (-0.35,1);
\draw[gray,decorate,decoration={markings,mark=at position 0.55 with {\arrow{stealth}}}] (-1.5,-1) -- (-0.35,-1);
\draw[gray,decorate,decoration={markings,mark=at position 0.55 with {\arrow{stealth}}}] (-1.5,0.25) -- (-1.5,1);
\draw[gray,decorate,decoration={markings,mark=at position 0.55 with {\arrow{stealth}}}] (-1.5,-1) -- (-1.5,-0.25);
\draw[gray,decorate,decoration={markings,mark=at position 0.55 with {\arrow{stealth}}}] (1.5,0.25) -- (1.5,1);
\draw[gray,decorate,decoration={markings,mark=at position 0.55 with {\arrow{stealth}}}] (1.5,-1) -- (1.5,-0.25);
\fill[white] (-0.35,-1.45) rectangle (0.35,1.45);
\node at (-0.925,1.25) {\tiny $c$};
\node at (-0.925,-1.25) {\tiny $c$};
\node at (-1.75,0.625) {\tiny $a$};
\node at (1.75,0.625) {\tiny $a$};
\node at (-1.75,-0.625) {\tiny $b$};
\node at (1.75,-0.625) {\tiny $b$};
\draw[white, ultra thick] (-1.55,0.26) -- (-1.55,-0.26);
\draw[white, ultra thick] (1.55,0.26) -- (1.55,-0.26);
\node at (0,0) {\tiny $\dots$};
\end{tikzpicture}
+
\begin{tikzpicture}[baseline=(current bounding box.center),scale=0.8]
\begin{scope}
\clip (-1.52,-1.45) rectangle (1.52,1.45);
\draw[fill=gray,opacity=0.2] (-1.5,1) rectangle (1.5,-1);
\draw[gray] (-1.5,1) rectangle (1.5,-1);
\draw[gray,fill=white] (-1.5,0) circle (0.25);
\draw[gray,fill=white] (1.5,0) circle (0.25);
\end{scope}
\draw[black, thick] plot [smooth, tension=0.5] coordinates { (1.5,0.5) (-0.35,0.5) (-0.875,0.4) (-0.875,-0.4) (-0.35,-0.5) (1.5,-0.5) }; 
\draw[black, thick] plot [smooth, tension=0.5] coordinates { (-1.5,0.5) (-1.15,0.55) (-1,0.7) (-0.925,1) }; 
\draw[black, thick] plot [smooth, tension=0.5] coordinates { (-1.5,-0.5) (-1.15,-0.55) (-1,-0.7) (-0.925,-1) }; 
\draw[gray,decorate,decoration={markings,mark=at position 0.55 with {\arrow{stealth}}}] (-1.5,1) -- (-0.35,1);
\draw[gray,decorate,decoration={markings,mark=at position 0.55 with {\arrow{stealth}}}] (-1.5,-1) -- (-0.35,-1);
\draw[gray,decorate,decoration={markings,mark=at position 0.55 with {\arrow{stealth}}}] (-1.5,0.25) -- (-1.5,1);
\draw[gray,decorate,decoration={markings,mark=at position 0.55 with {\arrow{stealth}}}] (-1.5,-1) -- (-1.5,-0.25);
\draw[gray,decorate,decoration={markings,mark=at position 0.55 with {\arrow{stealth}}}] (1.5,0.25) -- (1.5,1);
\draw[gray,decorate,decoration={markings,mark=at position 0.55 with {\arrow{stealth}}}] (1.5,-1) -- (1.5,-0.25);
\fill[white] (-0.35,-1.45) rectangle (0.35,1.45);
\node at (-0.925,1.25) {\tiny $c$};
\node at (-0.925,-1.25) {\tiny $c$};
\node at (-1.75,0.625) {\tiny $a$};
\node at (1.75,0.625) {\tiny $a$};
\node at (-1.75,-0.625) {\tiny $b$};
\node at (1.75,-0.625) {\tiny $b$};
\draw[white, ultra thick] (-1.55,0.26) -- (-1.55,-0.26);
\draw[white, ultra thick] (1.55,0.26) -- (1.55,-0.26);
\node at (0,0) {\tiny $\dots$};
\end{tikzpicture}
\right)
\end{align*}
\caption{An identity in the skein algebra.\label{fig:skeinidentity}}
\end{figure}

\begin{case}[2]
$\widetilde{\gamma}$ contains a path connecting~$y_1$ to~$y_2'$.
\end{case}

In this case, if we reverse the orientation of~$S$ by reflecting Figure~\ref{fig:basecase} in a horizontal line, then we are in the situation considered above where there is a path connecting~$y_2$ to~$y_1'$. Thus we can apply a similar argument to see that $\gamma$ is contained in the $K$-subalgebra of $\mathscr{S}_{A,\boldsymbol{\lambda}}(S)$ generated by the curves $\gamma_i$ and~$\sigma_i$.

\begin{case}[3]
$\widetilde{\gamma}$ contains a path connecting~$y_1$ to~$y_2$.
\end{case}

If $n=2$ then $\gamma$ is disjoint from $\gamma_k$ for some~$k$, and hence the conclusion follows from Lemma~\ref{lem:avoidgamma}. If $n>2$ then we can find an index $k\in\{1,\dots,n\}$ and a diffeomorphism $\phi:\widetilde{S}\rightarrow\widetilde{S}$ that fixes~$\partial\widetilde{S}$ such that $\phi(\widetilde{\gamma}_k)\cap\widetilde{\gamma}=\emptyset$ where $\widetilde{\gamma}_k=\pi^{-1}(\gamma_k)$. Then conclusion then follows from Lemma~\ref{lem:Dehntwist} and the observation immediately following it.
\end{proof}

\begin{lemma}
\label{lem:evenintersections}
Let $\gamma\subset S$ be a simple multicurve. Suppose $\gamma\cap(a\cup b)$ consists of exactly two points where $a$ and $b$ are the segments illustrated in Figure~\ref{subfig:planarview}. Then $\gamma$ is contained in the $K$-subalgebra of~$\mathscr{S}_{A,\boldsymbol{\lambda}}(S)$ generated by the curves $\gamma_i$ and~$\sigma_i$ in Figure~\ref{fig:generators}.
\end{lemma}

\begin{proof}
Here we are allowing an arbitrary number of intersections between $\gamma$ and the curve~$c$. Consider the surface $\widetilde{S}$ illustrated in Figure~\ref{fig:evenintersections}. It is obtained from~$S$ by cutting along~$a$,~$b$, and~$c$, and we recover the surface~$S$ by identifying opposite sides as in Figure~\ref{subfig:planarview}. Let us write $\pi:\widetilde{S}\rightarrow S$ for the quotient map. Then there are points $x_1,\dots,x_m,x_1',\dots,x_m'\in\partial\widetilde{S}$ such that $\pi(x_i)=\pi(x_i')$ for $i=1,\dots,m$ are the points of~$\gamma\cap c$, and there are points $y_1$,~$y_1'\in\partial\widetilde{S}$ and $y_2$,~$y_2'\in\partial\widetilde{S}$ such that $\pi(y_1)=\pi(y_1')$ and $\pi(y_2)=\pi(y_2')$ are the two points of~$\gamma\cap(a\cup b)$. We know from Lemmas~\ref{lem:dontintersectc} and~\ref{lem:basecase} that desired statement is true for $m=0,1$. We will prove it for all values of~$m$ by induction. Namely, we assume it has been proved for all $m<M$ where $M\geq2$, and we will argue that it also holds for $m=M$.

\begin{figure}[ht]
\begin{tikzpicture}
\begin{scope}
\clip (-3.02,-1) rectangle (2.02,1.5);
\draw[fill=gray,opacity=0.2] (-3,1) rectangle (2,-1);
\draw[gray] (-3,1) rectangle (2,-1);
\draw[gray,fill=white] (-3,0) circle (0.25);
\draw[gray,fill=white] (-2,0) circle (0.25);
\draw[gray,fill=white] (-1,0) circle (0.25);
\draw[gray,fill=white] (1,0) circle (0.25);
\draw[gray,fill=white] (2,0) circle (0.25);
\end{scope}
\fill[white] (-0.35,-1.05) rectangle (0.35,1.1);
\node at (0,0) {\tiny $\dots$};
\node at (1.5,-1) {\tiny $\bullet$};
\node at (0.5,-1) {\tiny $\bullet$};
\node at (-0.5,-1) {\tiny $\bullet$};
\node at (-1.5,-1) {\tiny $\bullet$};
\node at (-2.5,-1) {\tiny $\bullet$};
\node at (1.5,1) {\tiny $\bullet$};
\node at (0.5,1) {\tiny $\bullet$};
\node at (-0.5,1) {\tiny $\bullet$};
\node at (-1.5,1) {\tiny $\bullet$};
\node at (-2.5,1) {\tiny $\bullet$};
\node at (-2.5,1.3) {\tiny $x_1$};
\node at (-1.5,1.3) {\tiny $x_2$};
\node at (-0.5,1.3) {\tiny $x_3$};
\node at (0.5,1.3) {\tiny $x_{m-1}$};
\node at (1.5,1.3) {\tiny $x_m$};
\node at (-2.5,-1.3) {\tiny $x_1'$};
\node at (-1.5,-1.3) {\tiny $x_2'$};
\node at (-0.5,-1.3) {\tiny $x_3'$};
\node at (0.5,-1.3) {\tiny $x_{m-1}'$};
\node at (1.5,-1.3) {\tiny $x_m'$};
\node at (-3.35,0.5) {\tiny $y_1$};
\node at (-3.35,-0.5) {\tiny $y_2$};
\node at (2.35,0.5) {\tiny $y_1'$};
\node at (2.35,-0.5) {\tiny $y_2'$};
\node at (-3,0.5) {\tiny $\bullet$};
\node at (-3,-0.5) {\tiny $\bullet$};
\node at (2,0.5) {\tiny $\bullet$};
\node at (2,-0.5) {\tiny $\bullet$};
\draw[white, ultra thick] (-3.05,0.26) -- (-3.05,-0.26);
\draw[white, ultra thick] (2.05,0.26) -- (2.05,-0.26);
\end{tikzpicture}
\caption{Surface in the proof of Lemma~\ref{lem:evenintersections}, for some~$m$ independent of~$n$.\label{fig:evenintersections}}
\end{figure}
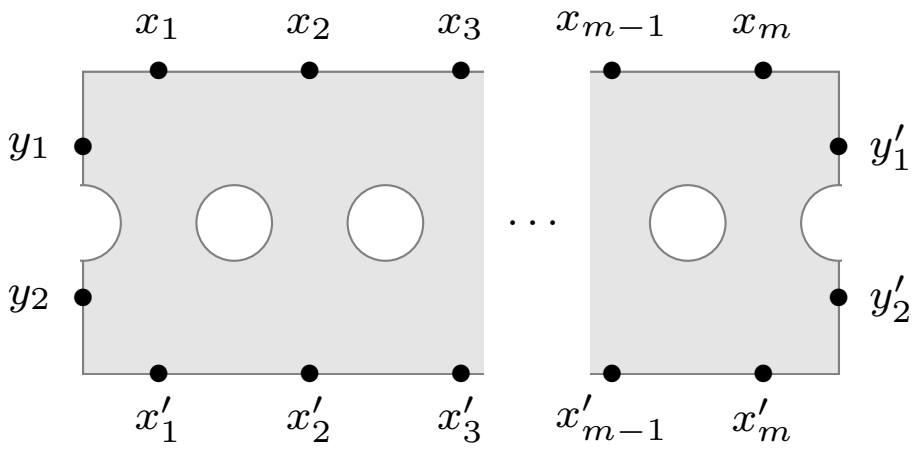

We can assume without loss of generality that the positions of the points $x_1,\dots,x_m,x_1',\dots,x_m'$, $y_1$, $y_1'$, $y_2$, and~$y_2'$ are as in Figure~\ref{fig:evenintersections}. Note that the preimage $\widetilde{\gamma}$ of $\gamma$ under the quotient map $\pi:\widetilde{S}\rightarrow S$ is a union of paths connecting these points. Note that $\widetilde{\gamma}$ cannot contain a path connecting~$y_1$ to~$x_2$ or a path connecting~$y_1$ to~$x_1'$ as this would contradict the simplicity of~$\gamma$.

\begin{case}[1]
$\widetilde{\gamma}$ contains a path connecting~$y_1$ to~$x_j$ for $j\in\{3,\dots,m\}$.
\end{case}

In this case, the points $x_1,\dots,x_{j-1}$ must be connected by paths in~$\widetilde{\gamma}$. Thus there exists $1\leq k<j$ such that $\widetilde{\gamma}$ contains a path connecting $x_k$ to~$x_{k+1}$. If $n=2$ then we can assume, after applying some power of $T_1T_2^{-1}$ that this path is isotopic, relative to its endpoints, to a path on the boundary of~$\widetilde{S}$. If $n>2$ then by Lemma~\ref{lem:Dehntwist} and the observation immediately following it, we can apply a composition of maps $T_i^{\pm1}T_j^{\mp1}$ and~$H_i^{\pm1}$ and assume that this path is again isotopic to a path on~$\partial\widetilde{S}$. In both cases, we see that the curve $\gamma$ is isotopic to a curve having fewer than $m$ intersections with~$c$. Hence the conclusion of the lemma holds in this case by the inductive hypothesis.

\begin{case}[2]
$\widetilde{\gamma}$ contains a path connecting~$y_1$ to~$y_1'$ or~$y_2'$.
\end{case}

Since we assume that $m=M\geq2$, there must be some indices $1\leq i\leq j\leq m$ such that the points $x_i,x_{i+1},\dots,x_j$ are connected by paths in~$\widetilde{\gamma}$. Hence we can argue as in Case~1 that the conclusion of the lemma holds in this case as well.

\begin{case}[3]
$\widetilde{\gamma}$ contains a path connecting~$y_1$ to~$x_j'$ for $j\in\{3,\dots,m\}$.
\end{case}

In this case, there must be indices $1\leq i\leq j\leq m$ such that the points $x_i',x_{i+1}',\dots,x_j'$ are connected by paths in~$\widetilde{\gamma}$. As in Case~1, we can assume that there exists $k$ such that $\widetilde{\gamma}$ contains a path connecting $x_k'$ to~$x_{k+1}'$ which is isotopic, relative to its endpoints, to a path on the boundary of~$\widetilde{S}$. This means that $\gamma$ is isotopic to a curve having fewer than $m$ intersections with~$c$. Hence the conclusion of the lemma holds by the inductive hypothesis.

\begin{case}[4]
$\widetilde{\gamma}$ contains a path connecting~$y_1$ to~$x_2'$.
\end{case}

In this case, the simplicity of $\gamma$ implies that $\widetilde{\gamma}$ must contain a path connecting~$y_2$ and~$x_1'$. Applying a composition of the maps $T_i^{\pm1} T_j^{\mp1}$ and $H_i^{\pm1}$, we can assume that $\gamma$ is homotopic to a curve having fewer than $m$ intersections with~$c$. Hence the conclusion of the lemma holds by the inductive hypothesis.

\begin{case}[5]
$\widetilde{\gamma}$ contains a path connecting~$y_1$ to~$y_2$.
\end{case}

In this case we can argue as in Case~3 in the proof of Lemma~\ref{lem:basecase}.

\begin{case}[6]
$\widetilde{\gamma}$ contains a path connecting~$y_1$ to~$x_1$.
\end{case}

If $\widetilde{\gamma}$ contains a path connecting~$y_2$ to~$x_1'$, we can argue as in Case~3 in the proof of Lemma~\ref{lem:basecase}. If $y_2$ is not connected to~$x_1'$, then by reversing the orientation of~$S$ we can reduce to one of the above cases.
\end{proof}

\subsection{The $\mathbb{Z}_2$-invariant subalgebra}
\label{sec:TheZ2InvariantSubalgebra}

Recall that in Section~\ref{sec:AZ2ActionOnTheSkeinAlgebra} we defined a nontrivial $\mathbb{Z}_2$-action on~$\mathscr{S}_{A,\boldsymbol{\lambda}}(S)$. To define this action, we needed to choose a collection of simple closed curves $\alpha_1,\dots,\alpha_{n+1}\subset S$ intersecting at a single point whose classes $[\alpha_i]$ form a basis for the unoriented homology $H_1(S,\mathbb{Z}_2)$. We choose~$\alpha_1$ to be the horizontal segment labeled~$c$ in Figure~\ref{subfig:planarview} and choose~$\alpha_i$ to be homologous to the curve~$\gamma_{i-1}$ for $i=2,\dots,n+1$. This gives the action of $\mathbb{Z}_2=\langle\epsilon\rangle$ on~$\mathscr{S}_{A,\boldsymbol{\lambda}}(S)$. Then $\mathscr{S}_{A,\boldsymbol{\lambda}}(S)$ has the structure of a $\mathbb{Z}_2$-graded algebra where a simple closed curve $\alpha\subset S$ has degree~zero if $\epsilon\cdot\alpha=\alpha$ and has degree~one if $\epsilon\cdot\alpha=-\alpha$. Note in particular that a curve of the type illustrated in Figure~\ref{subfig:even} has degree zero while a curve of the type illustrated in Figure~\ref{subfig:odda} or~\ref{subfig:oddb} has degree one.

\begin{proposition}
\label{prop:generateskeinsubalg}
Let $\mathscr{S}_{A,\boldsymbol{\lambda}}(S)^{\mathbb{Z}_2}$ be the algebra of invariants for the $\mathbb{Z}_2$-action described in the previous paragraph. Then $\mathscr{S}_{A,\boldsymbol{\lambda}}(S)^{\mathbb{Z}_2}$ coincides with the $K$-subalgebra of~$\mathscr{S}_{A,\boldsymbol{\lambda}}(S)$ generated by the curves $\gamma_i$ and~$\sigma_i$ in Figure~\ref{fig:generators}.
\end{proposition}

\begin{proof}
If $f$ is any element of~$\mathscr{S}_{A,\boldsymbol{\lambda}}(S)$, then by Lemma~\ref{lem:generateskein}, $f$ can be written as a finite sum $f=\sum_ic_if_i$ where $c_i\in K$ and $f_i$ is a monomial in simple closed curves of the types illustrated in Figure~\ref{fig:skeingenerators}. This element $f$ is invariant under the $\mathbb{Z}_2$-action if and only if it has degree zero with respect to the grading defined above. In this case, each $f_i$ is a product of simple closed curves as in Figure~\ref{fig:skeingenerators} where the total number of factors of the types illustrated in Figures~\ref{subfig:odda} and~\ref{subfig:oddb} is even. To show that $f_i$ lies in the $K$-subalgebra $\mathscr{A}\subset\mathscr{S}_{A,\boldsymbol{\lambda}}(S)$ generated by $\gamma_i$ and~$\sigma_i$, it suffices to show $\beta_1\dots\beta_l$,~$\alpha_1\beta_1\dots\beta_l\alpha_2\in\mathscr{A}$ where $\alpha_1$,~$\alpha_2\in\mathscr{S}_{A,\boldsymbol{\lambda}}(S)$ are simple closed curves as in Figures~\ref{subfig:odda} and~\ref{subfig:oddb} and $\beta_1,\dots,\beta_l\in\mathscr{S}_{A,\boldsymbol{\lambda}}(S)$ are simple closed curves as in Figure~\ref{subfig:even}. The fact that $\beta_1\dots\beta_l\in\mathscr{A}$ follows from Lemma~\ref{lem:avoidgamma}. We can represent the product $\alpha_1\beta_1\dots\beta_l\alpha_2$ by a framed link in~$S\times[0,1]$ and, using the skein~relations to resolve all crossings, write it as a sum $\sum_jd_jg_j$ where $d_j\in K$ and $g_j$ is a simple multicurve satisfying the hypotheses of Lemma~\ref{lem:evenintersections}. Then Lemma~\ref{lem:evenintersections} implies that $f_i\in\mathscr{A}$ for all~$i$, and hence $f\in\mathscr{A}$. This proves $\mathscr{S}_{A,\boldsymbol{\lambda}}(S)^{\mathbb{Z}_2}\subset\mathscr{A}$, and the reverse inclusion $\mathscr{A}\subset\mathscr{S}_{A,\boldsymbol{\lambda}}(S)^{\mathbb{Z}_2}$ is obvious.
\end{proof}

\section{Genus one Coulomb branches}
\label{sec:GenusOneCoulombBranches}

In this section, we recall the definition of the quantized $K$-theoretic Coulomb branch algebra. We describe a class of quantized Coulomb branches associated to pants decompositions of surfaces of genus one.

\subsection{Quantized $K$-theoretic Coulomb branches}
\label{sec:QuantizedKTheoreticCoulombBranches}

We start by recalling the construction of Braverman, Finkelberg, and Nakajima~\cite{BFN18}, referring to our previous paper~\cite{AKS25} and~\cite{CW23a} for details. Below we write $G$ for a complex, connected, reductive group and write~$N$ for a complex representation of~$G$. We write $\mathcal{K}=\mathbb{C}(\!( z)\!)$ and $\mathcal{O}=\mathbb{C}\llbracket z\rrbracket$. We write~$G_{\mathcal{K}}$ and~$G_{\mathcal{O}}$ for the $\mathcal{K}$- and $\mathcal{O}$-valued points of~$G$, respectively, and write $N_{\mathcal{K}}=N\otimes\mathcal{K}$ and $N_{\mathcal{O}}=N\otimes\mathcal{O}$. We also write $\Gr_G=G_{\mathcal{K}}/G_{\mathcal{O}}$ for the affine Grassmannian of~$G$.

The construction begins with the quotient 
\[
\mathcal{T}_{G,N}=\left(G_{\mathcal{K}}\times N_{\mathcal{O}}\right)/G_{\mathcal{O}}
\]
where an element $b\in G_{\mathcal{O}}$ acts on a pair $(g,n)\in G_{\mathcal{K}}\times N_{\mathcal{O}}$ by the rule $b\cdot(g,n)=(gb^{-1},bn)$. We write $[g,n]$ for the equivalence class of $(g,n)$ in this quotient. Let $j_1:\Gr_G\times N_{\mathcal{O}}\rightarrow\Gr_G\times N_{\mathcal{K}}$ be the natural inclusion, and let $j_2:\mathcal{T}_{G,N}\rightarrow\Gr_G\times N_{\mathcal{K}}$ be the map $[g,n]\mapsto([g],gn)$. The spaces $\Gr_G$ and $\mathcal{T}_{G,N}$ are ind-schemes, and the \emph{variety of triples} is the the fiber product 
\[
\xymatrix{
\mathcal{R}_{G,N} \ar[r] \ar[d] & \Gr_G\times N_{\mathcal{O}} \ar[d]^{j_1} \\
\mathcal{T}_{G,N} \ar[r]_-{j_2} & \Gr_G\times N_{\mathcal{K}}
}
\]
in the category of derived ind-schemes~\cite{CW23a}.

There is a natural action of~$G_{\mathcal{O}}$ on~$\mathcal{R}_{G,N}$. One also has a $\mathbb{C}^*$-action on~$\mathcal{R}_{G,N}$ where $t^{\frac{1}{2}}\in\mathbb{C}^*$ acts on $[g,n]\in\mathcal{R}_{G,N}$ by $t^{\frac{1}{2}}\cdot[g(z),n(z)]=[g(tz),t^{\frac{1}{2}}n(tz)]$. One can define the $G_{\mathcal{O}}\rtimes\mathbb{C}^*$-equivariant $K$-theory $K^{G_{\mathcal{O}}\rtimes\mathbb{C}^*}(\mathcal{R}_{G,N})$ of the variety of triples~\cite{CW23a}. This $K$-theory is defined over~$\mathbb{C}$ so that it has the structure of a complex vector space. It also admits a natural convolution product making it into an associative $\mathbb{C}$-algebra~\cite{CW23a}. This algebra is called the \emph{quantized $K$-theoretic Coulomb branch} associated to~$(G,N)$.

In fact, if $N$ is a representation of a group $\widetilde{G}$ containing $G$ as a normal subgroup, then we can consider a more general version of the Coulomb branch algebra defined as the equivariant $K$-theory $K^{\widetilde{G}_{\mathcal{O}}\rtimes\mathbb{C}^*}(\mathcal{R}_{G,N})$ equipped with a convolution product. In this context, $G$ is called the \emph{gauge group} and the quotient $F=\widetilde{G}/G$ is called the \emph{flavor symmetry group}. In the examples of interest in this section, the group $\widetilde{G}$ will always arise as a product $\widetilde{G}=G\times F$.

\subsection{The associated graded algebra}
\label{sec:TheAssociatedGradedAlgebra}

There is a natural projection $\pi:\mathcal{R}_{G,N}\rightarrow\Gr_G$ given by $\pi([g,n])=gG_{\mathcal{O}}$. The affine~Grassmannian $\Gr_G$ has a well known decomposition 
\[
\Gr_G=\bigsqcup_{\lambda\in\Lambda^+}\Gr_G^\lambda
\]
where $\Lambda^+$ is the set of dominant coweights of~$G$ and $\Gr_G^\lambda$ is the $G_{\mathcal{O}}$-orbit of $z^\lambda G_{\mathcal{O}}$ in the affine~Grassmannian. The closure of this $G_{\mathcal{O}}$-orbit is the union $\overline{\Gr_G^\lambda}=\bigsqcup_{\mu\leq\lambda}\Gr_G^\mu$ where $\leq$ denotes the standard partial order on~$\Lambda^+$. Below we will write $\mathcal{R}_\lambda\coloneqq\mathcal{R}_{G,N}\times_{\Gr_G}\Gr_G^\lambda$ and $\mathcal{R}_{\leq\lambda}\coloneqq\mathcal{R}_{G,N}\times_{\Gr_G}\overline{\Gr}_G^\lambda$. Then $\mathcal{R}_\lambda$ is open in~$\mathcal{R}_{\leq\lambda}$ and we write $\mathcal{R}_{<\lambda}\coloneqq\mathcal{R}_{\leq\lambda}\setminus\mathcal{R}_\lambda$ for the complement. Each of the spaces $\mathcal{R}_\lambda$, $\mathcal{R}_{\leq\lambda}$, and~$\mathcal{R}_{<\lambda}$ is $\widetilde{G}_{\mathcal{O}}\rtimes\mathbb{C}^*$-invariant, and we recover the full variety of triples as the direct limit $\mathcal{R}_{G,N}=\displaystyle\lim_{\longrightarrow}\mathcal{R}_\lambda$.

We now write $\mathcal{A}=K^{\widetilde{G}_{\mathcal{O}}\rtimes\mathbb{C}^*}(\mathcal{R}_{G,N})$ for the quantized Coulomb branch and write $\mathcal{A}_{\leq\lambda}=K^{\widetilde{G}_{\mathcal{O}}\rtimes\mathbb{C}^*}(\mathcal{R}_{\leq\lambda})$ and $\mathcal{A}_{<\lambda}=K^{\widetilde{G}_{\mathcal{O}}\rtimes\mathbb{C}^*}(\mathcal{R}_{\leq\lambda})$. As in Section~6(i) of~\cite{BFN18}, the convolution product restricts to a map 
\[
*:\mathcal{A}_{\leq\lambda}\times\mathcal{A}_{\leq\mu}\rightarrow\mathcal{A}_{\leq\lambda+\mu}
\]
for all $\lambda$,~$\mu\in\Lambda^+$. Thus $\mathcal{A}$ is a filtered algebra with associated graded 
\[
\gr^\bullet\mathcal{A}=\bigoplus_{\lambda\in\Lambda^+}\mathcal{A}_{\leq\lambda}/\mathcal{A}_{<\lambda}.
\]
To understand the multiplication in this associated graded algebra, let $T\subset G$ and $T_F\subset F$ be maximal tori. Then $N$ decomposes as a direct sum $N=\bigoplus_iN_{(\nu_i,\zeta_i)}$ where $N_{(\nu_i,\zeta_i)}$ is a $T\times T_F\times\mathbb{C}^*$-weight space of $T$-weight~$\nu_i$ and $T_F$-weight~$\zeta_i$. For any $\lambda$,~$\mu\in\Lambda^+$ and any index~$i$, define an element $A_{\lambda,\mu}^i\in\mathbb{C}[T\times T_F\times\mathbb{C}^*]^{W_{\lambda+\mu}}$ by the formula 
\[
A_{\lambda,\mu}^i=
\begin{cases}
\displaystyle\prod_{j=1}^{d(\nu_i(\lambda),\nu_i(\mu))}\left(1-e^{-\nu_i-\zeta_i}q^{-2(\nu_i(\lambda)-j+\frac{1}{2})}\right) &\text{if $\nu_i(\lambda)\geq0\geq\nu_i(\mu)$} \\
\displaystyle\prod_{j=1}^{d(\nu_i(\lambda),\nu_i(\mu))}\left(1-e^{-\nu_i-\zeta_i}q^{-2(\nu_i(\lambda)+j-\frac{1}{2})}\right) &\text{if $\nu_i(\lambda)\leq0\leq\nu_i(\mu)$} \\
1 &\text{otherwise}
\end{cases}
\]
where 
\[
d(a,b)=
\begin{cases}
0 &\text{if $a$,~$b$ have the same sign} \\
\min(|a|,|b|) &\text{if $a$,~$b$ have different signs}
\end{cases}
\]
for $a,b\in\mathbb{Z}$ and $e^\chi\in\mathbb{C}[T\times T_F\times\mathbb{C}^*]$ is obtained by viewing $\chi\in X^*(T\times T_F\times\mathbb{C}^*)$ as a regular function on $T\times T_F\times\mathbb{C}^*$.

For any derived stack~$V$, let us write $V^{\mathrm{cl}}$ for the underlying classical scheme and $\iota:V^{\mathrm{cl}}\rightarrow V$ for the closed embedding. We will consider the class $r_\lambda\coloneqq[\iota_*\mathcal{O}_{\mathcal{R}_\lambda^{\mathrm{cl}}}]\in K^{\widetilde{G}_{\mathcal{O}}\rtimes\mathbb{C}^*}(\mathcal{R}_\lambda)$ obtained by pushing forward the structure sheaf of~$\mathcal{R}_\lambda^{\mathrm{cl}}$ along this closed embedding. We will use the following facts to calculate products in the associated graded algebra.

\begin{proposition}[\cite{AKS25}, Lemma~4.2 and Proposition~4.3]
\label{prop:homogeneouscomponent}
For any $\lambda\in\Lambda^+$, we have 
\[
\gr^\lambda\mathcal{A}\cong K^{\widetilde{G}_{\mathcal{O}}\rtimes\mathbb{C}^*}(\mathcal{R}_\lambda)\cong\mathbb{C}[T\times T_F\times\mathbb{C}^*]^{W_\lambda}\cdot r_\lambda
\]
where $W_\lambda$ is the stabilizer of~$\lambda$ in the Weyl~group of~$G$.
\end{proposition}

\begin{proposition}[\cite{AKS25}, Proposition~4.4]
\label{prop:multiplicationformula}
For any $\lambda$,~$\mu\in\Lambda^+$ and any $f\in\mathbb{C}[T\times T_F\times\mathbb{C}^*]^{W_\lambda}$, $g\in\mathbb{C}[T\times T_F\times\mathbb{C}^*]^{W_\mu}$, we have 
\[
fr_\lambda*gr_\mu=\left(\prod_iA_{\lambda,\mu}^i\right)f\sigma_\lambda(g)r_{\lambda+\mu}
\]
where $\sigma_\lambda$ is the algebra automorphism defined by setting $\sigma_\lambda(e^\chi)=q^{2\lambda(\chi)}e^\chi$ for any character $\chi\in X^*(T\times T_F\times\mathbb{C}^*)$ and extending linearly.
\end{proposition}

\begin{corollary}[\cite{AKS25}, Corollary~4.5]
\label{cor:AKS4.5}
For all integers $k$,~$l\geq0$ and all $\lambda\in\Lambda^+$, we have 
\[
r_{k\lambda}*r_{l\lambda}=r_{(k+l)\lambda}.
\]
\end{corollary}

\subsection{Gauge and flavor symmetry groups}
\label{sec:GaugeAndFlavorSymmetryGroups}

In the following, we will consider the gauge group given by $G=\prod_{i\in\mathbb{Z}_n}G_i$ where $G_i=\mathrm{SL}_2(\mathbb{C})$ for all $i\in\mathbb{Z}_n$ and the flavor symmetry group given by $F=\prod_{a\in\mathbb{Z}_n}F_a$ where $F_a=\mathbb{C}^*$ for all $a\in\mathbb{Z}_n$. We will write 
\[
N=\bigoplus_{j\in\mathbb{Z}_n}N_j\otimes N_{j+1}
\]
where $N_j=\mathbb{C}^2$ for all $j\in\mathbb{Z}_n$. For any $g\in G_i$ and any $v_j\in N_j$, $v_{j+1}\in N_{j+1}$, we define 
\[
g\cdot (v_j\otimes v_{j+1})=
\begin{cases}
gv_j\otimes v_{j+1} & \quad\text{if $i=j$} \\
v_j\otimes gv_{j+1} & \quad\text{if $i=j+1$} \\
v_j\otimes v_{j+1} & \quad\text{otherwise}.
\end{cases}
\]
Extending linearly, we get an action of $G_i$ on the tensor product $N_j\otimes N_{j+1}$. Thus we get an action of each $G_i$ on~$N$. These actions commute, and so we obtain an action of~$G$ on~$N$. Similarly, there is an action of~$F_a$ on~$N_j\otimes N_{j+1}$ where an element of~$F_a$ acts by scalar multiplication when $a=j$ or $a=j+1$ and trivially otherwise. Thus we obtain an action of~$F$ on~$N$. We note that the representations of $G$ and $F$ defined in this way are precisely the ones that the first and third named authors associated to a pants decomposition of the surface~$S_{1,n}$ in Section~4.1 of~\cite{AS24a}.

Let $T\coloneqq T_1\times\dots\times T_n\subset G$ where $T_i\subset G_i$ is the subgroup of diagonal matrices for every $i\in\mathbb{Z}_n$, and let $T_F\coloneqq F_1\times\dots\times F_n$. If we write $X_*(T_i)=\mathbb{Z}\alpha_i$, then the lattice of cocharacters of~$T$ is 
\[
\Lambda\coloneqq X_*(T)=\bigoplus_{i=1}^n\mathbb{Z}\alpha_i.
\]
In particular, any $\lambda\in\Lambda$ can be written uniquely as $\lambda=\sum_i\lambda_i\alpha_i$ for some $\lambda_i\in\mathbb{Z}$, and we can define the \emph{support} of $\lambda$ to be the set $\supp(\lambda)=\{i:\lambda_i\neq0\}$. If we also write $X^*(T_i)=\mathbb{Z}\omega_i$ and $X^*(F_i)=\mathbb{Z}\eta_i$, then we have 
\[
\mathbb{C}[T]=\mathbb{C}[X_1^{\pm1},\dots,X_n^{\pm1}], \quad \mathbb{C}[T_F]=\mathbb{C}[t_1^{\pm1},\dots,t_n^{\pm1}]
\]
where $X_i\coloneqq e^{\omega_i}$ and $t_i\coloneqq e^{\eta_i}$. Note that the set of $T$-weights for the representation~$N$ is 
\[
\wt(N)=\{\pm\omega_i\pm\omega_{i+1}:i\in\mathbb{Z}_n\}
\]
where all signs are independent. Proposition~\ref{prop:multiplicationformula} implies that $r_\lambda*r_\mu=r_{\lambda+\mu}$ if $\nu(\lambda)$ and $\nu(\mu)$ have the same sign for all $\nu\in\wt(N)$. For any cocharacter $\lambda=\sum_i\lambda_i\alpha_i\in\Lambda$ we have $(\pm\omega_i\pm\omega_{i+1})(\lambda)=\pm\lambda_i\pm\lambda_{i+1}$. It follows that, if $\lambda$,~$\mu\in\Lambda^+$ are dominant coweights, then $\nu(\lambda)$ and $\nu(\mu)$ can have different signs for $\nu\in\wt(N)$ only when $\nu=\pm(\omega_i-\omega_{i+1})$. For convenience, we will use the notation $\xi_i\coloneqq\omega_i-\omega_{i+1}$.

\subsection{Generating the associated graded}
\label{sec:GeneratingTheAssociatedGraded}

We will consider the algebra $\mathscr{G}$ obtained from the associated graded $\gr^\bullet\mathcal{A}$ by extending scalars to the field of rational functions $\mathbb{C}(q^{\frac{1}{2}},t_1,\dots,t_n)$, and we will write $\mathscr{B}\subset\mathscr{G}$ for the $\mathbb{C}(q^{\frac{1}{2}},t_1,\dots,t_n)$-subalgebra generated by the elements $X_i+X_i^{-1}$ and~$r_{\alpha_i}\coloneqq[\iota_*\mathcal{O}_{\mathcal{R}_{\alpha_i}^{\mathrm{cl}}}]$ for $i=1,\dots,n$. The following facts were used in~\cite{AKS25} to study Coulomb branches associated to surfaces of genus zero, but they remain true for the Coulomb branches that we associate to surfaces of genus one.

\begin{lemma}[\cite{AKS25}, Lemma~5.1]
\label{lem:AKS5.1}
If $\lambda=\sum_i\lambda_i\alpha_i\in\Lambda^+$ and $j\in\supp(\lambda)$, then 
\[
r_\lambda(X_j+X_j^{-1})=(q^{2\lambda_j}X_j+q^{-2\lambda_j}X_j^{-1})r_\lambda.
\]
\end{lemma}

\begin{lemma}[\cite{AKS25}, Lemma~5.2]
\label{lem:AKS5.2}
If $\lambda\in\Lambda^+$ and we have $r_\lambda\in\mathscr{B}$, then we have $fr_\lambda\in\mathscr{B}$ for all $f\in\mathbb{C}[T\times T_F\times\mathbb{C}^*]^{W_\lambda}$.
\end{lemma}

To go beyond the results of~\cite{AKS25}, we need the following additional statement, which is an analog of Lemma~\ref{lem:doubleloop} above.

\begin{lemma}
\label{lem:rdelta}
If $\delta=\sum_{i=1}^n\alpha_i$ then $r_\delta\in\mathscr{B}$.
\end{lemma}

\begin{proof}
Let $K\coloneqq\mathbb{C}(q^{\frac{1}{2}},t_1,\dots,t_n)$ and consider the set 
\[
\mathfrak{I}=\left\{a\in K[X_1^{\pm1},\dots,X_n^{\pm1}]:ar_\delta\in\mathscr{B}\right\}.
\]
We claim that $\mathfrak{I}$ is an ideal in $K[X_1^{\pm1},\dots,X_n^{\pm1}]$. Clearly, $\mathfrak{I}$ is closed under addition. If $a\in\mathfrak{I}$ then it follows from Lemma~\ref{lem:AKS5.1} and the definition of~$\mathscr{B}$ that 
\[
(q^2X_j+q^{-2}X_j^{-1})ar_\delta=ar_\delta(X_j+X_j^{-1})\in\mathscr{B}
\]
and therefore $(q^2X_j+q^{-2}X_j^{-1})a\in\mathfrak{I}$. The definitions of $\mathscr{B}$ and $\mathfrak{J}$ also imply that $(X_j+X_j^{-1})a\in\mathfrak{I}$. It follows that we have 
\[
X_ja=\frac{(q^2X_j+q^{-2}X_j^{-1})a-q^{-2}(X_j+X_j^{-1})a}{q^2-q^{-2}}\in\mathfrak{I},
\]
for all values of the index $j=1,\dots,n$. Similarly, $X_j^{-1}a\in\mathfrak{I}$ for all values of~$j$. It follows that we have $fa\in\mathfrak{I}$ for any $f\in K[X_1^{\pm1},\dots,X_n^{\pm1}]$, which proves the claim.

Now by the multiplication formula in Proposition~\ref{prop:multiplicationformula}, we have the identity 
\begin{equation}
\label{eqn:productcalculationCoulomb}
\begin{split}
r_{\alpha_i}*r_{\delta-\alpha_i} = &\left(1-e^{-\xi_i-\eta_{i+1}}q^{-1}\right)\left(1-e^{\xi_i-\eta_{i+1}}q\right) \\
&\qquad \left(1-e^{-\xi_{i-1}-\eta_i}q\right)\left(1-e^{\xi_{i-1}-\eta_i}q^{-1}\right)r_\delta.
\end{split}
\end{equation}
Substituting $z_i\coloneqq X_iX_{i+1}^{-1}=e^{\xi_i}$ and $t_i=e^{\eta_i}$ into this identity, we see that 
\[
P_i\coloneqq(1-z_i^{-1}t_{i+1}^{-1}q^{-1})(1-z_it_{i+1}^{-1}q)(1-z_{i-1}^{-1}t_i^{-1}q)(1-z_{i-1}t_i^{-1}q^{-1})\in\mathfrak{I}.
\]
Similarly, we have 
\[
Q_i\coloneqq(1-z_i^{-1}t_{i+1}^{-1}q)(1-z_it_{i+1}^{-1}q^{-1})(1-z_{i-1}^{-1}t_i^{-1}q^{-1})(1-z_{i-1}t_i^{-1}q)\in\mathfrak{I}
\]
since $r_{\delta-\alpha_i}*r_{\alpha}=Q_ir_\delta$ by the formula in Proposition~\ref{prop:multiplicationformula}.

To prove the statement in the lemma, we need to show that $1\in\mathfrak{I}$. Assume on the contrary that $1\not\in\mathfrak{I}$. Then there exists a maximal ideal $\mathfrak{m}\subset K[X_1^{\pm1},\dots,X_n^{\pm1}]$ such that $\mathfrak{I}\subset\mathfrak{m}$. Thus we have $P_i=Q_i=0$ in the field $\Bbbk\coloneqq K[X_1^{\pm1},\dots,X_n^{\pm1}]/\mathfrak{m}$. Solving the equation $P_i=0$ leads to $z_i=t_{i+1}^{\pm1}q^{-1}$ or $z_{i-1}=t_i^{\pm1}q$ in~$\Bbbk$. Likewise, solving the equation $Q_i=0$ leads to $z_i=t_{i+1}^{\pm1}q$ or $z_{i-1}=t_i^{\pm1}q^{-1}$ in~$\Bbbk$. So in order to have $P_i=Q_i=0$ we must have either $z_i=t_{i+1}^{\pm1}q^{-1}$ and $z_{i-1}=t_i^{\pm1}q^{-1}$ or else $z_i=t_{i+1}^{\pm1}q$ and $z_{i-1}=t_i^{\pm1}q$ in~$\Bbbk$. This means we can find signs $\varepsilon_i,\varepsilon\in\{\pm1\}$ such that 
\[
\prod_{i\in\mathbb{Z}_n}t_i^{\varepsilon_i}\cdot q^{\varepsilon n}=\prod_iz_i=1 \quad\text{in $\Bbbk$}.
\]
This implies $\prod_{i\in\mathbb{Z}_n}t_i^{\varepsilon_i}\cdot q^{\varepsilon n}-1\in\mathfrak{m}$. If this element is nonzero, then it is a unit in $K[X_1^{\pm1},\dots,X_n^{\pm1}]$ because $K$ is a field. Since $\mathfrak{m}$ is maximal, we must have $\prod_{i\in\mathbb{Z}_n}t_i^{\varepsilon_i}\cdot q^{\varepsilon n}=1$ in~$K$, contradicting the fact that the $t_i$ and $q$ are algebraically independent.
\end{proof}

\begin{lemma}
\label{lem:generateassociatedgraded}
We have $\mathscr{B}=\mathscr{G}$. That is, $\mathscr{G}$ is generated as a $\mathbb{C}(q^{\frac{1}{2}},t_1,\dots,t_n)$-algebra by the elements $X_i+X_i^{-1}$ and $r_{\alpha_i}$ for $i=1,\dots,n$.
\end{lemma}

\begin{proof}
We know from Proposition~\ref{prop:homogeneouscomponent} that $\mathscr{G}$ is spanned by a set of elements of the form $fr_\lambda$ where $\lambda\in\Lambda^+$ and $f\in\mathbb{C}[T\times T_F\times\mathbb{C}^*]^{W_\lambda}$. By Lemma~\ref{lem:AKS5.2}, it therefore suffices to show that $r_\lambda\in\mathscr{B}$ for all $\lambda\in\Lambda^+$. The proof of Lemma~5.4 in~\cite{AKS25} shows that this is true whenever $\supp(\lambda)\neq\mathbb{Z}_n$. Thus we only need to show that $r_\lambda\in\mathscr{B}$ when $\supp(\lambda)=\mathbb{Z}_n$.

Suppose $\supp(\lambda)=\mathbb{Z}_n$ and consider $j\in\supp(\lambda)$ such that $\lambda_j=\min\{\lambda_i:i\in\mathbb{Z}_n\}$. Then we can write $\lambda=\lambda_j\delta+\lambda'$ where $\delta=\sum_l\alpha_l$ and $\lambda'=\sum_{l\in\mathbb{Z}_n}(\lambda_l-\lambda_j)\alpha_l$. We have $\xi_l(\lambda_j\delta)=0$ for all~$l$ by the definition of~$\xi_l$, so Proposition~\ref{prop:multiplicationformula} implies $r_\lambda=r_{\lambda_j\delta}*r_{\lambda'}$. We have $r_{\lambda_j\delta}=r_\delta^{\lambda_j}\in\mathscr{B}$ by Corollary~\ref{cor:AKS4.5} and Lemma~\ref{lem:rdelta}, and $r_{\lambda'}\in\mathscr{B}$ since $\supp(\lambda')\neq\mathbb{Z}_n$. Hence $r_\lambda\in\mathscr{B}$ as desired.
\end{proof}

\subsection{Generating the Coulomb branch}
\label{sec:GeneratingTheCoulombBranch}

Finally, we return to the quantized Coulomb branch $\mathcal{A}=K^{\widetilde{G}_{\mathcal{O}}\rtimes\mathbb{C}^*}(\mathcal{R}_{G,N})$ associated to the gauge and flavor symmetry groups in Section~\ref{sec:GaugeAndFlavorSymmetryGroups}. By the general properties of equivariant $K$-theory, this quantized Coulomb branch contains the subalgebra 
\begin{align*}
K^{\widetilde{G}\times\mathbb{C}^*}(\mathrm{pt}) &\cong K^{T\times F\times\mathbb{C}^*}(\mathrm{pt})^W \\
&\cong \mathbb{C}[q^{\pm\frac{1}{2}},t_i^{\pm1},X_i^{\pm1}:i=1,\dots,n]^W \\
&\cong \mathbb{C}[q^{\pm\frac{1}{2}},t_i^{\pm1},X_i+X_i^{-1}:i=1,\dots,n]
\end{align*}
where $W$ denotes the Weyl group of $G$ acting on~$\mathbb{C}[T]\cong\mathbb{C}[X_1^{\pm1},\dots,X_n^{\pm1}]$ in the natural way. Note that we write $X_i+X_i^{-1}$ for an element of $\mathcal{A}$ and also for the corresponding element of~$\gr^\bullet\mathcal{A}$. Similarly, we write $r_\lambda=[\iota_*\mathcal{O}_{\overline{\mathcal{R}}_\lambda^{\mathrm{cl}}}]$ for the class in~$\mathcal{A}$ obtained from the structure sheaf of the closure $\overline{\mathcal{R}}_\lambda$ and also for the corresponding element of~$\gr^\bullet\mathcal{A}$. The elements $q^{\frac{1}{2}},t_1^{\pm1},\dots,t_n^{\pm1}$ are central in~$\mathcal{A}$, and we write 
\[
\mathscr{A}=\mathcal{A}\otimes_{\mathbb{C}[q^{\frac{1}{2}},t_1^{\pm1},\dots,t_n^{\pm1}]}\mathbb{C}(q^{\frac{1}{2}},t_1,\dots,t_n)
\]
for the algebra obtained from~$\mathcal{A}$ by extending scalars to rational functions in these variables.

\begin{proposition}
\label{prop:generateCoulombbranch}
$\mathscr{A}$ is generated as a $\mathbb{C}(q^{\frac{1}{2}},t_1,\dots,t_n)$-algebra by the elements $X_i+X_i^{-1}$ and~$r_{\alpha_i}$ for $i=1,\dots,n$.
\end{proposition}

\begin{proof}
The algebra $\mathscr{A}$ has a filtration induced by the filtration on~$\mathcal{A}$, and the associated graded algebra is $\gr^\bullet\mathscr{A}=\gr^\bullet\mathcal{A}\otimes_{\mathbb{C}[q^{\pm\frac{1}{2}},t_1^{\pm1},\dots,t_n^{\pm1}]}\mathbb{C}(q^{\frac{1}{2}},t_1,\dots,t_n)=\mathscr{G}$. Thus the statement follows from Lemma~\ref{lem:generateassociatedgraded}.
\end{proof}

\section{Proof of the main result}
\label{sec:ProofOfTheMainResult}

In this section, we prove that the $\mathbb{Z}_2$-invariant subalgebra of the skein algebra can be identified with a quantized $K$-theoretic Coulomb branch.

\subsection{Polynomial representation of the skein algebra}
\label{sec:PolynomialRepresentationOfTheSkeinAlgebra}

The proof of our main result depends crucially on the existence of a special ``polynomial'' representation of the relative skein algebra. This representation is a renormalized version of the quantum trace map introduced in the work of Detcherry and Santharoubane~\cite{DS25}. To describe it precisely, let $\mathbf{t}=(t_a)_{a\in\mathbb{Z}_n}$ be a tuple of formal variables and write $\mathscr{X}_{q,\mathbf{t}}^0$ for the $\mathbb{C}(q^{\frac{1}{2}},t_a:a\in\mathbb{Z}_n)$-algebra generated by variables $X_i^{\pm\frac{1}{2}}$ and~$\varpi_i^{\pm1}$ for~$i\in\mathbb{Z}_n$ subject to the relations 
\[
\varpi_iX_j^{\frac{1}{2}}=q^{\delta_{ij}/2}X_j^{\frac{1}{2}}\varpi_i, \quad [X_i^{\frac{1}{2}},X_j^{\frac{1}{2}}]=[\varpi_i,\varpi_j]=0.
\]
Write $\mathscr{X}_{q,\mathbf{t}}$ for the localization of $\mathscr{X}_{q,\mathbf{t}}^0$ at the multiplicative subset generated by the elements $q^{m/2}X_i-q^{-m/2}X_i^{-1}$ for $m\in\mathbb{Z}$ and $1-q^m$ for $m\in\mathbb{Z}\setminus\{0\}$.

\begin{proposition}
\label{prop:skeinrep}
There is an injective $\mathbb{C}$-algebra homomorphism $\mathscr{S}_{A,\boldsymbol{\lambda}}(S_{1,n})^{\mathbb{Z}_2}\rightarrow\mathscr{X}_{q,\mathbf{t}}$ that maps $A\mapsto q^{-\frac{1}{2}}$, $\lambda_a\mapsto t_a$, and maps 
\begin{align*}
\gamma_i &\mapsto -X_i-X_i^{-1}, \\
\sigma_i &\mapsto T_i(X_i)(\tau_i-1)+T_i(X_i^{-1})(\tau_i^{-1}-1)-qt_it_{i+1}-q^{-1}t_i^{-1}t_{i+1}^{-1}
\end{align*}
where 
\[
T_i(x)=-q^{-1}t_i^{-1}t_{i+1}^{-1}\frac{(1-qt_iX_{i-1}x)(1-qt_iX_{i-1}^{-1}x)(1-qt_{i+1}X_{i+1}x)(1-qt_{i+1}X_{i+1}^{-1}x)}{(1-x^2)(1-q^2x^2)}
\]
and $\tau_i=\varpi_i^2$.
\end{proposition}

\begin{proof}
We first recall the setup from Section~3.3 of~\cite{AKS25}. Suppose we are given a finite connected ribbon graph $\Gamma$ in~$\mathbb{R}^3$ such that every vertex of~$\Gamma$ is either trivalent or univalent. Then we can consider a handlebody $M$ defined as the closure in $\mathbb{R}^3$ of a small tubular neighborhood of~$\Gamma$. The boundary of this handlebody is a closed surface~$\bar{S}$, and we can consider the subsurface $S\subset\bar{S}$ obtained by removing a small disk $D_a\subset\bar{S}$ around each univalent vertex~$a$ of~$\Gamma$. Let $\Gamma_1$ be the set of edges of~$\Gamma$ and $\Gamma_1^*\subset\Gamma_1$ the subset of edges incident to univalent vertices. If $\mathbf{C}=(C_a)_{a\in\Gamma_1^*}$ is a tuple of formal variables associated to elements of~$\Gamma_1^*$, then we can consider the $\mathbb{C}(A,C_a:a\in\Gamma_1^*)$-algebra $\mathscr{Z}_{A,\mathbf{C}}^0(\Gamma)$ generated by variables $Q_i^{\pm1}$, $E_i^{\pm1}$ for~$i\in\Gamma_1\setminus\Gamma_1^*$ subject to the relations $Q_iE_j=A^{\delta_{ij}}E_jQ_i$ and $[Q_i,Q_j]=[E_i,E_j]=0$ for $i$,~$j\in\Gamma_1\setminus\Gamma_1^*$. We let $\mathscr{Z}_{A,\mathbf{C}}(\Gamma)$ be the localization of $\mathscr{Z}_{A,\mathbf{C}}^0(\Gamma)$ at the multiplicative set generated by the elements $A^mQ_i^2-A^{-m}Q_i^{-2}$ for~$m\in\mathbb{Z}$ and $1-A^{2m}$ for $m\in\mathbb{Z}\setminus\{0\}$. Then Proposition~3.3 of~\cite{AKS25} gives an injective $\mathbb{C}[A^{\pm1}]$-algebra homomorphism 
\[
\Upsilon:\Sk_A(S)\rightarrow\mathscr{Z}_{A,\mathbf{C}}(\Gamma),
\]
which is a variant of the map constructed in~\cite{DS25} depending on a collection of normalization constants $\kappa_c\in\mathbb{C}(A)$ (see~\cite{AKS25} for a detailed construction). As noted in Section~3.3 of~\cite{AKS25}, this map induces an injective $\mathbb{C}[A^{\pm1}]$-algebra homomorphism $\Upsilon:\Sk_{A,\boldsymbol{\lambda}}(S)\rightarrow\mathscr{Z}_{A,\mathbf{C}}(\Gamma)$ mapping $\lambda_a\mapsto A^{-2}C_a^{-2}$, and the latter induces an injective $\mathbb{C}(A)$-algebra homomorphism $\Upsilon:\mathscr{S}_{A,\boldsymbol{\lambda}}(S)\rightarrow\mathscr{Z}_{A,\mathbf{C}}(\Gamma)$.

In the present paper, we consider the case where the ribbon graph $\Gamma$ is the one illustrated in Figure~\ref{fig:ribbongraph}. In this figure, we label the univalent vertices by integers $a=1,2,\dots,n$ so that the cyclic ordering of these vertices is induced by the orientation of the plane in which the graph is drawn. Then the associated surface~$S$ is homeomorphic to~$S_{1,n}$, and we can identify it with the one in Figure~\ref{subfig:puncturedtorus} in such a way that $\partial D_a$ is identified with the boundary component labeled~$a$ in Figure~\ref{subfig:puncturedtorus}. Then we get an injective $\mathbb{C}(A)$-algebra homomorphism $\Upsilon:\mathscr{S}_{A,\boldsymbol{\lambda}}(S_{1,n})\rightarrow\mathscr{Z}_{A,\mathbf{C}}(\Gamma)$.

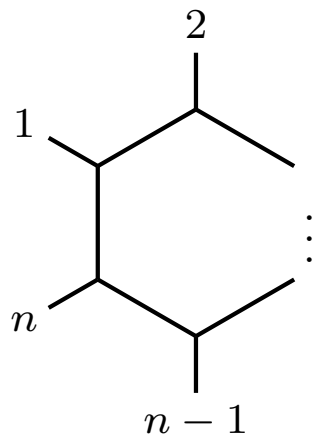
\begin{figure}[ht]
\begin{tikzpicture}[scale=0.75]
\draw[black, thick] (0,1) -- (0,1.5);
\draw[black, thick] (-0.866,0.5) -- (-1.299,0.75);
\draw[black, thick] (-0.866,-0.5) -- (-1.299,-0.75);
\draw[black, thick] (0,-1) -- (0,-1.5);
\draw[black, thick] (0.866,0.5) -- (0,1);
\draw[black, thick] (0,1) -- (-0.866,0.5);
\draw[black, thick] (-0.866,0.5) -- (-0.866,-0.5);
\draw[black, thick] (-0.866,-0.5) -- (0,-1);
\draw[black, thick] (0,-1) -- (0.866,-0.5);
\node at (1,0) {\tiny $\vdots$};
\node at (0,1.75) {\tiny $2$};
\node at (-1.516,0.875) {\tiny $1$};
\node at (-1.516,-0.875) {\tiny $n$};
\node at (0,-1.75) {\tiny $n-1$};
\end{tikzpicture}
\caption{A ribbon graph.\label{fig:ribbongraph}}
\end{figure}

As in Lemma~3.6 of~\cite{AKS25}, there is a $\mathbb{C}$-algebra anti-isomorphism $*:\mathscr{Z}_{A,\mathbf{C}}(\Gamma)\rightarrow\mathscr{X}_{q,\mathbf{t}}$ given by 
\[
A\mapsto q^{\frac{1}{2}}, \quad C_a\mapsto q^{-\frac{1}{2}}t_a^{-\frac{1}{2}}, \quad Q_i\mapsto q^{-\frac{1}{2}}X_i^{\frac{1}{2}}, \quad E_i\mapsto\varpi_i.
\]
There is a $\mathbb{C}(\lambda_1,\dots,\lambda_n)$-algebra anti-automorphism $\dagger:\mathscr{S}_{A,\boldsymbol{\lambda}}(S_{1,n})\rightarrow\mathscr{S}_{A,\boldsymbol{\lambda}}(S_{1,n})$ that fixes the class of each framed link in~$S\times[0,1]$ whose projection to $S$ has no self-intersections and maps $A\mapsto A^{-1}$. Therefore we get an injective $\mathbb{C}$-algebra homomorphism 
\[
*\circ\Upsilon\circ\dagger:\mathscr{S}_{A,\boldsymbol{\lambda}}(S_{1,n})\rightarrow\mathscr{X}_{q,\mathbf{t}}.
\]
Exactly as in Proposition~3.7 of~\cite{AKS25}, we can compute the images of the generators $\gamma_i$ and $\sigma_i$ of the subalgebra $\mathscr{S}_{A,\boldsymbol{\lambda}}(S_{1,n})^{\mathbb{Z}_2}\subset\mathscr{S}_{A,\boldsymbol{\lambda}}(S_{1,n})$, and we obtain the operators appearing in the statement of the proposition. We refer to~\cite{AKS25} for details.
\end{proof}

\subsection{Polynomial representation of the Coulomb branch}
\label{PolynomialRepresentationOfTheCoulombBranch}

In the proof of our main theorem, we will compare the polynomial representation of the skein algebra defined above with an analogous polynomial representation of a quantized Coulomb branch.

\subsubsection{}
\label{sec:Localization}

Suppose we are given a gauge group~$G$, a flavor symmetry group~$F$, and a complex representation~$N$ of~$G\times F$. Let $T\subset G$ be a maximal torus and let $W$ be the Weyl group of~$G$. Then we have an isomorphism 
\[
K^{(G\times F)_{\mathcal{O}}\rtimes\mathbb{C}^*}(\mathcal{R}_{G,N})\cong K^{(T\times T_F)_{\mathcal{O}}\rtimes\mathbb{C}^*}(\mathcal{R}_{G,N})^W.
\]
Note that we get an embedding $\iota:\mathcal{R}_{T,N}\hookrightarrow\mathcal{R}_{G,N}$ by restricting the embedding $\mathcal{T}_{T,N}\cong T_{\mathcal{K}}\times_{T_{\mathcal{O}}}N_{\mathcal{O}}\hookrightarrow G_{\mathcal{K}}\times_{G_{\mathcal{O}}}N_{\mathcal{O}}\cong\mathcal{T}_{G,N}$. The $K$-groups $K^{(T\times F)_{\mathcal{O}}\rtimes\mathbb{C}^*}(\mathcal{R}_{T,N})$ and $K^{(T\times F)_{\mathcal{O}}\rtimes\mathbb{C}^*}(\mathcal{R}_{G,N})$ are both modules over the ring 
\[
K^{T\rtimes\mathbb{C}^*}(\mathrm{pt})\cong\mathbb{C}[X^*(T\times\mathbb{C}^*)]
\]
where $X^*(T\times\mathbb{C}^*)$ denotes the lattice of characters of $T\times\mathbb{C}^*$. Let us write $r_i$ for the elements of the group ring $\mathbb{C}[X^*(T\times\mathbb{C})]$ corresponding to the roots of~$G$ and write $q$ for the element of this ring corresponding to the character $T\times\mathbb{C}^*\rightarrow\mathbb{C}^*$ given by projection. Write $\Sigma\subset\mathbb{C}[X^*(T\times\mathbb{C}^*)]$ for the multiplicative set generated by the expressions $1-q^mr_i$ for $m\in\mathbb{Z}$ and the expressions $1-q^m$ for $m\in\mathbb{Z}\setminus\{0\}$. As in Section~5 of~\cite{BFN18}, the localization theorem in equivariant $K$-theory implies that $\iota$ induces an isomorphism 
\[
\iota_*:K^{(T\times F)_{\mathcal{O}}\rtimes\mathbb{C}^*}(\mathcal{R}_{T,N})_{\Sigma}\stackrel{\sim}{\rightarrow}K^{(T\times F)_{\mathcal{O}}\rtimes\mathbb{C}^*}(\mathcal{R}_{G,N})_{\Sigma}
\]
of modules localized at~$\Sigma$. Finally, let us write $\zeta:\mathcal{R}_{T,0}\rightarrow\mathcal{R}_{T,N}$ for the map given by the zero section of the projection $\mathcal{R}_{T,N}\rightarrow\Gr_T\cong\mathcal{R}_{T,0}$. The localization of the pullback along~$\zeta$ provides an injective $\mathbb{C}$-algebra homomorphism 
\[
\zeta^*:K^{(T\times F)_{\mathcal{O}}\rtimes\mathbb{C}^*}(\mathcal{R}_{T,N})_{\Sigma}\rightarrow K^{(T\times F)_{\mathcal{O}}\rtimes\mathbb{C}^*}(\mathcal{R}_{T,0})_{\Sigma},
\]
and we can consider the composition 
\begin{align*}
K^{(G\times F)_{\mathcal{O}}\rtimes\mathbb{C}^*}(\mathcal{R}_{G,N}) &\hookrightarrow K^{(T\times F)_{\mathcal{O}}\rtimes\mathbb{C}^*}(\mathcal{R}_{G,N}) \\
&\hookrightarrow K^{(T\times F)_{\mathcal{O}}\rtimes\mathbb{C}^*}(\mathcal{R}_{G,N})_{\Sigma} \\
&\stackrel{(\iota_*)^{-1}}{\longrightarrow} K^{(T\times F)_{\mathcal{O}}\rtimes\mathbb{C}^*}(\mathcal{R}_{T,N})_{\Sigma} \\
&\stackrel{\zeta^*}{\rightarrow} K^{(T\times F)_{\mathcal{O}}\rtimes\mathbb{C}^*}(\mathcal{R}_{T,0})_{\Sigma},
\end{align*}
which is again an injective $\mathbb{C}$-algebra homomorphism. Abusing notation, we will write this composition simply as $\zeta^*\circ(\iota_*)^{-1}$.

\subsubsection{}
\label{sec:QuiverGaugeTheory}

We can describe the map $\zeta^*\circ(\iota_*)^{-1}$ more explicitly when the Coulomb~branch arises from a quiver. More precisely, suppose we are given a quiver $Q=(Q_0,Q_1,s,t)$ where $Q_0$ is the set of vertices, $Q_1$ is the set of arrows, and $s:Q_1\rightarrow Q_0$ and $t:Q_1\rightarrow Q_0$ are the maps taking an arrow to its source and target, respectively. We assume $Q$ has no loops, that is, there is no arrow $a\in Q_1$ with $s(a)=t(a)$. Consider the vector space 
\begin{equation}
\label{eqn:directsumN}
N=\bigoplus_{a\in Q_1}\Hom_{\mathbb{C}}(\mathbb{C}^2,\mathbb{C}^2).
\end{equation}
The group $\mathbf{G}=\prod_{i\in Q_0}\mathrm{GL}_2$ acts naturally on this space. We have the subgroup $\mathbf{T}=\prod_{i\in Q_0}\mathbf{T}_i\subset\mathbf{G}$ where $\mathbf{T}_i\subset\mathrm{GL}_2$ is the group of diagonal matrices. There is also an action of $\mathbf{F}=\prod_{a\in Q_1}\mathbb{C}^*$ on~$N$ where the $\mathbb{C}^*$-factor of~$\mathbf{F}$ corresponding to an arrow~$a\in Q_1$ acts by rescaling the subspace $\Hom_{\mathbb{C}}(\mathbb{C}^2,\mathbb{C}^2)$ corresponding to~$a$ in the direct sum~\eqref{eqn:directsumN}.

Now let us consider the equivariant $K$-theory $K^{(\mathbf{T}\times\mathbf{F})_{\mathcal{O}}\rtimes\mathbb{C}^*}(\mathcal{R}_{\mathbf{T},0})$. The variety of triples $\mathcal{R}_{\mathbf{T},0}\cong\Gr_{\mathbf{T}}$ that appears here is naturally identified with the lattice $X_*(\mathbf{T})$ of cocharacters of~$\mathbf{T}$ with the discrete topology. Therefore we have isomorphisms 
\begin{equation}
\label{eqn:AbelianCoulombBranch}
K^{(\mathbf{T}\times\mathbf{F})_{\mathcal{O}}\rtimes\mathbb{C}^*}(\mathcal{R}_{\mathbf{T},0})\cong\bigoplus_{\mu\in X_*(\mathbf{T})}K^{\mathbf{T}\times\mathbf{F}\times\mathbb{C}^*}(\mathrm{pt})\cong\bigoplus_{\mu\in X_*(\mathbf{T})}\mathbb{C}[X^*(\mathbf{T}\times\mathbf{F}\times\mathbb{C}^*)].
\end{equation}
To describe this algebra explicitly, let $\mathbf{z}=(z_a)_{a\in Q_1}$ be a tuple of formal variables indexed by the arrows of~$Q$. Consider the $\mathbb{C}[q^{\pm\frac{1}{2}},z_a^{\pm1}:a\in Q_1]$-algebra $\mathcal{D}_{q,\mathbf{z}}^0$ generated by variables $w_{i,r}^{\pm1}$,~$D_{i,r}^{\pm1}$ for~$i\in Q_0$, and~$r\in\mathbb{Z}_2=\{\pm\}$ subject to the relations 
\[
D_{i,r}w_{j,s}=q^{2\delta_{ij}\delta_{rs}}w_{j,s}D_{i,r}, \quad [D_{i,r},D_{j,s}]=[w_{i,r},w_{j,s}]=0.
\]
This algebra has an $X_*(\mathbf{T})$-grading where the homogeneous component corresponding to a cocharacter $t\mapsto\bigoplus_{i\in Q_0}\diag(t^{k_{i,+}},t^{k_{i,-}})$ consists of all elements that can be written as $\prod_{i\in Q_0}D_{i,+}^{k_{i,+}}D_{i,-}^{k_{i,-}}$ times a Laurent~polynomial in the variables~$q$,~$z_a$, and~$w_{i,r}$. As in Section~8 of~\cite{FT19a}, one has an isomorphism 
\[
\mathcal{D}_{q,\mathbf{z}}^0\cong K^{(\mathbf{T}\times\mathbf{F})_{\mathcal{O}}\rtimes\mathbb{C}^*}(\mathcal{R}_{\mathbf{T},0})
\]
of $X_*(\mathbf{T})$-graded algebras. It maps the variable $w_{j,r}$ to the character $\bigoplus_{i\in Q_0}\diag(t_{i,+},t_{i,-})\mapsto t_{j,r}$ of~$\mathbf{T}$, maps the variable~$z_a$ to the character given by projection to the $a$th factor of~$\mathbf{F}$, and maps the variable~$q$ to the character $t\mapsto t$ of~$\mathbb{C}^*$. It maps $\prod_{i\in Q_0}D_{i,+}^{k_{i,+}}D_{i,-}^{k_{i,-}}$ to the element~1 in the direct summand in~\eqref{eqn:AbelianCoulombBranch} corresponding to the cocharacter $t\mapsto\bigoplus_{i\in Q_0}\diag(t^{k_{i,+}},t^{k_{i,-}})$.

We can apply the construction of~\ref{sec:Localization} to the gauge group~$\mathbf{G}$, flavor symmetry group~$\mathbf{F}$, and representation~$N$. In this way, we obtain an injective $\mathbb{C}$-algebra homomorphism 
\[
K^{(\mathbf{G}\times\mathbf{F})_{\mathcal{O}}\rtimes\mathbb{C}^*}(\mathcal{R}_{\mathbf{G},N})\rightarrow\mathcal{D}_{q,\mathbf{z}}
\]
where $\mathcal{D}_{q,\mathbf{z}}$ is the localization of~$\mathcal{D}_{q,\mathbf{z}}^0$ at the multiplicative set generated by the elements $1-q^mw_{i,+}w_{i,-}^{-1}$ for~$m\in\mathbb{Z}$ and $1-q^m$ for $m\in\mathbb{Z}\setminus\{0\}$.

\begin{definition}[\cite{BFN19a}]
\label{def:monopole}
For each vertex $i\in Q_0$ and each single-variable Laurent polynomial~$f$, define elements $E_{i,1}[f]$,~$F_{i,1}[f]\in\mathcal{D}_{q,\mathbf{z}}$, called \emph{dressed minuscule monopole operators}, by the formulas 
\begin{align*}
E_{i,1}[f] = f(w_{i,+})&\frac{\prod_{a:i\rightarrow j}(1-qz_aw_{i,+}w_{j,+}^{-1})(1-qz_aw_{i,+}w_{j,-}^{-1})}{1-w_{i,-}w_{i,+}^{-1}}D_{i,+} \\
&+ f(w_{i,-})\frac{\prod_{a:i\rightarrow j}(1-qz_aw_{i,-}w_{j,+}^{-1})(1-qz_aw_{i,-}w_{j,-}^{-1})}{1-w_{i,+}w_{i,-}^{-1}}D_{i,-}
\end{align*}
and 
\begin{align*}
F_{i,1}[f] = f(q^{-2}w_{i,+})&\frac{\prod_{a:j\rightarrow i}(1-qz_aw_{j,+}w_{i,+}^{-1})(1-qz_aw_{j,-}w_{i,+}^{-1})}{1-w_{i,+}w_{i,-}^{-1}}D_{i,+}^{-1} \\
&+ f(q^{-2}w_{i,-})\frac{\prod_{a:j\rightarrow i}(1-qz_aw_{j,+}w_{i,-}^{-1})(1-qz_aw_{j,-}w_{i,-}^{-1})}{1-w_{i,-}w_{i,+}^{-1}}D_{i,-}^{-1}.
\end{align*}
The polynomial~$f$ is called the \emph{dressing} for $E_{i,1}[f]$ and $F_{i,1}[f]$.
\end{definition}

To explain the geometric origin of these monopole operators, we let $\varpi_{i,1}$ be the cocharacter of the gauge group $\mathbf{G}$ determined by the cocharacter $t\mapsto\left(\begin{smallmatrix}t & 0 \\ 0 & 1\end{smallmatrix}\right)$ of the $i$th $\mathrm{GL}_2$ factor. Then $\Gr_{\mathbf{G}}^{\varpi_{i,1}}$ is a projective variety isomorphic to the variety $\mathbb{P}^1$ of one-dimensional quotients of~$\mathbb{C}^2$. We write $\mathcal{E}_i$ for the pullback of the tautological line bundle along the projection $\mathcal{R}_{\varpi_{i,1}}^{\mathrm{cl}}\rightarrow\Gr_{\mathbf{G}}^{\varpi_{i,1}}$. It can be viewed as a coherent sheaf on~$\mathcal{R}_{\mathbf{G},N}^{\mathrm{cl}}$ supported on~$\mathcal{R}_{\varpi_{i,1}}^{\mathrm{cl}}$. More generally, if $m\in\mathbb{Z}$ and $f(x)=x^m$, then we get a coherent sheaf $\mathcal{E}_i^m$ on~$\mathcal{R}_{\mathbf{G},N}^{\mathrm{cl}}$, and the operator $E_{i,1}[f]$ in Definition~\ref{def:monopole} is precisely the image of $\mathcal{E}_i^m\otimes\mathcal{O}_{\mathcal{R}_{\varpi_{i,1}}^{\mathrm{cl}}}$ under the map $\zeta^*\circ(\iota_*)^{-1}$. Similarly, if $\varpi_{i,1}^*$ is the cocharacter of $\mathbf{G}$ determined by the cocharacter $t\mapsto\left(\begin{smallmatrix}1 & 0 \\ 0 & t^{-1}\end{smallmatrix}\right)$ of the $i$th $\mathrm{GL}_2$ factor, then $\Gr_{\mathbf{G}}^{\varpi_{i,1}^*}$ is isomorphic to the variety $\mathbb{P}^1$ of one-dimensional subspaces of~$\mathbb{C}^2$. If we write $\mathcal{F}_i$ for the pullback of the tautological line~bundle along the projection $\mathcal{R}_{\varpi_{i,1}^*}^{\mathrm{cl}}\rightarrow\Gr_{\mathbf{G}}^{\varpi_{i,1}^*}$, then the operator $F_{i,1}[f]$ in Definition~\ref{def:monopole} is precisely the image of $\mathcal{F}_i^m\otimes\mathcal{O}_{\mathcal{R}_{\varpi_{i,1}^*}^{\mathrm{cl}}}$ under the map $\zeta^*\circ(\iota_*)^{-1}$.

\subsubsection{}
\label{sec:ComputeCoulombRep}

Finally, let us return to the groups $G$ and~$F$ and the representation~$N$ defined in Section~\ref{sec:GeneratorsForGenusOneSkeinAlgebras}. Let us write $T=\prod_{i\in\mathbb{Z}_n}T_i\subset G$ where $T_i\subset G_i=\mathrm{SL}_2$ is the group of diagonal matrices. Then there are isomorphisms 
\begin{equation}
\label{eqn:AbelianCoulombBranchSL2}
K^{(T\times F)_{\mathcal{O}}\rtimes\mathbb{C}^*}(\mathcal{R}_{T,0})\cong\bigoplus_{\mu\in X_*(T)}K^{T\times F\times\mathbb{C}^*}(\mathrm{pt})\cong\bigoplus_{\mu\in X_*(T)}\mathbb{C}[X^*(T\times F\times\mathbb{C}^*)].
\end{equation}
To describe this algebra explicitly, let $\mathbf{t}=(t_a)_{a\in\mathbb{Z}_n}$ be a tuple of formal variables and write~$\mathcal{X}_{q,\mathbf{t}}^0$ for the $\mathbb{C}[q^{\pm\frac{1}{2}},t_a^{\pm1}:a\in\mathbb{Z}_n]$-algebra generated by variables $X_i$, $\tau_i$ and their inverses for~$i\in\mathbb{Z}_n$ subject to the commutation relations 
\[
\tau_iX_j=q^{2\delta_{ij}}X_j\tau_i, \quad [X_i,X_j]=[\tau_i,\tau_j]=0.
\]
This algebra has an $X_*(T)$-grading where the homogeneous component corresponding to a cocharacter $t\mapsto\bigoplus_{i\in\mathbb{Z}_n}\diag(t^{k_i},t^{-k_i})$ consists of all elements that can be written as $\prod_i\tau_i^{k_i}$ times a Laurent~polynomial in the variables~$q$,~$t_a$, and~$X_i$. There is an isomorphism 
\[
\mathcal{X}_{q,\mathbf{t}}^0\cong K^{(T\times F)_{\mathcal{O}}\rtimes\mathbb{C}^*}(\mathcal{R}_{T,0})
\]
of $X_*(T)$-graded algebras. It maps the variable $X_j$ to the character $\bigoplus_{i\in\mathbb{Z}_n}\diag(t_i,t_i^{-1})\mapsto t_j$ of~$T$, maps the variable $t_a$ to the character given by projection onto the $a$th factor of~$F$, and maps the variable~$q$ to the character $t\mapsto t$ of~$\mathbb{C}^*$. It maps $q^{-2}X_i^2\prod_i\tau_i^{k_i}$ to the element~1 in the direct summand in~\eqref{eqn:AbelianCoulombBranchSL2} corresponding to the cocharacter $t\mapsto\bigoplus_{i\in\mathbb{Z}_n}\diag(t^{k_i},t^{-k_i})$.

By the construction of Section~\ref{sec:Localization}, we have an injective $\mathbb{C}$-algebra homomorphism 
\[
K^{(G\times F)_{\mathcal{O}}\rtimes\mathbb{C}^*}(\mathcal{R}_{G,N})\rightarrow\mathcal{X}_{q,\mathbf{t}}
\]
where $\mathcal{X}_{q,\mathbf{t}}$ is the localization of $\mathcal{X}_{q,\mathbf{t}}^0$ at the multiplicative set generated by $q^{m/2}X_i-q^{-m/2}X_i^{-1}$ for $m\in\mathbb{Z}$ and $1-q^m$ for $m\in\mathbb{Z}\setminus\{0\}$.

\begin{proposition}
\label{prop:CoulombRep}
Let $\alpha_i$ be the cocharacter of~$G$ determined by the cocharacter $t\mapsto\left(\begin{smallmatrix}t & 0 \\ 0 & t^{-1}\end{smallmatrix}\right)$ of the $i$th $\mathrm{SL}_2$-factor. Then the above homomorphism maps 
\[
[\iota_*\mathcal{O}_{\mathcal{R}_{\alpha_i}^{\mathrm{cl}}}] \mapsto T_i(X_i)(\tau_i-1)+T_i(X_i^{-1})(\tau_i^{-1}-1)+C_i
\]
where $T_i(x)$ is defined as in Proposition~\ref{prop:skeinrep} and $C_i$ is a polynomial in the variables $q^{\pm1}$, $t_a^{\pm1}$, $X_j^{\pm1}$, symmetric under $X_j\mapsto X_j^{-1}$ for every~$j$.
\end{proposition}

\begin{proof}
Consider a quiver~$Q$ with vertex set $Q_0=\mathbb{Z}_n$ and arrow set $Q_1$ containing exactly one arrow connecting the vertices $j$ and~$j+1$ for each~$j\in\mathbb{Z}_n$ and no other arrows. The orientations of the arrows may be chosen arbitrarily as long as the vertex $i$ is a sink. We illustrate the form of this quiver in Figure~\ref{fig:quiver}. Let $\mathbf{G}=\prod_{i\in\mathbb{Z}_n}\mathrm{GL}_2$, $\mathbf{F}=\prod_{a\in\mathbb{Z}_n}\mathbb{C}^*$, and $N$ be the groups and representation from Section~\ref{sec:QuiverGaugeTheory}. Our strategy is to relate the Coulomb branch $K^{(G\times F)_{\mathcal{O}}\rtimes\mathbb{C}^*}(\mathcal{R}_{G,N})$ to the Coulomb branch $K^{(\mathbf{G}\times\mathbf{F})_{\mathcal{O}}\rtimes\mathbb{C}^*}(\mathcal{R}_{\mathbf{G},N})$, which we can understand using the monopole operators.

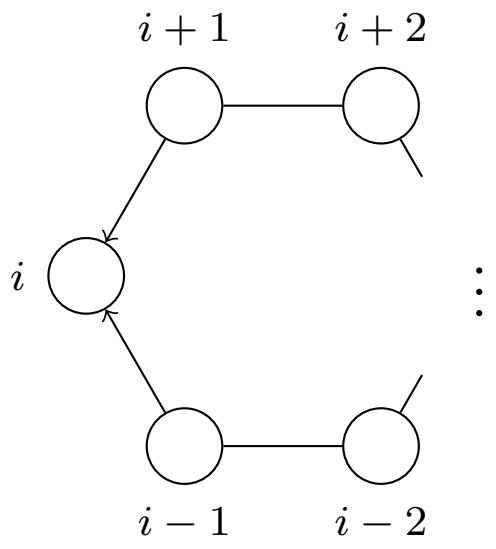
\begin{figure}[ht]
\begin{center}
\begin{tikzpicture}[scale=0.65]
\node[label=above:{\tiny $i+2$}] at (1,1.732) [circle, minimum size=0.5cm, draw] (1) {};
\node[label=above:{\tiny $i+1$}] at (-1,1.732) [circle, minimum size=0.5cm, draw] (2) {};
\node[label=left:{\tiny $i$}] at (-2,0) [circle, minimum size=0.5cm, draw] (3) {};
\node[label=below:{\tiny $i-1$}] at (-1,-1.732) [circle, minimum size=0.5cm, draw] (4) {};
\node[label=below:{\tiny $i-2$}] at (1,-1.732) [circle, minimum size=0.5cm, draw] (5) {};
\node at (2,0) [circle, minimum size=1.5cm] (6) {$\vdots$};
\draw (6)--(1);
\draw (1)--(2);
\draw[->] (2)--(3);
\draw (6)--(5);
\draw (5)--(4);
\draw[->] (4)--(3);
\end{tikzpicture}
\end{center}
\caption{Form of the quiver~$Q$.\label{fig:quiver}}
\end{figure}

We have seen that the construction of Section~\ref{sec:Localization} provides injective $\mathbb{C}$-algebra homomorphisms $K^{(\mathbf{G}\times\mathbf{F})_{\mathcal{O}}\rtimes\mathbb{C}^*}(\mathcal{R}_{\mathbf{G},N})\rightarrow\mathcal{D}_{q,\mathbf{z}}$ and $K^{(G\times F)_{\mathcal{O}}\rtimes\mathbb{C}^*}(\mathcal{R}_{G,N})\rightarrow\mathcal{X}_{q,\mathbf{t}}$. The same construction also provides an injective $\mathbb{C}$-algebra homomorphism $K^{(G\times F)_{\mathcal{O}}\rtimes\mathbb{C}^*}(\mathcal{R}_{\mathbf{G},N})\rightarrow\mathcal{D}_{q,\mathbf{z}}/(w_{i,1}w_{i,2}-1)$. These homomorphisms are the horizontal arrows in a commutative diagram: 
\[
\xymatrix{
K^{(\mathbf{G}\times\mathbf{F})_{\mathcal{O}}\rtimes\mathbb{C}^*}(\mathcal{R}_{\mathbf{G},N}) \ar[r] \ar[d]_-{p_1} & \mathcal{D}_{q,\mathbf{z}} \ar[d]^-{p_2} \\
K^{(G\times F)_{\mathcal{O}}\rtimes\mathbb{C}^*}(\mathcal{R}_{\mathbf{G},N}) \ar[r] & \mathcal{D}_{q,\mathbf{z}}/(w_{i,1}w_{i,2}-1) \\
K^{(G\times F)_{\mathcal{O}}\rtimes\mathbb{C}^*}(\mathcal{R}_{G,N}) \ar[r] \ar[u]^-{h_1} & \mathcal{X}_{q,\mathbf{t}}. \ar[u]_-{h_2}
}
\]
The map $p_1$ in this diagram is obtained by viewing a $(\mathbf{G}\times\mathbf{F})_{\mathcal{O}}\rtimes\mathbb{C}^*$-equivariant sheaf as a $(G\times F)_{\mathcal{O}}\rtimes\mathbb{C}^*$-equivariant sheaf, and $p_2$ is the quotient map. The map $h_1$ is induced by the inclusion $\mathcal{R}_{G,N}\hookrightarrow\mathcal{R}_{\mathbf{G},N}$, and $h_2$ is induced by the inclusion $\mathcal{R}_{T,0}\hookrightarrow\mathcal{R}_{\mathbf{T},0}$. In terms of generators, $h_2$ maps 
\[
q\mapsto q, \quad t_a\mapsto z_a, \quad X_i\mapsto w_{i,+}, \quad \tau_i\mapsto q^2w_{i,+}^2D_{i,+}D_{i,-}^{-1}.
\]
From the description of $h_1$ and $p_1$, we have $h_1([\iota_*\mathcal{O}_{\mathcal{R}_{\alpha_i}^{\mathrm{cl}}}])=p_1([\iota_*\mathcal{O}_{\mathcal{R}_{\varpi_{i,1}+\varpi_{i,1}}^{\mathrm{cl}}}])$. On the other hand, the proof of Lemma~6.1 in~\cite{AKS25} shows that $[\iota_*\mathcal{O}_{\mathcal{R}_{\varpi_{i,1}+\varpi_{i,1}^*}^{\mathrm{cl}}}]=[\iota_*\mathcal{O}_{\mathcal{R}_{\varpi_{i,1}}^{\mathrm{cl}}}]*[\iota_*\mathcal{O}_{\mathcal{R}_{\varpi_{i,1}^*}^{\mathrm{cl}}}]+c_i$ for some $c_i\in\mathbb{C}[\mathbf{T}\times\mathbf{F}\times\mathbb{C}^*]$ invariant under the Weyl~group action. By the discussion at the end of Section~\ref{sec:QuiverGaugeTheory}, we know that the top horizontal map sends this to $E_{i,1}[1]F_{i,1}[1]+C_i$ for some polynomial $C_i$ invariant under $w_{j,r}\mapsto w_{j,r}^{-1}$ for every~$j$. The conclusion now follows from the commutativity of the diagram and a straightforward calculation using our descriptions of the maps~$p_2$ and~$h_2$.
\end{proof}

\subsection{Relating the localized algebras}

Let $G$, $F$, and~$N$ be the groups and representation defined in Section~\ref{sec:GeneratorsForGenusOneSkeinAlgebras}, and let $\mathcal{A}(G,F,N)=K^{(G\times F)_{\mathcal{O}}\rtimes\mathbb{C}^*}(\mathcal{R}_{G,N})$ be the associated quantized Coulomb~branch. The latter is an algebra over $K^{F\times\mathbb{C}^*}(\mathrm{pt})\cong\mathbb{C}[q^{\pm1},t_a^{\pm1}:a\in\mathbb{Z}_n]$, and we write 
\[
\mathscr{A}(G,F,N)\cong\mathcal{A}(G,F,N)\otimes_{\mathbb{C}[q^{\pm1},t_a^{\pm1}]}\mathbb{C}(q,t_a:a\in\mathbb{Z}_n)
\]
for the algebra obtained by extending scalars to rational functions in~$q$ and~$t_a$~($a\in\mathbb{Z}_n$).

\begin{proposition}
\label{prop:localizediso}
There is a $\mathbb{C}$-algebra isomorphism 
\[
\mathscr{S}_{A,\lambda}(S_{1,n})^{\mathbb{Z}_2}\cong\mathscr{A}(G,F,N).
\]
\end{proposition}

\begin{proof}
The polynomial representation of the skein algebra provides an injective $\mathbb{C}$-algebra homomorphism 
\[
\Phi:\mathscr{S}_{A,\lambda}(S_{1,n})^{\mathbb{Z}_2}\hookrightarrow\mathscr{X}_{q,\mathbf{t}}
\]
where $\mathscr{X}_{q,\mathbf{t}}$ is the algebra defined in Section~\ref{sec:PolynomialRepresentationOfTheSkeinAlgebra}. On the other hand, the polynomial representation of the Coulomb branch is an injective $\mathbb{C}$-algebra homomorphism $\mathcal{A}(G,F,N)\rightarrow\mathcal{X}_{q,\mathbf{t}}$ where $\mathcal{X}_{q,\mathbf{t}}$ is the algebra defined in Section~\ref{sec:ComputeCoulombRep}. By definition, $\mathcal{X}_{q,\mathbf{t}}$ is a subalgebra of~$\mathscr{X}_{q,\mathbf{t}}$, and so we can view the latter homomorphism as a map $\mathcal{A}(G,F,N)\rightarrow\mathscr{X}_{q,\mathbf{t}}$, which induces an injective $\mathbb{C}$-algebra homomorphism 
\[
\Psi:\mathscr{A}(G,F,N)\hookrightarrow\mathscr{X}_{q,\mathbf{t}}.
\]
By Proposition~\ref{prop:generateskeinsubalg}, we know that $\mathscr{S}_{A,\lambda}(S_{1,n})^{\mathbb{Z}_2}$ is generated as a $\mathbb{C}(A,\lambda_1,\dots,\lambda_n)$-algebra by the elements $\gamma_i$ and~$\sigma_i$ illustrated in Figure~\ref{fig:generators}. Since $\mathscr{A}(G,F,N)$ contains $K^G(\mathrm{pt})\cong\mathbb{C}[X_1^{\pm1},\dots,X_n^{\pm1}]^W$, the element $\Phi(\sigma_i)=-X_i-X_i^{-1}\in\mathscr{X}_{q,\mathbf{t}}$ is contained in the image of~$\Psi$ for any $i\in\mathbb{Z}_n$. It follows from Proposition~\ref{prop:CoulombRep} that $\Phi(\gamma_i)$ is also contained in the image of~$\Psi$. Thus $\Psi^{-1}\circ\Phi$ gives an embedding $\mathscr{S}_{A,\lambda}(S_{1,n})^{\mathbb{Z}_2}\hookrightarrow\mathscr{A}(G,F,N)$, which is surjective by Proposition~\ref{prop:generateCoulombbranch}.
\end{proof}

\subsection{Integral forms}

In the following, we will abbreviate $\mathscr{S}=\mathscr{S}_{A,\boldsymbol{\lambda}}(S_{1,n})$ and $\mathscr{A}=\mathscr{A}(G,F,N)$, and we will write $\mathcal{S}=\Sk_{A,\boldsymbol{\lambda}}(S_{1,n})$ and $\mathcal{A}=K^{(G\times F)_{\mathcal{O}}\rtimes\mathbb{C}^*}(\mathcal{R}_{G,N})$ for the integral forms of these algebras. We will write $\mathscr{I}:\mathscr{S}^{\mathbb{Z}_2}\rightarrow\mathscr{A}$ for the isomorphism from Proposition~\ref{prop:localizediso}. In Section~\ref{sec:ASubalgebraOfTheGenusOneSkeinAlgebra}, we defined the notion of the degree of a framed link. The degree map endows $\mathscr{S}^{\mathbb{Z}_2}$ and $\mathcal{S}^{\mathbb{Z}_2}$ with filtrations such that $\gr^\bullet\mathscr{S}^{\mathbb{Z}_2}=\gr^\bullet\mathcal{S}^{\mathbb{Z}_2}\otimes\mathbb{C}(A,\lambda_1,\dots,\lambda_n)$. We also defined filtrations of~$\mathscr{A}$ and~$\mathcal{A}$ such that $\gr^\bullet\mathscr{A}=\gr^\bullet\mathcal{A}\otimes\mathbb{C}(q^{\frac{1}{2}},t_1,\dots,t_n)$. The submodules in the filtrations of~$\mathscr{S}^{\mathbb{Z}_2}$ and~$\mathcal{S}^{\mathbb{Z}_2}$ are indexed by $2\mathbb{Z}_{\geq0}^n$, which is identified with the set $\Lambda^+$ of dominant coweights of~$G$ by mapping $2\mathbf{e}_i\mapsto\alpha_i$ where $\mathbf{e}_i$ denotes the $i$th standard basis vector. If $\lambda\in\Lambda^+$ is a dominant coweight and $\mathbb{U}$ is any of the algebras $\mathscr{S}^{\mathbb{Z}_2}$, $\mathcal{S}^{\mathbb{Z}_2}$, $\mathscr{A}$, or~$\mathcal{A}$, then we will write $\mathcal{F}^\lambda\mathbb{U}$ for the submodule in the filtration of~$\mathbb{U}$ corresponding to~$\lambda$ and write $\mathcal{F}^{<\lambda}\mathbb{U}$ for the submodule spanned by $\mathcal{F}^\mu\mathbb{U}$ for~$\mu<\lambda$.

To complete the proof of Theorem~\ref{thm:intromain}, we must show that $\mathscr{I}$ restricts to an isomorphism $\mathcal{S}^{\mathbb{Z}_2}\stackrel{\sim}{\rightarrow}\mathcal{A}$ of integral forms. The structure of the argument is similar to the one in Section~7.4 of~\cite{AKS25}, and we will refer to that paper for many of the details.

\begin{lemma}
$\mathscr{I}:\mathscr{S}^{\mathbb{Z}_2}\stackrel{\sim}{\rightarrow}\mathscr{A}$ induces an isomorphism of $\Lambda^+$-graded algebras $\bar{\mathscr{I}}:\gr^\bullet\mathscr{S}^{\mathbb{Z}_2}\stackrel{\sim}{\rightarrow}\gr^\bullet\mathscr{A}$.
\end{lemma}

\begin{proof}
By Proposition~\ref{prop:generateskeinsubalg}, we know that $\mathscr{S}^{\mathbb{Z}_2}$~has a $\mathbb{C}(A,\lambda_1,\dots,\lambda_n)$-module basis consisting of all monomials in the generators~$\gamma_i$,~$\sigma_i$. The submodule $\mathcal{F}^\lambda\mathscr{S}^{\mathbb{Z}_2}$ has a basis consisting of those monomials where the exponent of~$\sigma_i$ is~$\leq\lambda_i$ for each~$i$. If $M$ is such a monomial, then it follows from the definition of~$\mathscr{I}$ that $\mathscr{I}(M)\in\mathcal{F}^\lambda\mathscr{A}$. This proves $\mathscr{I}(\mathcal{F}^\lambda\mathscr{S}^{\mathbb{Z}_2})\subset\mathcal{F}^\lambda\mathscr{A}$. One similarly has $\mathscr{I}^{-1}(\mathscr{A})\subset\mathcal{F}^\lambda\mathscr{S}^{\mathbb{Z}_2}$, and hence $\mathscr{I}$ restricts to an isomorphism $\mathcal{F}^\lambda\mathscr{S}^{\mathbb{Z}_2}\stackrel{\sim}{\rightarrow}\mathcal{F}^\lambda\mathscr{A}$ for every $\lambda\in\Lambda^+$.
\end{proof}

\begin{lemma}
\label{lem:AKS7.6}
If $\mathscr{I}$ restricts to an algebra homomorphism $\mathcal{S}^{\mathbb{Z}_2}\rightarrow\mathcal{A}$ and $\bar{\mathscr{I}}$ restricts to a surjective algebra homomorphism $\gr^\bullet\mathcal{S}^{\mathbb{Z}_2}\rightarrow\gr^\bullet\mathcal{A}$, then $\mathscr{I}$ restricts to an isomorphism $\mathcal{S}^{\mathbb{Z}_2}\stackrel{\sim}{\rightarrow}\mathcal{A}$.
\end{lemma}

\begin{proof}
Suppose $\mathscr{I}$ restricts to an algebra homomorphism $\mathcal{S}^{\mathbb{Z}_2}\rightarrow\mathcal{A}$ and $\bar{\mathscr{I}}$ restricts to a surjective algebra homomorphism $\gr^\bullet\mathcal{S}^{\mathbb{Z}_2}\rightarrow\gr^\bullet\mathcal{A}$. Note that $\mathscr{I}$ restricts to a surjective map $\mathcal{F}^0\mathcal{S}^{\mathbb{Z}_2}\rightarrow\mathcal{F}^0\mathcal{A}$ because $\mathcal{F}^0\mathcal{S}$ is generated over $\mathbb{C}[A^{\pm1},\lambda_1^{\pm1}\dots,\lambda_n^{\pm1}]$ by the curves~$\gamma_i$ while $\mathcal{F}^0\mathcal{A}=\gr^0\mathcal{A}$ is generated over $\mathbb{C}[q^{\pm1},t_1^{\pm1},\dots,t_n^{\pm1}]$ by the elements $X_i+X_i^{-1}$. If we replace $\mathcal{S}$ by $\mathcal{S}^{\mathbb{Z}_2}$ in the proof of Lemma~7.6 in~\cite{AKS25}, then the inductive argument given there shows that $\mathscr{I}$ restricts to a surjection $\mathcal{F}^\lambda\mathcal{S}^{\mathbb{Z}_2}\rightarrow\mathcal{F}^\lambda\mathcal{A}$ for all $\lambda\in\Lambda^+$ and an isomorphism $\mathcal{S}^{\mathbb{Z}_2}\stackrel{\sim}{\rightarrow}\mathcal{A}$.
\end{proof}

\begin{lemma}
\label{lem:AKS7.10}
$\mathscr{I}$ restricts to an algebra homomorphism $\mathcal{S}^{\mathbb{Z}_2}\rightarrow\mathcal{A}$.
\end{lemma}

\begin{proof}
Recall the embeddings $\Phi:\mathscr{S}^{\mathbb{Z}_2}\hookrightarrow\mathscr{X}_{q,\mathbf{t}}$ and $\Psi:\mathscr{A}\hookrightarrow\mathscr{X}_{q,\mathbf{t}}$. We have defined a subalgebra $\mathcal{X}=\mathcal{X}_{q,\mathbf{t}}$ of $\mathscr{X}_{q,\mathbf{t}}$ such that the inclusion $\mathcal{X}\hookrightarrow\mathscr{X}_{q,\mathbf{t}}$ maps $\tau_i$ to $\varpi_i^{2}$ for $i=1,\dots,n$. If $\alpha\in\mathcal{S}$ is a simple multicurve that is invariant under the $\mathbb{Z}_2$-action, then the geometric intersection number of $\alpha$ and $\gamma_i$ is even for $i=1,\dots,n$. It then follows from the definition of the quantum trace map in~\cite{AKS25} that $\Phi(\alpha)\in\mathcal{X}$. Since the $\mathbb{Z}_2$-invariant simple multicurves form a $\mathbb{C}[A^{\pm1},\lambda_1^{\pm1},\dots,\lambda_n^{\pm1}]$-basis for $\mathcal{S}^{\mathbb{Z}_2}$, this implies that $\Phi(\mathcal{S}^{\mathbb{Z}_2})\subset\mathcal{X}$. Arguing as in the proof of Lemma~7.10 in~\cite{AKS25}, one sees that $\Psi(\mathscr{A})\cap\mathcal{X}\subset\Psi(\mathcal{A})$. Hence $\Phi(\mathcal{S}^{\mathbb{Z}_2})\subset\Psi(\mathcal{A})$, and we have $\mathscr{I}(\mathcal{S}^{\mathbb{Z}_2})\subset\mathcal{A}$ as desired.
\end{proof}

If $\mathbb{U}$ is either of the algebras $\mathcal{S}^{\mathbb{Z}_2}$ or~$\mathcal{A}$, then $\mathbb{U}$ is spanned by elements $x\in\mathbb{U}$ with the property that $x\in\mathcal{F}^\lambda\mathbb{U}\setminus\mathcal{F}^{<\lambda}\mathbb{U}$ for some unique $\lambda\in\Lambda^+$. Given such an element $x\in\mathbb{U}$, we will write $\bar{x}$ for the image of~$x$ in~$\gr^\bullet\mathbb{U}$. If $\eta\in\mathcal{S}^{\mathbb{Z}_2}$ is a simple multicurve then we will write $\tw_{\gamma_k}^{\pm}(\eta)=\eta_{\pm}$ where $\eta_{\pm}$ are simple multicurves defined by equation~\eqref{eqn:twistmaps}.

\begin{lemma}[\cite{AKS25}, Lemma~7.7]
\label{lem:AKS7.7}
Let $\eta$ be a simple multicurve on~$S$ such that $\bar{\mathscr{I}}(\bar{\eta})=fr_\lambda$ for some $\lambda=\sum_i\lambda_i\alpha_i\in\Lambda^+$ and some $f\in\mathbb{C}[T\times T_F\times\mathbb{C}^*]^{W_\lambda}$. Then 
\[
\bar{\mathscr{I}}\left(\overline{\tw_{\gamma_k}^\pm(\eta)}\right)=-q^{\pm\lambda_k}X_k^{\pm1}\bar{\mathscr{I}}(\bar{\eta}).
\]
\end{lemma}

\begin{figure}[ht]
\begin{center}
\begin{tikzpicture}
\begin{scope}
\clip (-3.2,-1) rectangle (2.2,1.5);
\draw[fill=gray,opacity=0.2] (-3,1) rectangle (2,-1);
\draw[gray] (-3,1) rectangle (2,-1);
\draw[gray,fill=white] (-2,0) circle (0.25);
\draw[gray,fill=white] (-1,0) circle (0.25);
\draw[gray,fill=white] (1,0) circle (0.25);
\draw[black, thick] (-2,0.75) -- (1,0.75); 
\draw[black, thick] (-2,-0.75) -- (1,-0.75); 
\end{scope}
\draw[gray,decorate,decoration={markings,mark=at position 0.525 with {\arrow{stealth}}}] (-3,1) -- (-0.35,1);
\draw[gray,decorate,decoration={markings,mark=at position 0.525 with {\arrow{stealth}}}] (-3,-1) -- (-0.35,-1);
\draw[black, thick] plot[domain=90:270] ({-2+0.75*cos(\x)}, {0.75*sin(\x)}); 
\draw[black, thick] plot[domain=-90:90] ({1+0.75*cos(\x)}, {0.75*sin(\x)}); 
\fill[white] (-2.85,-1.05) rectangle (-3.35,1.1);
\fill[white] (-0.35,-1.05) rectangle (0.35,1.1);
\fill[white] (1.85,-1.05) rectangle (2.35,1.1);
\node at (-3.25,0) {\tiny $\dots$};
\node at (0,0) {\tiny $\dots$};
\node at (2.25,0) {\tiny $\dots$};
\node at (-2,0.5) {\tiny $i$};
\node at (-1,0.5) {\tiny $i+1$};
\node at (1,0.5) {\tiny $j+1$};
\draw[white, ultra thick] (-3.05,0.26) -- (-3.05,-0.26);
\draw[white, ultra thick] (2.05,0.26) -- (2.05,-0.26);
\node[left] at (-3.5,0) {\tiny $\sigma_{i,j+1}$:};
\end{tikzpicture}
\end{center}
\caption{Curve in Lemma~\ref{lem:AKS7.9}.\label{fig:longloop}}
\end{figure}
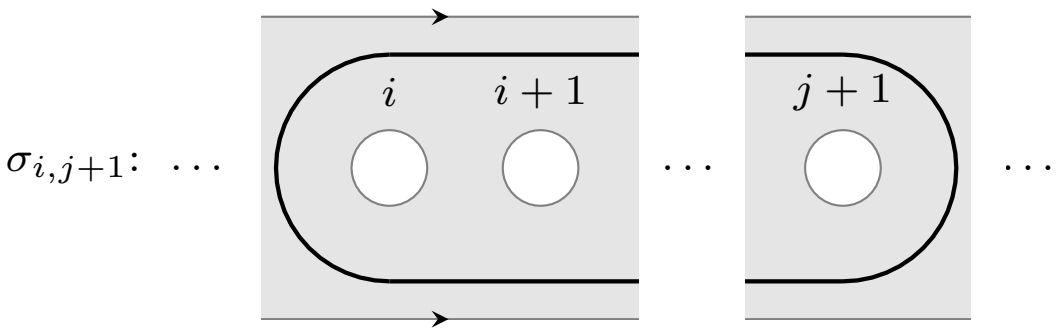

\begin{lemma}[\cite{AKS25}, Lemma~7.9]
\label{lem:AKS7.9}
Let $\sigma_{i,j+1}$ be the curve on~$S_{1,n}$ illustrated in Figure~\ref{fig:longloop}. Then 
\[
\bar{\mathscr{I}}(\bar{\sigma}_{i,j+1})=-q^{i-j-1}t_i^{-1}t_{i+1}^{-3}\dots t_j^{-3}t_{j+1}^{-1}X_i^{-2}\dots X_j^{-2}r_{\alpha_{i,j}}.
\]
\end{lemma}

The next result has no analog in our paper~\cite{AKS25} on genus zero surfaces.

\begin{lemma}
\label{lem:sigmaassociatedgraded}
Let $\sigma$ be the curve on~$S_{1,n}$ illustrated in Figure~\ref{fig:doubleloop}. Then  
\[
\bar{\mathscr{I}}(\bar{\sigma})=q^{-n}\prod_lt_l^{-3}X_l^{-2}r_\delta.
\]
\end{lemma}

\begin{proof}
From Lemma~\ref{lem:AKS7.9}, we know that 
\[
\bar{\mathscr{I}}(\bar{\sigma}_i)=-q^{-1}t_i^{-1}t_{i+1}^{-1}X_i^{-2}r_{\alpha_i}
\]
and 
\[
\bar{\mathscr{I}}(\bar{\rho}_i)=-q^{-n+1}t_{i+1}^{-1}t_{i+2}^{-3}\dots t_{i-1}^{-3}t_i^{-1}X_{i+1}^{-2}\dots X_{i+n-1}^{-2}r_{\delta-\alpha_i}.
\]
Then it follows from~\eqref{eqn:productcalculationCoulomb} that 
\[
\bar{\mathscr{I}}(\bar{\sigma}_i)\bar{\mathscr{I}}(\bar{\rho}_i) = q^{-n}t_i^{-2}t_{i+1}^{-2}\prod_{l\neq i}t_l^{-3}X_l^{-2}r_{\alpha_i}r_{\delta-\alpha_i} = q^{-n}t_i^{-2}t_{i+1}^{-2}\prod_{l\neq i}t_l^{-3}X_l^{-2}P_ir_\delta
\]
where $P_i\coloneqq(1-q^{-1}t_{i+1}^{-1}z_i^{-1})(1-qt_{i+1}^{-1}z_i)(1-qt_i^{-1}z_{i-1}^{-1})(1-q^{-1}t_i^{-1}z_{i-1})$ and $z_i\coloneqq X_iX_{i+1}^{-1}$. On the other hand, from~\eqref{eqn:productcalculationskein} and Lemma~\ref{lem:AKS7.7}, we know that 
\[
\bar{\mathscr{I}}(\bar{\sigma}_i)\bar{\mathscr{I}}(\bar{\rho}_i) = \bar{\mathscr{I}}(\overline{\sigma_i\rho_i}) = t_it_{i+1}P_i\bar{\mathscr{I}}(\bar{\sigma}).
\]
Since the Coulomb branch $\mathcal{A}$ embeds into a localized quantum torus, we know that $P_i$ is not a zero divisor, and hence $\bar{\mathscr{I}}(\bar{\sigma})=q^{-n}\prod_lt_l^{-3}X_l^{-2}r_\delta$ as desired.
\end{proof}

\begin{lemma}
\label{lem:AKS7.11}
$\bar{\mathscr{I}}$ restricts to a surjective algebra homomorphism $\gr^\bullet\mathcal{S}^{\mathbb{Z}_2}\rightarrow\gr^\bullet\mathcal{A}$.
\end{lemma}

\begin{proof}
Since $\mathscr{I}$ restricts to an algebra homomorphism $\mathcal{S}^{\mathbb{Z}_2}\rightarrow\mathcal{A}$ by Lemma~\ref{lem:AKS7.10}, the induced map $\bar{\mathscr{I}}$ restricts to an algebra homomorphism $\gr^\bullet\mathcal{S}^{\mathbb{Z}_2}\rightarrow\gr^\bullet\mathcal{A}$. To prove surjectivity, we will first argue that $r_\lambda$ is contained in~$V\coloneqq\bar{\mathscr{I}}(\gr^\bullet\mathcal{S}^{\mathbb{Z}_2})$ for any $\lambda=\sum_i\lambda_i\alpha_i\in\Lambda^+$. This is true whenever $\supp(\lambda)\neq\mathbb{Z}_n$ by Lemma~7.11 in~\cite{AKS25}, so we will assume here that $\supp(\lambda)=\mathbb{Z}_n$. In this case, we write $\lambda=\lambda_j\delta+\lambda'$ with $\lambda_j=\min\{\lambda_i:i\in\mathbb{Z}_m\}$ and $\lambda'=\sum_{l\in\mathbb{Z}_n}(\lambda_l-\lambda_j)\alpha_i$ as in the proof of Lemma~\ref{lem:generateassociatedgraded}, and we have $r_\lambda=r_\delta^{\lambda_j}*r_{\lambda'}$. Since $\supp(\lambda')\neq\mathbb{Z}_n$, we know that $r_{\lambda'}$ is contained in~$V$. By Lemmas~\ref{lem:AKS7.7} and~\ref{lem:sigmaassociatedgraded}, we know that $r_\delta$ is also contained in~$V$. Hence $r_\lambda$ is contained in~$V$. Applying Lemma~\ref{lem:AKS7.7} repeatedly, we see that $fr_\lambda$ is contained in~$V$ for any $f\in\mathbb{C}[T\times T_F\times\mathbb{C}^*]^{W_\lambda}$. It follows from Proposition~\ref{prop:homogeneouscomponent} that $\mathscr{I}$ restricts to a surjection $\gr^\bullet\mathcal{S}^{\mathbb{Z}_2}\rightarrow\gr^\bullet\mathcal{A}$.
\end{proof}

It follows from Lemmas~\ref{lem:AKS7.6},~\ref{lem:AKS7.10}, and~\ref{lem:AKS7.11} that the map $\mathscr{I}$ restricts to an isomorphism $\mathcal{S}^{\mathbb{Z}_2}\stackrel{\sim}{\rightarrow}\mathcal{A}$. This completes the proof of Theorem~\ref{thm:intromain}.

\bibliographystyle{amsplain}

\end{document}